\documentclass[11pt]{article}
\usepackage[utf8]{inputenc}
\usepackage[T1]{fontenc}
\usepackage{lmodern}
\usepackage[margin=1in]{geometry}
\usepackage{amsmath,amssymb,amsthm}
\usepackage{enumitem}
\usepackage{url}
\usepackage[colorlinks=true,linkcolor=blue,citecolor=blue,urlcolor=blue]{hyperref}

\newcommand{\A}{{\cal A}}
\newcommand{\F}{{\cal F}}
\newcommand{\M}{{\cal M}}
\newcommand{\N}{\mathbb N}
\newcommand{\R}{\mathbb R}
\newcommand{\Z}{\mathbb Z}
\newcommand{\RP}{\R \text{P}}

\newcommand{\bdry}[1]{\partial #1}
\newcommand{\dist}[2]{\text{dist}\, (#1,#2)}

\newcommand{\incl}{\hookrightarrow}
\newcommand{\emb}{\hookrightarrow}
\newcommand{\set}[1]{\left\{#1\right\}}
\newcommand{\w}[1]{\widetilde{#1}}
\newcommand{\weak}{\rightharpoonup}

\numberwithin{equation}{section}
\newtheorem{theorem}{Theorem}[section]
\newtheorem{lemma}[theorem]{Lemma}
\newtheorem{proposition}[theorem]{Proposition}
\newtheorem{corollary}[theorem]{Corollary}
\theoremstyle{definition}
\newtheorem{definition}[theorem]{Definition}
\newtheorem{example}[theorem]{Example}
\theoremstyle{remark}
\newtheorem{remark}[theorem]{Remark}

\newenvironment{enumroman}{\begin{enumerate}[label=(\roman*)]}{\end{enumerate}}

\begin{document}

\title{On the zero mass Chern--Simons--Schr\"odinger equation}
\author{Artur Jorge Marinho\thanks{Department of Mathematics, Florida Institute of Technology, 150 W University Blvd, Melbourne, FL 32901-6975, USA. \texttt{amarinho2024@my.fit.edu}}
\and Kanishka Perera\thanks{Department of Mathematics, Florida Institute of Technology, 150 W University Blvd, Melbourne, FL 32901-6975, USA. \texttt{kperera@fit.edu}}}
\date{}
\maketitle

\begin{abstract}
We study the radially symmetric zero-mass Chern--Simons--Schr\"odinger equation in the plane, which describes the static solutions of the Chern--Simons--Schr\"odinger system of Jackiw and Pi. Since this equation gives no control on the $L^2$ norm of the unknown, $H^1(\R^2)$ is not a suitable working space. We show that the set of radial functions with finite Dirichlet and Chern--Simons energies is a uniformly convex Banach space $\mathcal{E}(\R^2)$ under a natural norm, and we establish its basic properties, including the density of test functions, the range of its compact embeddings into weighted Lebesgue spaces, and a Trudinger--Moser type inequality. The operator on the left-hand side of the equation is homogeneous under the scaling $u_t(x)=tu(tx)$, which places the equation within the scaled critical point theory of Mercuri and Perera. Using this theory we obtain a sequence of eigenvalues $\lambda_k\nearrow\infty$ for a scaled eigenvalue problem with a singular weight and prove a Brezis--Nirenberg type multiplicity result for a nonlinearity that is singular at the origin and has critical exponential growth. If $\lambda_k$ has multiplicity $m$, then the equation has $m$ distinct pairs of nontrivial solutions for all values of the parameter in a left neighborhood of $\lambda_k$. For the pure power nonlinearity $|u|^{p-2}u$ we obtain infinitely many solutions, including a positive ground state, when $p>4$. When $p=4$ we show that the self-dual solitons of Jackiw and Pi are the only nontrivial solutions of finite energy, and that their constant multiples are the only extremals of a sharp $L^4$ inequality of Byeon, Huh, and Seok.
\end{abstract}

\medskip
\noindent\textbf{Keywords:} Chern--Simons--Schr\"odinger equation, zero mass, static solutions, scaled eigenvalue problems, Trudinger--Moser inequality, critical exponential growth, self-dual solitons

\medskip
\noindent\textbf{MSC2020:} 58E05, 35J20, 35J91, 35Q55, 35B33, 35B06, 46E35, 47J30, 35A23

\section{Introduction}\label{sec:intro}

\subsection{The Chern--Simons--Schr\"odinger system}

The Chern--Simons--Schr\"odinger system
\begin{equation}\label{intro-system}
	\begin{cases}
		iD_0\phi+(D_1D_1+D_2D_2)\phi+g(|\phi|^2)\phi=0,\\[2pt]
		\partial_0A_1-\partial_1A_0=-\mathrm{Im}(\bar\phi D_2\phi),\\[2pt]
		\partial_0A_2-\partial_2A_0=\mathrm{Im}(\bar\phi D_1\phi),\\[2pt]
		\partial_1A_2-\partial_2A_1=-\dfrac{1}{2}|\phi|^2
	\end{cases}
\end{equation}
was introduced by Jackiw and Pi \cite{JackiwPi1990PRL,MR1084552} as a nonrelativistic model for a charged matter field in the plane interacting with a Chern--Simons gauge field. Here $(t,x_1,x_2)\in\R^{1+2}$, $\partial_0=\partial/\partial t$, $\partial_j=\partial/\partial x_j$ for $j=1,2$, $\phi:\R^{1+2}\to\mathbb{C}$ is the matter field, $A_\mu:\R^{1+2}\to\R$, $\mu=0,1,2$ are the components of the gauge potential, and $D_\mu=\partial_\mu+iA_\mu$ is the covariant derivative. The system is invariant under the gauge transformations $\phi\mapsto\phi e^{i\chi}$, $A_\mu\mapsto A_\mu-\partial_\mu\chi$ for arbitrary $\chi:\R^{1+2}\to\R$. It arises in the description of planar phenomena such as the fractional quantum Hall effect and high temperature superconductivity, in which the Chern--Simons term governs the long range behavior of the gauge field and endows the particles with fractional statistics (see Jackiw and Pi \cite{MR1194691} and Dunne \cite{Dunne1995}). A remarkable feature of the model, discovered in \cite{JackiwPi1990PRL}, is that for the cubic nonlinearity $g(|\phi|^2)=|\phi|^2$ the static problem is self-dual. The energy can then be written as the integral of a perfect square, and its zeros are obtained from solutions of the Liouville equation, which gives an explicit family of static solitons. The initial value problem for \eqref{intro-system} was studied by Berg\'e, de Bouard, and Saut \cite{MR1328596}, among others.

A variational approach to standing waves of \eqref{intro-system} was initiated by Byeon, Huh, and Seok \cite{MR2948224}. They observed that for the ansatz
\[
\phi(t,x)=u(|x|)\,e^{i\omega t},\quad A_0(t,x)=k(|x|),\quad A_1(t,x)=\frac{x_2}{|x|^2}\,h(|x|),\quad A_2(t,x)=-\frac{x_1}{|x|^2}\,h(|x|)
\]
with $\omega\in\R$ and real valued radial $u$, $k$, and $h$, the last three equations in \eqref{intro-system} determine the gauge potential in terms of $u$. Indeed, they give
\[
h(r)=h_u(r):=\int_0^r\frac{s}{2}\,u^2(s)\,ds,\qquad k(r)=\xi+\int_r^\infty\frac{h_u(s)}{s}\,u^2(s)\,ds,
\]
where $\xi\in\R$ is a constant of integration, and the system reduces to the single nonlocal equation
\begin{equation}\label{eq-mass}
	-\Delta u+(\omega+\xi)\,u+\left(\frac{h_u^2(|x|)}{|x|^2}+\int_{|x|}^{\infty}\frac{h_u(s)}{s}\,u^2(s)\,ds\right)u=g(u^2)\,u\quad\text{in }\R^2.
\end{equation}
The constant $\omega+\xi$, which is gauge invariant, plays the role of a mass. When it is positive, equation \eqref{eq-mass} is the Euler--Lagrange equation of a $C^1$-functional on the space $H^1_{\text{rad}}(\R^2)$ of radial functions in $H^1(\R^2)$, and this has led to a substantial body of work. For the power nonlinearity $g(u^2)u=\lambda\,|u|^{p-2}u$ with $\lambda>0$, Byeon, Huh, and Seok \cite{MR2948224} obtained standing waves for all $p>2$ with $p\ne4$ and all $\omega>0$. In the self-dual case $p=4$ they showed that there are no standing waves of this form when $\lambda<1$, that for $\lambda=1$ the nowhere vanishing ones have zero mass and are given by the explicit one-parameter family $u(x)=\sqrt{8}\,l/(1+|lx|^2)$, $l>0$, and that standing waves exist for all $\omega>0$ when $\lambda>1$. Huh \cite{MR2977697} obtained infinitely many solutions for $p>6$. Pomponio and Ruiz \cite{MR3353806} carried out a detailed variational analysis for $2<p<4$ and found a threshold value of the mass below which the energy is unbounded from below. Cunha, d'Avenia, Pomponio, and Siciliano \cite{MR3415024} proved a multiplicity result for general nonlinearities of Berestycki--Lions type. Sign-changing solutions were obtained by Deng, Peng, and Shuai \cite{MR3747436}, solutions with a prescribed $L^2$ norm by Li and Luo \cite{MR3558540}, and standing waves with a vortex point by Byeon, Huh, and Seok \cite{MR3494398}. Since the problem is set in the plane, nonlinearities with critical exponential growth in the sense of the Trudinger--Moser inequality \cite{MR0216286,MR0301504} are also natural. For such nonlinearities, mountain pass and ground state solutions of \eqref{eq-mass} with a positive mass, or with a potential bounded away from zero, were obtained by Ji and Fang \cite{JiFang2017}, Shen \cite{ShenLJ2020}, Lin and Tang \cite{LinTang2022}, Chen, Tang, and Yuan \cite{ChenTangYuan2021}, and Shen and Squassina \cite{MR4808824}, building on the classical works \cite{MR1093706,MR1163431,MR1386960} on semilinear equations.

\subsection{The zero-mass problem}

In this paper we study the zero-mass case $\omega+\xi=0$ of \eqref{eq-mass}, i.e., the equation
\begin{equation}\label{00}
	-\Delta u+\left(\frac{h_u^2(|x|)}{|x|^2}+\int_{|x|}^\infty\frac{h_u(s)}{s}\,u^2(s)\,ds\right)u=f(|x|,u)\quad\text{in }\R^2,
\end{equation}
where
\[
h_u(r)=\int_0^r\frac{s}{2}\,u^2(s)\,ds.
\]
If the temporal component $A_0$ of the gauge potential is required to vanish at infinity, then $\xi=0$ and the zero-mass case corresponds to $\omega=0$, so that solutions of \eqref{00} give static solutions of \eqref{intro-system}. The self-dual solitons mentioned above are of this type. Formally, solutions of \eqref{00} are critical points of the energy
\begin{equation}\label{energy}
	\mathcal{J}(u)=\frac{1}{2}\int_{\R^2}|\nabla u|^2\,dx+\frac{1}{2}\int_{\R^2}\frac{h_u^2(|x|)}{|x|^2}\,u^2\,dx-\int_{\R^2}F(|x|,u)\,dx,
\end{equation}
where $F(|x|,t)=\int_0^tf(|x|,\tau)\,d\tau$.

The absence of the mass term changes the nature of the problem. The energy \eqref{energy} no longer controls the $L^2$ norm of $u$, and hence $H^1(\R^2)$ is not the natural space in which to look for solutions. On the other hand, the Chern--Simons term
\[
\int_{\R^2}\frac{h_u^2(|x|)}{|x|^2}\,u^2\,dx
\]
is nonlocal and homogeneous of degree six in $u$, and it is not evident that the set of functions for which it is finite is a linear space, let alone a Banach space on which $\mathcal{J}$ is of class $C^1$. This difficulty was pointed out by Azzollini and Pomponio \cite{MR4290378}, who studied the static problem for the power nonlinearity $f(|x|,u)=|u|^{p-2}u$ with $p>4$. They observed that $H^1_{\text{rad}}(\R^2)$ is too small for the calculus of variations to be applied in the usual way, and that the idea of working in a space endowed with a norm that contains the nonlocal term, as in the approach of Ruiz \cite{MR2679375} to the Schr\"odinger--Poisson--Slater equation, does not seem to be immediately applicable. They worked instead in the space $\mathcal{H}^{2,4}_{\text{rad}}(\R^2)$ of radial functions $u\in L^4(\R^2)$ with $\nabla u\in L^2(\R^2)$ and obtained a positive solution with positive energy as a limit of solutions of \eqref{eq-mass} with small positive masses. They also proved the existence of a ground state, and showed that their solution belongs to $L^2(\R^2)$ when $p>10$. In the same setting, Deng, Liu, and Yang \cite{MR4831748} recently obtained, for $p>6$ and each integer $k\ge0$, a solution that changes sign exactly $k$ times, and showed that the energies of these solutions are strictly increasing in $k$. In both papers the energy is considered on the set of functions in $\mathcal{H}^{2,4}_{\text{rad}}(\R^2)$ for which the Chern--Simons term is finite. It is noted in \cite{MR4831748} that it is not known whether this set is a Banach space, and the derivative of the energy is defined there only in directions in $H^1_{\text{rad}}(\R^2)$. Zero-mass equations with nonlinearities of critical or supercritical exponential growth have been studied by Zhang, Tang, and Chen \cite{MR4502773}, Shen \cite{MR4708596}, and Shen and Squassina \cite{MR4968174}. In these works the right-hand side contains an additional power term with a negative sign, and the working space is built from the Dirichlet norm and the Lebesgue norm associated with this term, which restores the coercivity that is lost with the mass.

The purpose of the present paper is twofold. First, we show that the functions of finite energy do form a well-behaved Banach space, and we develop the functional analytic tools that are needed to apply variational methods directly in this space. Second, we observe that the operator on the left-hand side of the zero-mass equation, unlike the one in the equation with a positive mass, is homogeneous under a scaling. This places it within the scope of the scaled critical point theory recently developed by Mercuri and Perera \cite{MR5043800} and leads to new existence and multiplicity results, both for power nonlinearities and for a class of singular nonlinearities with critical exponential growth.

\subsection{The energy space}

Our starting point is the elementary identity
\begin{equation}\label{intro-identity}
	\int_{\R^2}\frac{h_u^2(|x|)}{|x|^2}\,u^2\,dx=\frac{8\pi}{3}\int_0^\infty\frac{h_u^3(r)}{r^3}\,dr
\end{equation}
(see Lemma \ref{l0}). Since $h_u(r)=\frac{1}{4\pi}\,\|u\|_{L^2(B_r)}^2$, where $B_r$ denotes the open ball of radius $r$ centered at the origin, the right-hand side is a constant multiple of the sixth power of the norm of the function $r\mapsto\|u\|_{L^2(B_r)}$ in the weighted Lebesgue space $L^6((0,\infty),r^{-3}dr)$. Consequently, the sixth root of the Chern--Simons term is a norm. Let $\mathcal{E}(\R^2)$ denote the set of all weakly differentiable radial functions $u:\R^2\to\R$ such that
\[
\|u\|:=\left(\|\nabla u\|_{L^2(\R^2)}^2+\|u\|_C^2\right)^{1/2}<\infty,\qquad\text{where}\quad\|u\|_C:=\left(\int_{\R^2}\frac{h_u^2(|x|)}{|x|^2}\,u^2\,dx\right)^{1/6}.
\]
For $q\ge1$ and $\sigma\in\R$, let $L^q_\sigma(\R^2)$ denote the space of measurable functions $u$ on $\R^2$ with $\int_{\R^2}|u|^q\,|x|^{-\sigma}\,dx<\infty$, and let $C^\infty_{c,\text{rad}}(\R^2)$ denote the space of radial functions in $C^\infty_c(\R^2)$. Our first result summarizes the properties of $\mathcal{E}(\R^2)$ that are proved in Section \ref{sec:function-space}.

\begin{theorem}\label{thm-space}
	The following hold.
	\begin{enumroman}
		\item $(\mathcal{E}(\R^2),\|\cdot\|)$ is a uniformly convex Banach space and $C^\infty_{c,\text{rad}}(\R^2)$ is dense in it.
		\item $\mathcal{E}(\R^2)$ is continuously embedded in $L^p(\R^2)$ for all $p\ge4$, and the embedding is compact for $p>4$. Moreover,
		\begin{equation}\label{intro-L4}
			\int_{\R^2}u^4\,dx\le4\,\|\nabla u\|_{L^2(\R^2)}\,\|u\|_C^3\qquad\forall u\in\mathcal{E}(\R^2).
		\end{equation}
		\item Let $0\le\sigma<2$ and $q\ge1$. If $q>\max\set{4-3\sigma,\,3-\frac{3}{2}\,\sigma}$, then $\mathcal{E}(\R^2)$ is compactly embedded in $L^q_\sigma(\R^2)$. If $q<\max\set{4-3\sigma,\,3-\frac{3}{2}\,\sigma}$, then $\mathcal{E}(\R^2)$ is not continuously embedded in $L^q_\sigma(\R^2)$.
		\item For all $\beta\in(0,4\pi)$ and $\Lambda>0$,
		\[
		\sup\set{\int_{\R^2}\left(e^{\beta u^2}-1-\beta u^2\right)dx:u\in\mathcal{E}(\R^2),\ \|\nabla u\|_{L^2(\R^2)}\le1,\ \|u\|_C<\Lambda}<\infty.
		\]
		Moreover, $\int_{\R^2}\left(e^{\beta u^2}-1-\beta u^2\right)dx<\infty$ for all $\beta>0$ and $u\in\mathcal{E}(\R^2)$.
	\end{enumroman}
\end{theorem}

Some comments are in order. The space $\mathcal{E}(\R^2)$ coincides with the set of functions in $\mathcal{H}^{2,4}_{\text{rad}}(\R^2)$ with finite Chern--Simons term considered in \cite{MR4290378,MR4831748} (see Remark \ref{rem-energy-space}), so Theorem \ref{thm-space} shows in particular that this set is a uniformly convex Banach space under the norm $\|\cdot\|$. This settles the question raised in \cite{MR4831748} and shows that the approach of Ruiz mentioned above can be carried out for the Chern--Simons--Schr\"odinger equation. The inequality \eqref{intro-L4} was proved for functions in $H^1_{\text{rad}}(\R^2)$ by Byeon, Huh, and Seok \cite[Proposition 2.4]{MR2948224}, who also observed that equality holds for the functions $u_\kappa$ in Theorem \ref{opt8} below, and it was extended to $\mathcal{H}^{2,4}_{\text{rad}}(\R^2)$ in \cite[Proposition 2.1]{MR4290378}. In the Trudinger--Moser inequality in (iv), the term $\beta u^2$ has to be subtracted since functions in $\mathcal{E}(\R^2)$ need not belong to $L^2(\R^2)$, and the bound on $\|u\|_C$ replaces the usual bound on the $L^2$ norm in the inequalities of Cao \cite{MR1163431} and Ruf \cite{Ruf2005} in the whole plane. Its proof is adapted from Zhang, Tang, and Chen \cite{MR4502773}. The space $\mathcal{E}(\R^2)$ plays the same role for the Chern--Simons--Schr\"odinger equation as the Coulomb--Sobolev space of Ruiz \cite{MR2679375} and Mercuri, Moroz, and Van Schaftingen \cite{MR3568051} plays for the zero-mass Schr\"odinger--Poisson--Slater equation. It is also a special case of the ball-mass Sobolev spaces introduced in \cite{Pe25}. We give self-contained proofs here in order to keep track of the constants and to obtain the range in (iii), which is optimal up to the borderline case of equality.

\subsection{Scaling and main results}

For $u\in\mathcal{E}(\R^2)$ and $t\ge0$, let
\[
u_t(x)=t\,u(tx),\quad x\in\R^2.
\]
A simple change of variables shows that $h_{u_t}(r)=h_u(tr)$ and hence
\[
\|\nabla u_t\|_{L^2(\R^2)}^2=t^2\,\|\nabla u\|_{L^2(\R^2)}^2,\qquad\|u_t\|_C^6=t^2\,\|u\|_C^6,\qquad\int_{\R^2}\frac{|u_t|^q}{|x|^\sigma}\,dx=t^{q+\sigma-2}\int_{\R^2}\frac{|u|^q}{|x|^\sigma}\,dx.
\]
Thus, the functional
\[
I_s(u)=\frac{1}{2}\int_{\R^2}|\nabla u|^2\,dx+\frac{1}{2}\int_{\R^2}\frac{h_u^2(|x|)}{|x|^2}\,u^2\,dx,\quad u\in\mathcal{E}(\R^2)
\]
associated with the left-hand side of \eqref{00} satisfies $I_s(u_t)=t^2\,I_s(u)$ (the subscript refers to the scaling exponent $s=2$, see Section \ref{sec:abstract}), and the weighted power nonlinearity $|x|^{-\sigma}\,|u|^{q-2}u$ has the same scaling if and only if $q+\sigma=4$. This leads us to consider the scaled eigenvalue problem
\begin{equation}\label{intro-eigen}
	-\Delta u+\left(\frac{h_u^2(|x|)}{|x|^2}+\int_{|x|}^\infty\frac{h_u(s)}{s}\,u^2(s)\,ds\right)u=\lambda\,\frac{|u|^{q-2}u}{|x|^\sigma}\quad\text{in }\R^2,
\end{equation}
where $q+\sigma=4$ and $\lambda\in\R$. If $u$ is a solution of \eqref{intro-eigen}, then so is $u_t$ for all $t>0$. By Theorem \ref{thm-space} (iii) and Remark \ref{rem-borderline}, for $0\le\sigma<2$ the embedding $\mathcal{E}(\R^2)\emb L^q_\sigma(\R^2)$ with $q=4-\sigma$ is compact if and only if $\sigma>0$, which explains the presence of the singular weight. We also assume that $\sigma<1$, which ensures that solutions are sufficiently regular to satisfy a Poho\v{z}aev type identity (see Section \ref{sec:css-eigenvalue}).

Throughout the paper, by a solution of \eqref{00} we mean a radial weak solution of finite energy, i.e., a function $u\in\mathcal{E}(\R^2)$ such that
\[
\int_{\R^2}\nabla u\cdot\nabla v\,dx+\int_{\R^2}\left(\frac{h_u^2(|x|)}{|x|^2}+\int_{|x|}^\infty\frac{h_u(s)}{s}\,u^2(s)\,ds\right)uv\,dx=\int_{\R^2}f(|x|,u)\,v\,dx\quad\forall v\in\mathcal{E}(\R^2).
\]
Such a function solves \eqref{00} in the sense of distributions on $\R^2$ (see the proof of Lemma \ref{poh3}). Let
\[
\M_s=\set{u\in\mathcal{E}(\R^2):I_s(u)=1},
\]
let $\F$ denote the class of symmetric subsets of $\M_s$, let $i(M)$ denote the $\Z_2$-cohomological index of $M\in\F$ in the sense of Fadell and Rabinowitz \cite{MR0478189} (see Definition \ref{Definition 301}), and for $k\ge1$, let $\F_k=\set{M\in\F:i(M)\ge k}$.

\begin{theorem}\label{thm-eigen}
	Let $0<\sigma<1$ and $q=4-\sigma$. Then
	\[
	\lambda_k:=\inf_{M\in\F_k}\,\sup_{u\in M}\,\frac{q}{\displaystyle\int_{\R^2}\frac{|u|^q}{|x|^\sigma}\,dx},\quad k\ge1
	\]
	is a nondecreasing and unbounded sequence of eigenvalues of problem \eqref{intro-eigen}. Moreover, the infimum $\lambda_1>0$ is attained, and problem \eqref{intro-eigen} has no nontrivial solutions for $\lambda<\lambda_1$.
\end{theorem}

Motivated by the celebrated work of Brezis and Nirenberg \cite{MR709644}, we next consider a perturbation of the eigenvalue problem \eqref{intro-eigen} with critical growth. Since we are in the plane, the natural critical growth is exponential, and the presence of the weight $|x|^{-\sigma}$ leads to nonlinearities of the type studied by Adimurthi and Sandeep \cite{MR2329019} in connection with their singular Trudinger--Moser inequality. Our main result for this problem is the following multiplicity theorem.

\begin{theorem}\label{th1}
	Let $f(|x|,t)=\lambda\,|x|^{-\sigma}\,|t|^{q-2}t\,e^{\alpha t^2}$, where $0<\sigma<1$, $q=4-\sigma$, $\alpha>0$, and $\lambda>0$, and let $(\lambda_k)$ be the sequence of eigenvalues in Theorem \ref{thm-eigen}. If
	\[
	\lambda_k=\cdots=\lambda_{k+m-1}<\lambda_{k+m}
	\]
	for some $k,m\ge1$, then there exists $\delta_k>0$ such that equation \eqref{00} has $m$ distinct pairs of nontrivial solutions $\pm u^\lambda_j$, $j=1,\dots,m$ for all $\lambda\in(\lambda_k-\delta_k,\lambda_k)$. Moreover, these solutions satisfy
	\[
	0<\mathcal{J}(u^\lambda_j)<\frac{\pi\,(2-\sigma)}{\alpha}.
	\]
\end{theorem}

In particular, equation \eqref{00} with this nonlinearity has a nontrivial solution for all $\lambda$ in a left neighborhood of each eigenvalue $\lambda_k$. Theorem \ref{th1} is in the spirit of the classical result of Cerami, Fortunato, and Struwe \cite{MR779872} for the Brezis--Nirenberg problem and of its counterparts for problems with critical exponential growth in bounded planar domains (see \cite{MR1079983,MR1386960,MR1865413}). Its proof is based on an abstract multiplicity theorem for scaled functionals that satisfy the Palais--Smale condition only below a threshold level, proved in \cite{MR5043800} (see also \cite{MR4999814} for the case of the standard scaling $u_t=tu$). The threshold $\pi\,(2-\sigma)/\alpha$ below which we prove that the energy functional satisfies the Palais--Smale condition is the one dictated by the singular Trudinger--Moser inequality of \cite{MR2329019}. We note that the usual arguments for the boundedness of Palais--Smale sequences are not available here, since the Chern--Simons term is homogeneous of degree six while the nonlinearity does not satisfy an Ambrosetti--Rabinowitz type condition of order greater than six, as assumed in \cite{JiFang2017} (indeed, $t\,f(|x|,t)/F(|x|,t)\to q<4$ as $t\to0$). We overcome this difficulty by means of a rescaling argument that exploits the identity $q+\sigma=4$. The existing results on Chern--Simons--Schr\"odinger equations with critical exponential growth cited above yield a single solution of mountain pass or ground state type. To the best of our knowledge, Theorem \ref{th1} is the first multiplicity result of Brezis--Nirenberg type for an equation of this kind, and the first result that allows a singular weight.

Finally, we consider the pure power equation
\begin{equation}\label{intro-pure}
	-\Delta u+\left(\frac{h_u^2(|x|)}{|x|^2}+\int_{|x|}^\infty\frac{h_u(s)}{s}\,u^2(s)\,ds\right)u=|u|^{p-2}u\quad\text{in }\R^2
\end{equation}
with $p\ge4$, for which
\[
\mathcal{J}(u)=I_s(u)-\frac{1}{p}\int_{\R^2}|u|^p\,dx.
\]
Since $\int_{\R^2}|u_t|^p\,dx=t^{p-2}\int_{\R^2}|u|^p\,dx$, the power $p=4$ is the only one for which this equation is invariant under the scaling, and for $p>4$ the nonlinear term dominates $I_s$ along the scaling as $t\to\infty$. For $p>4$ we have the following result, where
\[
c_k:=\inf_{M\in\F_k}\,\sup_{u\in M}\,\frac{p}{\displaystyle\int_{\R^2}|u|^p\,dx},\quad k\ge1.
\]

\begin{theorem}\label{thm-pure-subcritical}
	Let $p>4$. Then $c_k\nearrow\infty$, and equation \eqref{intro-pure} has a sequence of solutions $(\overline{u}_k)$ with
	\[
	\mathcal{J}(\overline{u}_k)=\frac{p-4}{p-2}\left(\frac{2\,c_k}{p-2}\right)^{2/(p-4)}\nearrow\infty.
	\]
	In particular, equation \eqref{intro-pure} has infinitely many pairs of solutions with positive energies. Moreover, $\overline{u}_1$ can be chosen to be positive, and it is a ground state, i.e., $\mathcal{J}(\overline{u}_1)\le\mathcal{J}(u)$ for every nontrivial solution $u$ of \eqref{intro-pure}.
\end{theorem}

The existence of a positive solution and of a ground state for $p>4$ is due to Azzollini and Pomponio \cite[Theorems 1.6 and 1.7]{MR4290378}, and for $p>6$ infinitely many solutions are given by the nodal solutions of Deng, Liu, and Yang \cite{MR4831748}. Theorem \ref{thm-pure-subcritical} provides infinitely many solutions in the whole range $p>4$, together with a minimax characterization of their energies, and it gives the positive ground state by a direct minimization (see also Remark \ref{rem-AP}). Its proof is also considerably shorter than the perturbation argument of \cite{MR4290378} and the Nehari manifold arguments of \cite{MR4831748}, since the compactness of the embedding $\mathcal{E}(\R^2)\emb L^p(\R^2)$ and the scaling allow us to work directly with a functional that satisfies the Palais--Smale condition on the manifold $\M_s$.

In the scale invariant case $p=4$ the embedding $\mathcal{E}(\R^2)\emb L^4(\R^2)$ is not compact, and the solutions can be determined explicitly.

\begin{theorem}\label{opt8}
	Let $p=4$ and let
	\[
	u_\kappa(x)=\frac{\sqrt{8\kappa}}{1+\kappa\,|x|^2},\quad x\in\R^2
	\]
	for $\kappa>0$.
	\begin{enumroman}
		\item A function $u\in\mathcal{E}(\R^2)\setminus\set{0}$ is a solution of equation \eqref{intro-pure} if and only if $u=\pm u_\kappa$ for some $\kappa>0$.
		\item Equality holds in \eqref{intro-L4} for $u\in\mathcal{E}(\R^2)\setminus\set{0}$ if and only if $u=c\,u_\kappa$ for some $c\ne0$ and $\kappa>0$.
	\end{enumroman}
\end{theorem}

The functions $u_\kappa$ are the self-dual solutions found in \cite{MR2948224}. They correspond to the radially symmetric self-dual solitons of Jackiw and Pi \cite{JackiwPi1990PRL,MR1194691}, and their densities $u_\kappa^2$ are the radial solutions of the Liouville equation $\Delta\log\rho+\rho=0$ in $\R^2$. Note that $u_\kappa=(u_1)_{\sqrt{\kappa}}$, so they form a single orbit under the scaling. As recalled above, Byeon, Huh, and Seok \cite[Theorem 1.2 and Proposition 2.4]{MR2948224} showed that these functions are the only positive solutions in $H^1_{\text{rad}}(\R^2)$ and that equality holds in \eqref{intro-L4} for them. Theorem \ref{opt8} shows that neither the sign condition nor the $L^2$ integrability needs to be assumed, and that there are no other extremals. Every solution of finite energy is self-dual, and every extremal of \eqref{intro-L4} in the energy space is a constant multiple of a self-dual soliton. The proof rests on the fact that for $p=4$ the energy $\mathcal{J}$ is the integral of a perfect square (Lemma \ref{cp2}), which is the Bogomol'nyi type structure discovered by Jackiw and Pi. Combined with the Poho\v{z}aev identity, this reduces the equation to a first-order equation that can be integrated (Lemma \ref{cp5}).

\subsection{Organization of the paper}

In Section \ref{sec:function-space} we study the space $\mathcal{E}(\R^2)$ and prove Theorem \ref{thm-space}. In Section \ref{sec:abstract} we recall the part of the scaled critical point theory of \cite{MR5043800} that we use. In Section \ref{sec:css-eigenvalue} we study the operator associated with the left-hand side of \eqref{00}, prove a Poho\v{z}aev type identity for solutions of \eqref{00}, and show that the eigenvalue problem \eqref{intro-eigen} fits into the abstract framework, which gives Theorem \ref{thm-eigen}. Theorem \ref{th1} is proved in Section \ref{sec:brezis-nirenberg}, and Theorems \ref{thm-pure-subcritical} and \ref{opt8} are proved in Section \ref{sec:pure-power}.

\section{The energy space $\mathcal{E}(\R^2)$}\label{sec:function-space}

In this section we define the space $\mathcal{E}(\R^2)$ and prove Theorem \ref{thm-space}. For a measurable radial function $u:\R^2\to\R$, we write $u(x)=u(r)$ with $r=|x|$, and we set
\[
h_u(r)=\frac{1}{2}\int_0^rs\,u^2(s)\,ds\in[0,\infty],\quad r\ge0.
\]
Note that $\int_{B_r}u^2\,dx=4\pi\,h_u(r)$, where $B_r$ denotes the open ball of radius $r$ centered at the origin.

\subsection{Definition and the Chern--Simons norm}

The following lemma is our starting point.

\begin{lemma}\label{l0}
	Let $u:\R^2\to\R$ be a measurable radial function such that $\int_0^\infty h_u^3(r)\,r^{-3}\,dr<\infty$. Then $u\in L^2_{\text{loc}}(\R^2)$, $h_u^3(r)/r^2\to0$ as $r\to0$ and as $r\to\infty$, and
	\[
	\int_{\R^2}\frac{u^2(x)}{|x|^2}\left(\int_{0}^{|x|}\frac{s}{2}u^2(s)ds\right)^2dx=\frac{8\pi}{3}\int_0^\infty\frac{h_u^3(r)}{r^3}dr.
	\]
\end{lemma}
\begin{proof}
	Since $h_u$ is nondecreasing, if $h_u(r_0)=\infty$ for some $r_0>0$ then $h_u\equiv\infty$ on $[r_0,\infty)$, which is impossible. Hence $h_u$ is finite, i.e., $u\in L^2_{\text{loc}}(\R^2)$. In particular, $h_u$ is locally absolutely continuous on $[0,\infty)$ with
	\[
	h_u^\prime(r)=\frac{1}{2}ru^2(r),\quad\text{i.e.}\quad\frac{u^2(r)}{r}=2\frac{h_u^\prime(r)}{r^2},\qquad\text{for a.e. }r>0.
	\]
	Again by monotonicity, for every $a>0$,
	\[
	\int_a^{2a}\frac{h_u^3(r)}{r^3}\,dr\ge h_u^3(a)\int_a^{2a}\frac{dr}{r^3}=\frac{3}{8}\,\frac{h_u^3(a)}{a^2},
	\]
	and the left-hand side tends to $0$ as $a\to0$ and as $a\to\infty$, since $h_u^3r^{-3}\in L^1(0,\infty)$. Hence $h_u^3(r)/r^2\to0$ as $r\to0$ and as $r\to\infty$.
	
	Using polar coordinates and the above expression for $u^2/r$,
	\begin{eqnarray}\label{l1}
		\int_{\R^2}\frac{u^2(x)}{|x|^2}\left(\int_{0}^{|x|}\frac{s}{2}u^2(s)ds\right)^2dx=2\pi\int_{0}^\infty\frac{u^2(r)}{r}h_u^2(r)\,dr=4\pi\int_{0}^\infty\frac{h_u^\prime(r)}{r^2}h_u^2(r)\,dr.
	\end{eqnarray}
	For $0<\varepsilon<T<\infty$, the function $h_u^3$ is absolutely continuous on $[\varepsilon,T]$ with $(h_u^3)^\prime=3h_u^2h_u^\prime$, so integration by parts gives
	\begin{eqnarray*}
		4\pi\int_\varepsilon^T\frac{h_u^\prime(r)}{r^2}h_u^2(r)\,dr=\frac{4\pi}{3}\left[\frac{h_u^3(r)}{r^2}\right]_\varepsilon^T+\frac{8\pi}{3}\int_\varepsilon^T\frac{h_u^3(r)}{r^3}\,dr .
	\end{eqnarray*}
	Letting $\varepsilon\to0$ and $T\to\infty$, the boundary terms vanish by the first part of the proof, and both integrals converge by monotone convergence, since their integrands are nonnegative. Together with \eqref{l1}, this concludes the proof.
\end{proof}

Lemma \ref{l0} suggests the following definition. Let $\mathcal{E}(\R^2)$ be the space of all weakly differentiable radial functions $u$ such that
\[
\int_{\R^2}|\nabla u|^2dx + \int_0^\infty\frac{h_u^3(r)}{r^3}\,dr<\infty.
\]
Since $h_u(\rho)=\frac{1}{4\pi}\,\|u\|_{L^2(B_\rho)}^2$, the quantity $\|u\|_C$ defined below is a constant multiple of the norm of the function $\rho\mapsto\|u\|_{L^2(B_\rho)}$ in $L^6((0,\infty),\rho^{-3}d\rho)$. Since the map $u\mapsto\left(\rho\mapsto\|u\|_{L^2(B_\rho)}\right)$ is sublinear and the norm of $L^6((0,\infty),\rho^{-3}d\rho)$ is monotone on nonnegative functions, $\|\cdot\|_C$ is convex, and hence so is its sixth power. In particular, $\mathcal{E}(\R^2)$ is a vector space. Let us define the map $\|\cdot\|_C:\mathcal{E}(\R^2)\to\R$ given by
\[
\|u\|_C:=\left(\frac{8\pi}{3}\int_0^\infty\frac{h_u^3(r)}{r^3}\,dr\right)^{1/6},
\]
for $u\in\mathcal{E}(\R^2)$. The normalizing factor $8\pi/3$ is the constant in Lemma \ref{l0}, so
\[
\|u\|_C^6=\int_{\R^2}\frac{u^2(x)}{|x|^2}\left(\int_0^{|x|}\frac{s}{2}u^2(s)ds\right)^2dx=\int_{\R^2}\frac{h_u^2(|x|)}{|x|^2}u^2(x)\,dx
\]
for all $u\in\mathcal{E}(\R^2)$, which is the definition of $\|\cdot\|_C$ given in the introduction. Equivalently, $\int_0^\infty u^2\,h_u^2\,r^{-1}\,dr=\frac{1}{2\pi}\,\|u\|_C^6$. We have the following.
\begin{proposition}
	The map $u\mapsto \|u\|_C$ is a norm on $\mathcal{E}(\R^2)$.
\end{proposition}
\begin{proof}
	Positive definiteness holds since $\|u\|_C=0$ forces $h_u\equiv0$, i.e., $u=0$ a.e., and homogeneity is clear. The triangle inequality follows from homogeneity and the convexity of $\|\cdot\|_C$ noted above, since
	\[
	\|u+v\|_C=2\left\|\frac{u+v}{2}\right\|_C\le\|u\|_C+\|v\|_C\quad\forall u,v\in\mathcal{E}(\R^2).
	\]
\end{proof}
We endow $\mathcal{E}(\R^2)$ with the norm
\[
\|u\|=\left[\int_{\R^2}|\nabla u|^2dx+\left(\frac{8\pi}{3}\int_0^\infty\frac{h_u^3(r)}{r^3}\,dr\right)^{1/3}\right]^{1/2}
\]

\begin{remark}\label{rem-energy-space}
	By Lemma \ref{l0}, the Chern--Simons term $\int_{\R^2}h_u^2(|x|)\,|x|^{-2}\,u^2\,dx$ is finite for every $u\in\mathcal{E}(\R^2)$. Conversely, let $u$ be a weakly differentiable radial function such that $\nabla u\in L^2(\R^2)$ and this term is finite. Then $u\in H^1_{\text{loc}}(\R^2)\subset L^4_{\text{loc}}(\R^2)$, so H\"older's inequality gives
	\[
	h_u(\varepsilon)\le\frac{\varepsilon}{2\sqrt{2}}\left(\int_0^\varepsilon s\,u^4(s)\,ds\right)^{1/2}
	\]
	and hence $h_u^3(\varepsilon)/\varepsilon^2\to0$ as $\varepsilon\to0$. Integrating by parts as in the proof of Lemma \ref{l0}, we get
	\[
	\frac{8\pi}{3}\int_\varepsilon^T\frac{h_u^3(r)}{r^3}\,dr=4\pi\int_\varepsilon^T\frac{h_u^\prime(r)}{r^2}\,h_u^2(r)\,dr-\frac{4\pi}{3}\left[\frac{h_u^3(r)}{r^2}\right]_\varepsilon^T\le\int_{\R^2}\frac{h_u^2(|x|)}{|x|^2}\,u^2\,dx+\frac{4\pi}{3}\,\frac{h_u^3(\varepsilon)}{\varepsilon^2}
	\]
	for $0<\varepsilon<T<\infty$, and letting $\varepsilon\to0$ and $T\to\infty$ shows that $u\in\mathcal{E}(\R^2)$. Thus, $\mathcal{E}(\R^2)$ is precisely the set of weakly differentiable radial functions for which the Dirichlet integral and the Chern--Simons term are both finite. Since $\mathcal{E}(\R^2)\subset L^4(\R^2)$ by Proposition \ref{prop-emb1} below, it coincides with the set of radial functions $u\in L^4(\R^2)$ with $\nabla u\in L^2(\R^2)$ and finite Chern--Simons term considered in \cite{MR4290378,MR4831748}.
\end{remark}

\subsection{Completeness and uniform convexity of $\mathcal{E}(\R^2)$}
By the previous subsection, $(\mathcal{E}(\R^2),\|\cdot\|)$ is a normed vector space. In this subsection we show that it is a uniformly convex Banach space. We will need the following Clarkson type inequality.
\begin{lemma}\label{un1}
	Let $u,v\in\mathcal{E}(\R^2)$. Then
	\[
	\left\|\frac{u+v}{2}\right\|_C^6+\left\|\frac{u-v}{2}\right\|_C^6\leq\frac{1}{2}\left(\|u\|_C^6+\|v\|_C^6\right).
	\]
\end{lemma}
\begin{proof}
	Let $w,z\in\mathcal{E}(\R^2)$. Notice that
	\begin{equation}\label{l3}
		\begin{split}
			\int_0^rs(w+z)^2ds=\int_0^rsw^2ds+\int_0^rsz^2ds+2\int_0^rswzds
		\end{split}
	\end{equation}
	and
	\begin{equation}\label{l4}
		\begin{split}
			\int_0^rs(w-z)^2ds=\int_0^rsw^2ds+\int_0^rsz^2ds-2\int_0^rswzds.
		\end{split}
	\end{equation}
	Using the identity
	\[
	(a+b)^3+(a-b)^3=2a^3+6ab^2
	\]
	for all $a,b\in\R$ together with \eqref{l3} and \eqref{l4}, one gets, after setting $a=\int_0^rsw^2ds+\int_0^rsz^2ds$ and $b=2\int_0^rswzds$
	\begin{equation}\label{l5}
		\begin{split}
			&\left(\int_0^rs(w+z)^2ds\right)^3+\left(\int_0^rs(w-z)^2ds\right)^3\\
			&=2\left(\int_0^rsw^2ds+\int_0^rsz^2ds\right)^3
			+24\left(\int_0^rs(w^2+z^2)ds\right)\left(\int_0^rswzds\right)^2\\
			&\ge 2\left(\int_0^rsw^2ds\right)^3+2\left(\int_0^rsz^2ds\right)^3.
		\end{split}
	\end{equation}
	Dividing \eqref{l5} by $r^3$, and then integrating over $\R_{\geq0}$ one gets
	\begin{equation}\label{l6}
		\begin{split}
			&\int_0^\infty\left(\int_0^rsw^2ds\right)^3\frac{dr}{r^3}+\int_0^\infty\left(\int_0^rsz^2ds\right)^3\frac{dr}{r^3}\\
			&\leq\frac{1}{2}\left[\int_0^\infty\left(\int_0^rs(w+z)^2ds\right)^3\frac{dr}{r^3}+\int_0^\infty\left(\int_0^rs(w-z)^2ds\right)^3\frac{dr}{r^3}\right],
		\end{split}
	\end{equation}
	which shows, after multiplying both sides of \eqref{l6} by $\pi/3$, that 
	\[
	\|w\|_C^6+\|z\|_C^6\leq\frac{1}{2}\left(\|w+z\|_C^6+\|w-z\|_C^6\right).
	\] 
	Now, after setting $w=(u+v)/2$ and $z=(u-v)/2$, one gets
	\[
	\left\|\frac{u+v}{2}\right\|_C^6+\left\|\frac{u-v}{2}\right\|_C^6\leq\frac{1}{2}\left(\|u\|_C^6+\|v\|_C^6\right)
	\]
	which completes the proof.
\end{proof}

The following local embedding is essential to prove completeness. Indeed, since $L^2_{\text{loc}}(\R^2)$ is a complete (Fr\'echet) space, any Cauchy sequence in $\mathcal{E}(\R^2)$ will automatically provide one in $L^2_{\text{loc}}$, consequently giving us the natural candidate for the limit of the sequence.

\begin{lemma}\label{l1-emb0}
	There exists a constant $K>0$ such that 
	\[
	\|u\|_{L^2(B_R)}\le KR^{1/3}\|u\|_C,\quad\forall u\in\mathcal{E}(\R^2),
	\]
	for all $R>0$. In particular, $\mathcal{E}(\R^2)$ is continuously embedded in $L^2_{\text{loc}}(\R^2)$.
\end{lemma}
\begin{proof}
	We have
	\begin{eqnarray*}
		\|u\|_{C}^6=\frac{8\pi}{3}\int_0^\infty r^{-3}h_u^3(r)\,dr&\ge&\int_R^\infty r^{-3}h_u^3(r)\,dr\\
		&\ge& h_u^3(R)\int_R^\infty r^{-3}\,dr=\frac{h_u^3(R)R^{-2}}{2}=\frac{\|u\|_{L^2(B_R)}^6}{2(4\pi)^3}R^{-2},
	\end{eqnarray*}
	which completes the proof.
\end{proof}

\begin{proposition}\label{uni-convex}
	The space $(\mathcal{E}(\R^2),\|\cdot\|)$  is a uniformly convex Banach space.
\end{proposition}
\begin{proof}
	Let $\tilde{\mathcal{E}}(\R^2)$ denote the completion of $(\mathcal{E}(\R^2),\|\cdot\|_C)$. Since the Clarkson type inequality of Lemma \ref{un1} passes to $\tilde{\mathcal{E}}(\R^2)$ by density and continuity of the norm, $\tilde{\mathcal{E}}(\R^2)$ is a uniformly convex Banach space. Now, define the map $T:\mathcal{E}(\R^2)\to\tilde{\mathcal{E}}(\R^2)\oplus_{2} L^2(\R^2;\R^2)$ given by
	\[
	T(u)=(u,\nabla u).
	\]
	Then $T$ is an isometry. Since the $\ell^2$-direct sum $\tilde{\mathcal{E}}(\R^2)\oplus_{2} L^2(\R^2;\R^2)$ of two uniformly convex spaces is uniformly convex \cite{Day1941}, it follows that $\mathcal{E}(\R^2)$ is uniformly convex. Now we prove that it is a complete space. Let $\left\{u_j\right\}_{j\in\N}\subset\mathcal{E}(\R^2)$ be a Cauchy sequence. Then it follows that $u_j\to u$ in $L^2_{\text{loc}}(\R^2)$ by Lemma \ref{l1-emb0} for some $u\in L^2_{\text{loc}}(\R^2)$, and $\nabla u_j\to V$ in $L^2(\R^2;\R^2)$ for some $V\in L^2(\R^2;\R^2)$. We may assume that $u_j(x)\to u(x)$ for almost every $x\in\R^2$ for a renamed subsequence. In particular, $u$ is radial. For every $\varphi\in C_c^\infty(\R^2)$ and $i=1,2$, the $L^2_{\text{loc}}$ convergence gives $\int_{\R^2}u\,\partial_i\varphi\,dx=\lim_j\int_{\R^2}u_j\,\partial_i\varphi\,dx=-\lim_j\int_{\R^2}\partial_iu_j\,\varphi\,dx=-\int_{\R^2}V_i\varphi\,dx$, so $u$ is weakly differentiable and $\nabla u=V$. Moreover $h_{u_j}(r)\to h_u(r)$ and $h_{u_j-u_k}(r)\to h_{u_j-u}(r)$ (as $k\to\infty$) for every $r>0$. It only remains to prove that $u\in\mathcal{E}(\R^2)$ and $\|u_j-u\|_C\to0$. It follows from Fatou's lemma that
	\[
	\int_0^\infty\frac{h_u^3(r)}{r^3}\,dr\le\liminf_{j\to\infty}\int_0^\infty\frac{h^3_{u_j}(r)}{r^3}\,dr<\infty
	\] 
	which implies that $u\in\mathcal{E}(\R^2)$. Now, let $\varepsilon>0$ and $N\in\N$ large enough so that if $j,k>N$ then $\|u_j-u_k\|_C<\varepsilon$. Then, for any $j>N$ one has
	\begin{eqnarray*}
		\int_0^\infty\frac{h_{u_j-u}^3(r)}{r^3}\,dr\le\liminf_{k\to\infty}\int_0^\infty\frac{h_{u_j-u_k}^3(r)}{r^3}\,dr\le \frac{3}{8\pi}\varepsilon^6,
	\end{eqnarray*}
	by Fatou's lemma again, which concludes the proof.
\end{proof}
\subsection{Embeddings into $L^p(\R^2)$ for $p>4$}

In this subsection we begin the study of the embeddings of $\mathcal{E}(\R^2)$. The following lemma gives a uniform decay estimate for the $L^p$ norms of functions in $\mathcal{E}(\R^2)$ outside large balls, which yields not only a continuous embedding but also a compact one.

\begin{lemma}\label{l1-emb}
	Let $p>4$. Then there exists a constant $K>0$ such that
	\[
	\|u\|_{L^p(\R^2\backslash B_R)}\le K\left(R^{-\frac{p-4}{3p}}\|\nabla u\|_{L^2(\R^2)}^{\theta}\|u\|_C^{1-\theta}+R^{-2\frac{p-3}{3p}}\|u\|_C\right)
	\]
	for all $u\in\mathcal{E}(\R^2)$, where $\theta=(p-2)/(2p)$.
\end{lemma}
\begin{proof}
	Let $R>0$ and note that 
	\begin{eqnarray*}
		\R^2\backslash B_R=\bigcup_{j\ge0}A_j,
	\end{eqnarray*}
	where $A_j=B_{2^{j+1}R}\backslash B_{2^jR}$. Note also that
	\[
	\|u\|_{L^p(\R^2\backslash B_R)}=\left(\sum_{j\ge0}\|u\|^p_{L^p(A_j)}\right)^{1/p}\le\sum_{j\ge0}\|u\|_{L^p(A_j)},
	\]
	since $p>1$. Write $r=|x|$ and set
	\[
	v_j(r)=u(2^{j}Rr),\quad 1\le r<2.
	\]
	Also, the Gagliardo--Nirenberg inequality in dimension $1$ on a bounded interval (see \cite{FiorenzaFormicaRoskovecSoudsky2021}) gives a constant $C>0$ such that
	\begin{eqnarray}\label{l4-1}
		\|v_j\|_{L^p(1,2)}\le C\left(\|v_j^\prime\|^\theta_{L^2(1,2)}\|v_j\|^{1-\theta}_{L^2(1,2)}+\|v_j\|_{L^2(1,2)}\right),\quad\forall j\ge0,
	\end{eqnarray}
	where $\theta=\frac{p-2}{2p}$. Notice that
	\begin{eqnarray*}
		\int_{A_j}|u|^pdx&=&2\pi\, 2^{2j}R^2\int_1^2|v_j(r)|^pr\,dr,\nonumber\\
		D_j:=\int_{A_j}|\nabla u|^2\,dx&=&2\pi\int_1^2|v_j^\prime(r)|^2r\,dr,\nonumber\\
		m_j:=\int_{A_j}|u|^2\,dx&=&2\pi\, 2^{2j}R^2\int_1^2|v_j(r)|^2r\,dr.
	\end{eqnarray*}
	Using those equalities, it is easy to see that there exists a constant $C_1>0$ such that
	\begin{eqnarray}\label{l4-2}
		\|u\|_{L^p(A_j)}&\le& C_12^{2j/p}R^{2/p}\|v_j\|_{L^p(1,2)},\nonumber\\
		\|v_j^\prime\|_{L^2(1,2)}&\le& C_1 D_j^{1/2},\nonumber\\
		\|v_j\|_{L^2(1,2)}&\le& C_12^{-j}R^{-1}m_j^{1/2}.
	\end{eqnarray}
	Combining \eqref{l4-1} with \eqref{l4-2}, we get
	\begin{eqnarray}\label{l4-3}
		\|u\|_{L^p(A_j)}\le C_2\left(\left(2^jR\right)^{-\theta}D_j^{\theta/2}m_j^{(1-\theta)/2}+2^{-\frac{p-2}{p}j}R^{-\frac{p-2}{p}}m_j^{1/2}\right)
	\end{eqnarray}
	for some constant $C_2>0$.
	We have
	\begin{eqnarray}\label{l4-4}
		\sum_{j\ge0}D_j=\sum_{j\ge0}\|\nabla u\|_{L^2(A_j)}^2\le\|\nabla u\|_{L^2(\R^2)}^2,
	\end{eqnarray}
	and
	\begin{eqnarray}\label{l4-5}
		\int_0^\infty\frac{h_u^3(r)}{r^3}\,dr\ge\sum_{j\ge0}\int_{2^{j+1}R}^{2^{j+2}R}r^{-3}h_u^{3}(r)\,dr&\ge&\frac{1}{(4\pi)^3}\sum_{j\ge0}\left(\int_{A_j}|u|^2\right)^3\int_{2^{j+1}R}^{2^{j+2}R}r^{-3}\,dr\nonumber\\
		&=&C_3\sum_{j\ge0}\mu_j
	\end{eqnarray}
	for some constant $C_3>0$, where $\mu_j=2^{-2j}R^{-2}m_j^3$ (here we used that $h_u(r)\ge h_u(2^{j+1}R)=\frac{1}{4\pi}\int_{B_{2^{j+1}R}}u^2\,dx\ge\frac{1}{4\pi}\int_{A_j}u^2\,dx$ for $r\ge2^{j+1}R$). We then have
	\begin{eqnarray}\label{l4-6}
		\sum_{j\ge0}2^{-\theta j}R^{-\theta}D_j^{\theta/2}m_j^{(1-\theta)/2}=R^{-\frac{p-4}{3p}}\sum_{j\ge0}2^{-j\frac{p-4}{3p}}D_j^{\theta/2}\mu_j^{(1-\theta)/6}\nonumber\\
		\le R^{-\frac{p-4}{3p}}\left(\sum_{j\ge0}2^{-j\frac{p-4}{3p}\gamma}\right)^{1/\gamma}\left(\sum_{j\ge0}D_j\right)^{\theta/2}\nonumber\\
		\times\left(\sum_{j\ge0}\mu_j\right)^{(1-\theta)/6}
	\end{eqnarray}
	where the last inequality follows from H\"older's inequality and $\gamma\in(1,2)$ is defined by $1/\gamma+\theta/2+(1-\theta)/6=1$ (note that $-\theta+(1-\theta)/3=(4-p)/(3p)$, which is where the exponent $\frac{p-4}{3p}$ comes from). We also have
	\begin{eqnarray}\label{l4-7}
		\sum_{j\ge0}2^{-\frac{p-2}{p}j}R^{-\frac{p-2}{p}}m_j^{1/2}=R^{-2\frac{p-3}{3p}}\sum_{j\ge0}2^{-2\frac{p-3}{3p}j}\mu_j^{1/6}\nonumber\\
		\le R^{-2\frac{p-3}{3p}}\left(\sum_{j\ge0}2^{-2\frac{p-3}{3p}j\frac{6}{5}}\right)^{5/6}\left(\sum_{j\ge0}\mu_j\right)^{1/6}\nonumber\\
		=R^{-2\frac{p-3}{3p}}C_4\left(\sum_{j\ge0}\mu_j\right)^{1/6}
	\end{eqnarray}
	for some constant $C_4>0$. Combining \eqref{l4-3}, \eqref{l4-4}, \eqref{l4-5} with \eqref{l4-6} and \eqref{l4-7}, we get 
	\begin{eqnarray*}
		\|u\|_{L^p(\R^2\backslash B_R)}\le K\left(R^{-\frac{p-4}{3p}}\|\nabla u\|_{L^2(\R^2)}^{\theta}\|u\|_C^{1-\theta}+R^{-2\frac{p-3}{3p}}\|u\|_C\right)
	\end{eqnarray*}
	for some constant $K>0$.
	
\end{proof}

The following lemma allows us to take advantage of the well-known compact embeddings of $H^1(B_R)$ into Lebesgue spaces.

\begin{lemma}\label{l1-emb-1}
	We have
	\[
	\|u\|_{H^1(B_R)}\le C_R\|u\|,\quad\forall u\in\mathcal{E}(\R^2),
	\]
	for some constant $C_R>0$. In particular, $\mathcal{E}(\R^2)$ is continuously embedded in $H^1_{\text{loc}}(\R^2)$.
\end{lemma}
\begin{proof}
	By the definition of $\|u\|$, it is clear that $\|\nabla u\|_{L^2(B_R)}\le \|u\|$ for all $u\in\mathcal{E}(\R^2)$. So it only remains to prove that $\|u\|_{L^2(B_R)}$ is bounded by $\|u\|$ up to a constant, but this follows from Lemma \ref{l1-emb0}.
\end{proof}

\begin{proposition}\label{compact-emb1}
	$\mathcal{E}(\R^2)$ is compactly embedded in $L^p(\R^2)$ for all $p>4$.
\end{proposition}
\begin{proof}
	The continuous embedding $\mathcal{E}(\R^2)\emb L^p(\R^2)$ is immediate from Lemmas \ref{l1-emb-1}, \ref{l1-emb} together with the Sobolev inequalities in $B_R$. Suppose that $\left\{u_j\right\}_{j\in\N}\subset\mathcal{E}(\R^2)$ is a bounded sequence. Since $\mathcal{E}(\R^2)$ is uniformly convex, it is also reflexive, hence we may assume that $u_j\weak u$ weakly in $\mathcal{E}(\R^2)$ for some $u$. Let $v_j:=u_j-u$ for all $j\in\N$ and notice that
	\begin{eqnarray*}
		\|v_j\|_{L^p(\R^2)}\le\|v_j\|_{L^p(\R^2\backslash B_R)}+\|v_j\|_{L^p(B_R)}.
	\end{eqnarray*}
	Given $\varepsilon>0$, we can choose $R>0$ large enough so that
	\[
	\|v_j\|_{L^p(\R^2\backslash B_R)}<\varepsilon/2
	\]
	for all $j\in\N$, by Lemma \ref{l1-emb}, since $(v_j)$ is bounded in $\mathcal{E}(\R^2)$. Moreover, by Lemma \ref{l1-emb-1} the restriction map $\mathcal{E}(\R^2)\to H^1(B_R)$ is linear and continuous, so $v_j\weak0$ in $H^1(B_R)$, and the Rellich--Kondrachov theorem gives
	\[
	\|v_j\|_{L^p(B_R)}<\varepsilon/2
	\]
	for all large $j$. This concludes the proof.
\end{proof}

\subsection{Radial decay and density of test functions}
We will need the following decay estimate, a Strauss type radial lemma (cf. \cite{MR0454365}) adapted to $\mathcal{E}(\R^2)$.
\begin{proposition}\label{prop4-1}
	There exists a constant $C>0$ such that
	\[
	|u(r)|^2\le\frac{C}{r^{2/3}}\|\nabla u\|_{L^2}\|u\|_C
	\]
	for any $u\in\mathcal{E}(\R^2)$ and $r>0$.
\end{proposition}
\begin{proof}
	Since $u$ is radial and $\int_0^\infty|u^\prime(\rho)|^2\rho\,d\rho<\infty$, the profile $\rho\mapsto u(\rho)$ belongs to $H^1_{\text{loc}}(0,\infty)$. Here and below we always use its locally absolutely continuous representative on $(0,\infty)$. By Proposition \ref{compact-emb1}, there exists a sequence $\left\{r_j\right\}_{j\in\N}\subset(0,\infty)$ with $r_j\to\infty$, such that $|u(r_j)|\to0.$ Integrating from $r$ to $r_j$, applying the Cauchy--Schwarz inequality and letting $j\to\infty$ gives
	\begin{eqnarray*}
		|u(r)|^2=\lim_{j\to\infty}\left(|u(r_j)|^2-2\int_r^{r_j}u(\rho)u^\prime(\rho)\,d\rho\right)\nonumber\\
		\le C\left(\int_r^\infty 2\pi|u^\prime(\rho)|^2\rho \,d\rho\right)^{1/2}\left(\int_r^\infty\frac{u^2(\rho)}{\rho}\,d\rho\right)^{1/2},
	\end{eqnarray*}
	so that, since $\left(\int_r^\infty2\pi|u^\prime(\rho)|^2\rho\,d\rho\right)^{1/2}\le\|\nabla u\|_{L^2(\R^2)}$,
	\begin{eqnarray}\label{lem4-1}
		|u(r)|^2\le C\|\nabla u\|_{L^2(\R^2)}\left(\int_r^\infty\frac{u^2(\rho)}{\rho}\,d\rho\right)^{1/2}.
	\end{eqnarray}
	Recall that $h_u(\rho)=\frac{1}{2}\int_0^\rho su^2(s)\,ds,$ so that
	\[
	h_u^\prime(\rho)=\frac{1}{2}\rho u^2(\rho).
	\]
	Then $u^2(\rho)/\rho=2h_u^\prime(\rho)/\rho^2$. By Lemma \ref{l1-emb0} we have
	\[
	h_u(\rho)\le K\rho^{2/3}\|u\|_C^2,
	\]
	so that
	\[
	\frac{h_u(\rho)}{\rho^2}\to0
	\]
	as $\rho\to\infty.$ Combining these facts, integration by parts gives
	\begin{eqnarray*}
		\int_r^\infty\frac{u^2(\rho)}{\rho}\,d\rho=2\int_r^\infty\frac{h_u^\prime(\rho)}{\rho^2}\,d\rho&=&-\frac{2h_u(r)}{r^2}+4\int_r^\infty\frac{h_u(\rho)}{\rho^3}\,d\rho\\
		&\le& \frac{K_1}{r^{4/3}}\|u\|_C^2,
	\end{eqnarray*}
	for some constant $K_1>0$. This together with \eqref{lem4-1} gives
	\begin{eqnarray*}
		|u(r)|^2\le C\|\nabla u\|_{L^2(\R^2)}\left(\frac{K_1}{r^{4/3}}\|u\|_C^2\right)^{1/2}=\frac{C\sqrt{K_1}}{r^{2/3}}\|\nabla u\|_{L^2}\|u\|_C,
	\end{eqnarray*}
	for some constant $C>0$, which concludes the proof.
\end{proof}

We will need the following truncation result.
\begin{lemma}\label{density1}
	Let $\xi:[0,\infty)\to[0,1]$ be a smooth function such that $\xi\equiv1$ on $[0,1/3]$, $\xi\equiv0$ on $[2/3,\infty)$ and $|\xi^\prime|\le 4$. For $u\in\mathcal{E}(\R^2)$ and $R>0$, set $\xi_R(x)=\xi(|x|/R)$ and $u^{(R)}=\xi_R u$. Then $u^{(R)}\in\mathcal{E}(\R^2)$ is a radial function with compact support and $u^{(R)}\to u$ in $\mathcal{E}(\R^2)$ as $R\to\infty$. 
\end{lemma}
\begin{proof}
	Since $\xi_R\equiv1$ on $B_{R/3}$ and $0\le1-\xi_R\le1$,
	\begin{eqnarray*}
		\|u-u^{(R)}\|^6_C=\frac{1}{24\pi^2}\int_{0}^\infty\rho^{-3}\left(\int_{B_\rho}\left|(1-\xi_R)u\right|^2dy\right)^3\,d\rho\le\frac{8\pi}{3}\int_{R/3}^\infty\rho^{-3}h_u^3(\rho)\,d\rho,
	\end{eqnarray*}
	where we used that $h_w(\rho)=\frac{1}{4\pi}\int_{B_\rho}w^2\,dy$ for radial $w$. This shows that
	\begin{eqnarray}\label{l41-0}
		\|u-u^{(R)}\|_C^6\to0
	\end{eqnarray}
	as $R\to\infty$. Now, since
	\[
	\nabla (u-u^{(R)})=(1-\xi_R)\nabla u-u\nabla\xi_R,
	\]
	we have
	\begin{eqnarray}\label{l41-1}
		\|\nabla (u-u^{(R)})\|_{L^2(\R^2)}\le\|(1-\xi_R)\nabla u\|_{L^2(\R^2)}+\|u\nabla\xi_R\|_{L^2(\R^2)}.
	\end{eqnarray}
	Note that $(1-\xi_R)|\nabla u|\to0$ a.e. in $\R^2$ and $(1-\xi_R)^2|\nabla u|^2\le|\nabla u|^2\in L^1(\R^2)$. Consequently
	\begin{eqnarray}\label{l41-2}
		\|(1-\xi_R)\nabla u\|^2_{L^2(\R^2)}=\int_{\R^2}(1-\xi_R)^2|\nabla u|^2\,dx\to0
	\end{eqnarray}
	as $R\to\infty$ by the dominated convergence theorem. Moreover, by Proposition \ref{prop4-1} we have $u^2(r)\le Kr^{-2/3}\|\nabla u\|_{L^2(\R^2)}\|u\|_C$. Since also $|\nabla\xi_R|=|(1/R)\,\xi^\prime(|x|/R)|\le(4/R)\,1_{B_{2R/3}\backslash B_{R/3}}$, we have
	\begin{eqnarray*}
		\|u\nabla\xi_R\|_{L^2(\R^2)}^2\le\frac{16}{R^2}\int_{B_{2R/3}\backslash B_{R/3}}u^2(x)\,dx=\frac{C_1}{R^2}\int_{R/3}^{2R/3}u^2(r)r\,dr\nonumber\\
		\le \frac{K_1}{R^2}\|\nabla u\|_{L^2(\R^2)}\|u\|_C\int_{R/3}^{2R/3}r^{1/3}\,dr\nonumber\\
		=\frac{K_2}{R^{2/3}}\|\nabla u\|_{L^2(\R^2)}\|u\|_C
	\end{eqnarray*}
	for some constant $K_2>0$. Consequently,
	\begin{eqnarray}\label{l41-3}
		\|u\nabla\xi_R\|_{L^2(\R^2)}\to0
	\end{eqnarray}
	as $R\to\infty.$ Combining \eqref{l41-3} and \eqref{l41-2} with \eqref{l41-1}, we get that
	\begin{eqnarray}\label{l41-4}
		\|\nabla(u-u^{(R)})\|_{L^2(\R^2)}\to0
	\end{eqnarray}
	as $R\to\infty$. Now, combining \eqref{l41-0} with \eqref{l41-4} completes the proof.
\end{proof}

We will need the following local estimate.

\begin{lemma}\label{density2}
	Let $s>3$. Then for any $R>0$,
	\[
	\|u\|_C\le K_R\|u\|_{L^s(B_R)}
	\]
	for all $u\in\mathcal{E}(\R^2)$ with $\text{supp}\,u\subset B_R$, for some constant $K_R>0$.
\end{lemma}
\begin{proof}
	H\"older's inequality gives us
	\begin{eqnarray}\label{l51-0}
		h_u(\rho)=\frac{1}{4\pi}\|u\|_{L^2(B_\rho)}^2\le K\|u\|_{L^s(B_\rho)}^2\rho^{2(1-2/s)}\le K\rho^{2(1-2/s)}\|u\|^2_{L^s(B_R)}
	\end{eqnarray}
	for $0<\rho<R$. And
	\begin{eqnarray}\label{l51-1}
		h_u(\rho)=\frac{1}{4\pi}\|u\|_{L^2(B_R)}^2\le K R^{2(1-2/s)}\|u\|_{L^s(B_R)}^2
	\end{eqnarray}
	for $\rho\ge R$. Combining \eqref{l51-0} and \eqref{l51-1} gives us
	\begin{eqnarray*}
		\|u\|_{C}=\left(\frac{8\pi}{3}\int_0^\infty\frac{h_u^3(\rho)}{\rho^3}\,d\rho\right)^{1/6}=\left(\frac{8\pi}{3}\int_0^R\frac{h_u^3(\rho)}{\rho^3}\,d\rho+\frac{8\pi}{3}\int_R^\infty\frac{h_u^3(\rho)}{\rho^3}\,d\rho\right)^{1/6}\\
		\le K\|u\|_{L^s(B_R)}\left(\int_0^R\rho^{6(1-2/s)-3}\,d\rho+R^{6(1-2/s)}\int_{R}^\infty\rho^{-3}\,d\rho\right)^{1/6}
	\end{eqnarray*}
	and both integrals converge since $6(1-2/s)-2>0$, and $K>0$ is some constant. This concludes the proof. 
\end{proof}

\begin{lemma}\label{conv-den}
	Let $\varphi\in C_c^\infty(B_1)$ be a radial function with $\varphi\ge0$ and $\int\varphi=1$. For $u\in\mathcal{E}(\R^2)$ with compact support and $\varepsilon>0$, set $\varphi_\varepsilon(x)=\varepsilon^{-2}\varphi(x/\varepsilon)$ and $u^\varepsilon=u\star\varphi_\varepsilon$. Then $u^\varepsilon\in C_{c,\text{rad}}^\infty(\R^2)$ and $u^\varepsilon\to u$ in $\mathcal{E}(\R^2)$ as $\varepsilon\to0$.
\end{lemma}
\begin{proof}
	Let $s>4$ and $R>0$ large enough so that $\text{supp}\,u\subset B_{R/2}$. Then $\text{supp}\, u^\varepsilon\subset B_{R/2+\varepsilon}$ for $\varepsilon<R/2$. Since $u\in H^1(B_R)$ by Lemma \ref{l1-emb-1} and $u$ has compact support in $B_R$, $u^\varepsilon\to u$ in $H^1(B_R)$ as $\varepsilon\to0$, in particular, $\|\nabla (u^\varepsilon-u)\|_{L^2(\R^2)}\to0$. Since $H^1(B_R)$ is continuously embedded in $L^s(B_R)$, then $u^\varepsilon\to u$ in $L^s(B_R)$ and hence $\|u^\varepsilon-u\|_C\to0$ by Lemma \ref{density2}. This concludes the proof.
\end{proof}

We can now prove the following.
\begin{theorem}\label{density-radial}
	$C_{c,\text{rad}}^\infty(\R^2)$ is dense in $\mathcal{E}(\R^2)$.
\end{theorem}
\begin{proof}
	Let $u\in\mathcal{E}(\R^2)$. Given $\delta>0$, there exists $R_\delta>0$ such that $\|u-u^{(R_\delta)}\|<\delta/2$ by Lemma \ref{density1}. We can also choose $\varepsilon>0$ such that $\|(u^{(R_\delta)})^\varepsilon-u^{(R_\delta)}\|<\delta/2$ by Lemma \ref{conv-den}. Then $(u^{(R_\delta)})^\varepsilon\in C_{c,\text{rad}}^{\infty}(\R^2)$, and the triangle inequality gives $\|(u^{(R_\delta)})^\varepsilon-u\|<\delta$.
\end{proof}

\subsection{The $L^4$ inequality}

We now turn to the endpoint $p=4$, where the embedding is still continuous but no longer compact (see Remark \ref{rem-borderline}). The following inequality was proved for functions in $H^1_{\text{rad}}(\R^2)$ by Byeon, Huh, and Seok \cite[Proposition 2.4]{MR2948224} and extended to radial functions $u\in L^4(\R^2)$ with $\nabla u\in L^2(\R^2)$ by Azzollini and Pomponio \cite[Proposition 2.1]{MR4290378}. We include a short proof for functions in $\mathcal{E}(\R^2)$ for the convenience of the reader and since the identity \eqref{emb3} obtained in the course of the proof will be used again later (see Lemma \ref{cp2}). In Section \ref{sec:pure-power} we will show that the constant $4$ is optimal and determine all extremals (see Proposition \ref{opt12-const}).

\begin{proposition}\label{prop-emb1}
	We have that
	\begin{eqnarray*}
		\int_{\R^2}|u|^4dx\leq4\|u\|_{C}^3\|\nabla u\|_{L^2(\R^2)}
	\end{eqnarray*}
	for all $u\in\mathcal{E}(\R^2)$. In particular, $\mathcal{E}(\R^2)\emb L^4(\R^2)$.
\end{proposition}
\begin{proof}
	Let $u\in C_{c,\text{rad}}^\infty(\R^2)$ and
	\[
	h_u(r)=\int_0^r\frac{1}{2}su^2(s)\,ds.
	\]
	Then since $u$ is radial, one gets
	\begin{eqnarray}\label{emb1}
		\int_{\R^2}|u|^4dx=2\pi\int_0^\infty ru^4(r)dr.
	\end{eqnarray}
	Since 
	\begin{eqnarray}\label{useful0}
		h_u^\prime(r)=\frac{1}{2}ru^2(r)
	\end{eqnarray}
	we also have 
	\begin{eqnarray}\label{emb2}
		\int_0^\infty ru^4(r)dr=\int_0^\infty 2u^2(r)h_u^\prime(r)dr.
	\end{eqnarray}
	Integrating \eqref{emb2} by parts using the fact that $u$ has compact support, one gets
	\begin{eqnarray}\label{emb3}
		\int_0^\infty ru^4(r)dr=-4\int_0^\infty u(r)u^\prime(r)h_u(r)dr.
	\end{eqnarray}
	Notice that, by H\"older's inequality
	\begin{eqnarray*}
		-\int_0^\infty u(r)u^\prime(r)h_u(r)dr&\le&\left|\int_0^\infty u(r)u^\prime(r)h_u(r)dr\right|\le\int_0^\infty \frac{|u(r)|h_u(r)}{r^{1/2}}|u^\prime(r)|r^{1/2}dr\nonumber\\
		&\leq&\left(\int_0^\infty\frac{u^2(r)h_u^2(r)}{r}dr\right)^{1/2}\left(\int_0^\infty|u^\prime(r)|^2rdr\right)^{1/2}.
	\end{eqnarray*}
	This combined with \eqref{emb3} gives
	\begin{eqnarray}\label{emb4}
		\int_0^\infty ru^4(r)dr\leq4\left(\int_0^\infty\frac{u^2(r)h_u^2(r)}{r}dr\right)^{1/2}\left(\int_0^\infty|u^\prime(r)|^2rdr\right)^{1/2}.
	\end{eqnarray}
	Now, note that
	\begin{eqnarray}\label{emb5}
		\left(\frac{h_u^3(r)}{r^2}\right)^\prime=3\frac{h_u^2(r)h_u^\prime(r)}{r^2}-2\frac{h_u^3(r)}{r^3}\nonumber\\
		=\frac{3}{2}\frac{h_u^2(r)u^2(r)}{r}-2\frac{h_u^3(r)}{r^3}
	\end{eqnarray}
	by \eqref{useful0}.
	After integrating both sides of \eqref{emb5}, using the fact that $u\in C_c^\infty(\R^2)$, one gets
	\begin{eqnarray*}
		0=\frac{3}{2}\int_0^\infty\frac{u^2(r)h_u^2(r)}{r}dr-2\int_0^\infty\frac{h_u^3(r)}{r^3}dr,
	\end{eqnarray*}
	which yields
	\begin{eqnarray}\label{emb6}
		\int_0^\infty\frac{u^2(r)h_u^2(r)}{r}dr=\frac{4}{3}\int_0^\infty\frac{h_u^3(r)}{r^3}dr=\frac{1}{2\pi}\|u\|_{C}^6
	\end{eqnarray}
	by the definition of $\|\cdot\|_C$. Combining \eqref{emb4} and \eqref{emb6} we have
	\begin{eqnarray*}
		\int_{\R^2}|u|^4dx\leq 4\|u\|_C^3\|\nabla u\|_{L^2(\R^2)}.
	\end{eqnarray*}
	Finally, let $u\in\mathcal{E}(\R^2)$ and take $\varphi_n\in C_{c,\text{rad}}^\infty(\R^2)$ with $\varphi_n\to u$ in $\mathcal{E}(\R^2)$ (Theorem \ref{density-radial}). By Lemma \ref{l1-emb0}, $\varphi_n\to u$ in $L^2_{\text{loc}}(\R^2)$, hence a.e. along a subsequence, and Fatou's lemma gives $\int_{\R^2}u^4\,dx\le\liminf_{n\to\infty}4\|\varphi_n\|_C^3\|\nabla\varphi_n\|_{L^2(\R^2)}=4\|u\|_C^3\|\nabla u\|_{L^2(\R^2)}$.
\end{proof}

\begin{corollary}\label{Lp embed}
	$\mathcal{E}(\R^2)\hookrightarrow L^p(\R^2)$ continuously for all $p\geq4$.
\end{corollary}
\begin{proof}
	This follows from Propositions \ref{compact-emb1} and \ref{prop-emb1}.
\end{proof}

The following lemma will also be useful.

\begin{lemma}\label{lem2}
	We have
	\[
	|u(r)|^3r\leq\dfrac{3}{2\pi}\|u\|_{L^4(\R^2)}^2\|\nabla u\|_{L^2(\R^2)},\quad\forall r>0,
	\]
	for all radial $u\in C_c^\infty(\R^2)$.
\end{lemma}
\begin{proof}
	Let $u\in C_c^\infty(\R^2)$ be a radial function, and notice that
	\begin{eqnarray*}
		\left(u(r)^3\right)^\prime=3u(r)^2u^\prime(r).
	\end{eqnarray*}
	Integrating both sides of the above identity over $(r,+\infty)$, using the fact that $u$ has compact support, one gets
	\begin{eqnarray*}
		|u(r)|^3&=&3\left|\int_r^\infty u(s)^2u^\prime(s)ds\right|\nonumber\\
		&\leq&3\left(\int_r^\infty u^4(s)ds\right)^{1/2}\left(\int_r^\infty(u^\prime(s))^2ds\right)^{1/2},
	\end{eqnarray*}
	which gives
	\begin{eqnarray*}
		|u(r)|^3r\leq3\left(\int_r^\infty u^4(s)sds\right)^{1/2}\left(\int_r^\infty(u^\prime(s))^2sds\right)^{1/2},
	\end{eqnarray*}
	which, since
	\[
	\left(\int_r^\infty u^4(s)s\,ds\right)^{1/2}\le\frac{1}{\sqrt{2\pi}}\|u\|_{L^4(\R^2)}^2\quad\text{and}\quad\left(\int_r^\infty(u^\prime(s))^2s\,ds\right)^{1/2}\le\frac{1}{\sqrt{2\pi}}\|\nabla u\|_{L^2(\R^2)},
	\]
	yields
	\begin{eqnarray*}
		|u(r)|^3r\leq\dfrac{3}{2\pi}\|u\|_{L^4(\R^2)}^2\|\nabla u\|_{L^2(\R^2)}.
	\end{eqnarray*}
\end{proof}

\begin{remark}\label{lem2E}
	Every $u\in\mathcal{E}(\R^2)$ has a representative that is continuous on $(0,\infty)$ (as a function of $r=|x|$), since radial $H^1_{\text{loc}}$ functions are locally absolutely continuous in $r$ on $(0,\infty)$. We always use this representative. With this convention, the inequality of Lemma \ref{lem2} holds for every $u\in\mathcal{E}(\R^2)$. Indeed, if $\varphi_n\in C_{c,\text{rad}}^\infty(\R^2)$ and $\varphi_n\to u$ in $\mathcal{E}(\R^2)$ (Theorem \ref{density-radial}), then $\varphi_n\to u$ in $L^4(\R^2)$ by Proposition \ref{prop-emb1}, and $\varphi_n\to u$ in $H^1$ of every annulus by Lemma \ref{l1-emb-1}, hence uniformly on compact subsets of $(0,\infty)$ by the one-dimensional Sobolev embedding. In particular, by Proposition \ref{prop-emb1},
	\begin{equation}\label{lem2E-1}
		\sup_{|x|\ge R}|u(x)|\le\left(\frac{3}{2\pi R}\right)^{1/3}\left(4\|u\|_C^3\|\nabla u\|_{L^2}\right)^{1/6}\|\nabla u\|_{L^2}^{1/3}\le C R^{-1/3}\|u\|\qquad\forall u\in\mathcal{E}(\R^2),\ R>0.
	\end{equation}
\end{remark}

\subsection{Embeddings into weighted Lebesgue spaces}
For any $q\geq1$ and $\sigma\in\R$, we denote the weighted Lebesgue space
\[
L^q_{\sigma}(\R^2)=\left\{u:\R^2\to\R:u\text{ is measurable and }\int_{\R^2}\frac{|u|^q}{|x|^\sigma}dx<+\infty\right\}
\]
with norm given by
\[
\|u\|_{L^q_\sigma(\R^2)}=\left(\int_{\R^2}\frac{|u|^q}{|x|^\sigma}dx\right)^{1/q}.
\]
In this subsection we investigate for which pairs $(q,\sigma)$ we have a compact embedding $\mathcal{E}(\R^2)\hookrightarrow L_\sigma^q(\R^2)$. Notice that by Lemma \ref{l1-emb0} we have that
\begin{eqnarray}\label{wemb1}
	\int_{\mathcal{A}_R}u^2dx\leq C\|u\|_{C}^{2}R^{2/3}
\end{eqnarray}
for all $u\in\mathcal{E}(\R^2)$, where $\mathcal{A}_R=\left\{x\in\R^2:R<|x|<2R\right\}.$

\begin{proposition}[Weighted embeddings]\label{w-emb}
	Let $0\le \sigma<2$ and $q\ge 1$. If
	\[
	q>\max\left\{4-3\sigma,\;3-\frac{3}{2}\sigma\right\},
	\]
	then $\mathcal{E}(\R^2)$ is compactly embedded in
	$L_{\sigma}^q(\mathbb R^2)$. In particular we have
	\begin{eqnarray}\label{w-emb0}
		\int_{\R^2\setminus B_R(0)}\frac{|u|^q}{|x|^{\sigma}}\le\begin{cases}
			C R^{-(\frac{2q}{3}+\sigma-2)}\|u\|^q,\quad&\text{if}\quad3-\frac{3\sigma}{2}<q\quad \text{and}\quad 1\le q\le 2,\\
			C R^{\frac{4-q}{3}-\sigma}\|u\|^q,\quad&\text{if}\quad 4-3\sigma<q\quad\text{and}\quad 2\le q\le 4,\\
			CR^{-\sigma}\|u\|^q,\quad&\text{if}\quad 4\le q.
		\end{cases}
	\end{eqnarray}
\end{proposition}

\begin{proof}
	Let $R>0$. First we estimate the integral
	\[
	\int_{B_R(0)}\frac{|u|^q}{|x|^\sigma}dx.
	\]
	Since $\sigma<2$, the function $1/|x|^\sigma$ is locally integrable. Choose $1<p<\min\{2/\sigma,4/(4-q)\}$ (with $2/\sigma:=\infty$ if $\sigma=0$ and $4/(4-q):=\infty$ if $q\ge4$), so that $\sigma p<2$ and $qp^\prime>4$. Then H\"older's inequality gives us
	\begin{eqnarray}\label{we0}
		\int_{B_R(0)}\frac{|u|^q}{|x|^\sigma}dx\leq\left(\int_{B_R(0)}|u|^{q p^\prime}dx\right)^{1/p^\prime}\left(\int_{B_R(0)}|x|^{-\sigma p}\right)^{1/p}
	\end{eqnarray}
	where $p^\prime=p/(p-1)$. Since $qp^\prime>4$, by employing Corollary \ref{Lp embed} one gets
	\[
	\left(\int_{B_R(0)}|u|^{qp^\prime}\right)^{1/p^\prime}\leq C \|u\|^{q}
	\]
	for some constant $C>0$ that does not depend on $R$. This together with \eqref{we0}, and with the fact that $|x|^{-\sigma p}$ is locally integrable yields
	\begin{eqnarray}\label{we-1}
		\int_{B_R(0)}\frac{|u|^q}{|x|^\sigma}dx\leq CR^{2/p-\sigma}\|u\|^q
	\end{eqnarray}
	for some renamed constant $C>0$ that does not depend on $R$.
	
	Now, let us estimate the integral
	\[
	\int_{\R^2\setminus B_R(0)}\frac{|u|^q}{|x|^\sigma}dx.
	\]
	We will separate the computations into three cases, namely $1\leq q\leq 2$, $2\leq q\leq 4$, and $q\geq4$. Let us consider first the case in which $1\leq q\leq2$.
	Let us write
	\[
	\R^2\setminus B_R(0)=\bigcup_{k=0}^\infty A_k, \quad A_k:=\left\{x\in\R^2:R2^k\le|x|<R2^{k+1}\right\}.
	\]
	On $A_k$ we have $|x|^{-\sigma}\leq (R2^k)^{-\sigma}$ so that
	\begin{eqnarray}\label{we1}
		\int_{A_k}\frac{|u|^q}{|x|^\sigma}dx\leq (R2^k)^{-\sigma}\int_{A_k}|u|^qdx.
	\end{eqnarray}
	Since $1\leq q\leq2$, H\"older's inequality gives us
	\begin{eqnarray}\label{we2}
		\int_{A_k}|u|^qdx\leq\left(\int_{A_k}|u|^2dx\right)^{q/2}|A_k|^{1-q/2}\leq C\left(\int_{A_k}u^2dx\right)^{q/2}(R2^k)^{2-q}
	\end{eqnarray}
	for some constant $C>0$. Now, \eqref{we1} and \eqref{we2} together with \eqref{wemb1} give us
	\begin{eqnarray}\label{we3}
		\int_{A_k}\frac{|u|^q}{|x|^\sigma}dx\leq C\|u\|_C^q(R2^k)^{2-\sigma-2q/3}
	\end{eqnarray}
	for some constant $C>0$. \eqref{we3} implies that
	\begin{eqnarray}\label{we-2}
		\int_{\R^2\setminus B_R(0)}\frac{|u|^q}{|x|^\sigma}dx\leq CR^{2-\sigma-2q/3}\|u\|_C^q\sum_{k=0}^\infty\left(2^k\right)^{2-\sigma-2q/3},
	\end{eqnarray}
	and the above series converges if and only if 
	\[
	3-\frac{3\sigma}{2}<q.
	\]
	Suppose now that $2\leq q\le 4$. By H\"older's inequality we have
	\begin{eqnarray}\label{we4}
		\int_{A_k}|u|^qdx\leq\left(\int_{A_k}u^2dx\right)^{(4-q)/2}\left(\int_{A_k}u^4dx\right)^{(q-2)/2}.
	\end{eqnarray}
	Proposition \ref{prop-emb1} implies that
	\[
	\int_{\R^2}u^4dx\leq C\|u\|^4
	\]
	for some constant $C>0$. This together with \eqref{we4} gives
	\begin{eqnarray}\label{we5}
		\int_{A_k}|u|^qdx\leq C\left(\int_{A_k}u^2dx\right)^{(4-q)/2}\|u\|^{2(q-2)}.
	\end{eqnarray}
	Now, \eqref{we5} with \eqref{wemb1} and \eqref{we1} give
	\begin{eqnarray*}
		\int_{A_k}\frac{|u|^q}{|x|^\sigma}dx\leq C \|u\|^q(R2^k)^{(4-q)/3-\sigma}=CR^{(4-q)/3-\sigma}\|u\|^q(2^k)^{(4-q)/3-\sigma},
	\end{eqnarray*}
	which yields
	\begin{eqnarray}\label{we-3}
		\int_{\R^2\setminus B_R(0)}\frac{|u|^q}{|x|^\sigma}dx\leq CR^{(4-q)/3-\sigma}\|u\|^q\sum_{k=0}^{\infty}2^{k\left(\frac{4-q}{3}-\sigma\right)}
	\end{eqnarray}
	and the above series converges if and only if
	\[
	4-3\sigma<q.
	\]
	Now, if $4\leq q$, note that $|x|^{-\sigma}\le R^{-\sigma}$ for all $x\in\R^2\setminus B_R(0)$, then
	\begin{eqnarray}\label{we-4}
		\int_{\R^2\setminus B_R(0)}\frac{|u|^q}{|x|^\sigma}dx\leq R^{-\sigma}\int_{\R^2}|u|^qdx\leq CR^{-\sigma}\|u\|^q
	\end{eqnarray}
	by Corollary \ref{Lp embed}. Combining \eqref{we-1},\eqref{we-2}, \eqref{we-3} and \eqref{we-4}  we have inequality \eqref{w-emb0} and the continuous embedding holds. Let us prove now that such embedding is compact. If $\sigma=0$, then $q>4$ and this is Proposition \ref{compact-emb1}. Hence we may assume $0<\sigma<2$, in which case all the exponents of $R$ in \eqref{w-emb0} are negative. Let $\left\{u_j\right\}_{j\in\N}\subset\mathcal{E}(\R^2)$ be a bounded sequence. Since $\mathcal{E}(\R^2)$ is uniformly convex, and consequently reflexive, there is a function $u\in\mathcal{E}(\R^2)$ such that $u_j\weak u$ for a subsequence. Since $\|u_j-u\|$ is bounded, inequality \eqref{w-emb0} implies that there is some $\gamma>0$ and a constant $C>0$, such that, for any $R>0$
	\[
	\int_{\R^2\setminus B_R(0)}\frac{|u_j-u|^q}{|x|^\sigma}\,dx\le C R^{-\gamma}
	\]
	for all $j\in\N$. Let $\varepsilon>0$ and choose $R>0$ large enough so that
	\[
	\int_{\R^2\setminus B_R(0)}\frac{|u_j-u|^q}{|x|^\sigma}\,dx\le\frac{\varepsilon}{2}
	\]
	for all $j\in\N$. Now, inequality \eqref{we0} implies that
	\[
	\int_{B_R(0)}\frac{|u_j-u|^q}{|x|^\sigma}\,dx\le C R^{2/p-\sigma}\|u_j-u\|_{L^{qp^\prime}(\R^2)}^q.
	\]
	Since the embedding $\mathcal{E}(\R^2)\emb L^{qp^\prime}(\R^2)$ is compact by Proposition \ref{compact-emb1} and $u_j\weak u$, we have $u_j\to u$ in $L^{qp^\prime}(\R^2)$ (along the whole sequence), so that
	\[
	\int_{B_R(0)}\frac{|u_j-u|^q}{|x|^\sigma}\,dx\le\frac{\varepsilon}{2}
	\]
	for all large $j$, and this concludes the proof.
\end{proof}

\begin{proposition}\label{n-emb}
	Let $q\ge1$. If $\sigma\ge2$, then $\mathcal{E}(\R^2)\not\subset L^q_\sigma(\R^2)$. If $q<\max\left\{4-3\sigma,3-\frac{3\sigma}{2}\right\}$, then $\mathcal{E}(\R^2)$ is not continuously embedded in $L^q_\sigma(\R^2)$.
\end{proposition}
\begin{proof}
	Suppose $\sigma\geq2$. Let $u\in C_c^{\infty}(\R^2)$ be a radial function with support in $B_1(0)$ such that $u(0)\neq0$. Then there exists a small $\varepsilon>0$ such that $\inf_{x\in B_{\varepsilon}(0)}|u(x)|>0$. It is clear that $u\in \mathcal{E}(\R^2)$, so that $\|u\|<\infty$. However,
	\[
	\int_{\R^2}\frac{|u|^q}{|x|^\sigma}dx=\int_{B_1(0)}\frac{|u|^q}{|x|^\sigma}dx\geq\inf_{x\in B_\varepsilon(0)}|u(x)|^q\int_{B_{\varepsilon}(0)}\frac{1}{|x|^\sigma}dx=\infty.
	\]
	Suppose now that $q< 4-3\sigma$. Let $\eta\in C_c^\infty(0,1)$, $\eta\neq0$, and define
	\[
	w_R(r)=A_R\eta\left(\frac{r-R}{R^{1/3}}\right)
	\]
	where $A_R=R^{-1/3}$. Set
	\[
	H(r)=\int_0^rs w_R^2(s)ds,
	\]
	so that 
	\[
	\|w_R\|_C^6=\frac{\pi}{3}\int_0^\infty\frac{H^3(r)}{r^3}dr,
	\]
	since $H=2h_{w_R}$. Notice that $w_R$ is supported in $(R,R+R^{1/3})$, so that 
	\[
	H(r)=0,\quad\forall r\in(0,R).
	\]
	Also, it is clear that
	\[
	H(r)\leq\int_{R}^{R+R^{1/3}}s w_R^2(s)ds,
	\]
	which implies that there exists a constant $C>0$ such that
	\[
	H(r)\leq CR^{2/3}
	\]
	uniformly for all $R>0$ large enough (so that $s\leq R+R^{1/3}=R(1+R^{-2/3})\leq CR$ for some constant $C>0$). Then we have that
	\begin{eqnarray}\label{nemb1}
		\|w_R\|^6_C=\frac{\pi}{3}\int_R^\infty\frac{H^3(r)}{r^3}dr\leq CR^2\int_{R}^\infty\frac{1}{r^3}dr=\frac{C}{2}<\infty.
	\end{eqnarray}
	Now, by polar coordinates we have
	\[
	\|\nabla w_R\|^2_{L^2}=2\pi\int_0^\infty|w^\prime_R(r)|^2rdr.
	\]
	We also have that
	\[
	w_R^\prime(r)=\frac{1}{R^{2/3}}\eta^\prime\left(\frac{r-R}{R^{1/3}}\right)
	\]
	so that
	\begin{eqnarray}\label{nemb2}
		\|\nabla w_R\|_{L^2}^2&=&2\pi\int_{R}^{R+R^{1/3}}\frac{1}{R^{4/3}}\left|\eta^\prime\left(\frac{r-R}{R^{1/3}}\right)\right|^2rdr\nonumber\\
		&\leq&\frac{C}{R^{1/3}}\int_R^{R+R^{1/3}}\left|\eta^\prime\left(\frac{r-R}{R^{1/3}}\right)\right|^2dr\leq K
	\end{eqnarray}
	for all $R>0$ large enough and some constant $K>0$. \eqref{nemb1} and \eqref{nemb2} combined imply that the family $w_R$ is uniformly bounded in $\mathcal{E}(\R^2)$ for all large $R>0$. However, notice that
	\begin{eqnarray*}
		\int_{\R^2}\frac{|w_R|^q}{|x|^\sigma}dx=\frac{2\pi}{R^{q/3}}\int_R^{R+R^{1/3}}\left|\eta\left(\frac{r-R}{R^{1/3}}\right)\right|^qr^{1-\sigma}\,dr\geq CR^{(4-q)/3-\sigma}
	\end{eqnarray*}
	for all $R>0$ large. This shows that if $4-3\sigma>q$ then $  \int_{\R^2}\frac{|w_R|^q}{|x|^\sigma}dx$ blows up as $R\to\infty$.
	
	Suppose now that $q<3-3\sigma/2$, and consider the dilation
	\[
	v_R(r)=\frac{1}{R^{2/3}}\eta\left(\frac{r}{R}\right).
	\]
	Then direct computations show that there exists a constant $C>0$ independent of $R>0$ such that
	\[
	\|\nabla v_R\|_{L^2}^2\leq \frac{C}{R^{4/3}},\quad \|v_R\|_C^6\leq C
	\]
	which shows that $\|v_R\|$ is bounded for all large $R>0$. However, direct computations show that
	\[
	\int_{\R^2}\frac{|v_R|^q}{|x|^\sigma}dx\geq C R^{2-\sigma-2q/3}
	\]
	which explodes as $R\to\infty$ since $q<3-3\sigma/2$. In both cases we have found a family bounded in $\mathcal{E}(\R^2)$ whose $L^q_\sigma$ norms are unbounded, so no continuous embedding can exist.
\end{proof}

\begin{remark}\label{rem-borderline}
	Propositions \ref{w-emb} and \ref{n-emb} leave open the borderline case
	\[
	q=\max\left\{4-3\sigma,3-\tfrac32\sigma\right\}.
	\]
	In this case the embedding, if continuous, is not compact. Indeed, the family $(w_R)$ in the proof of Proposition \ref{n-emb} if $\sigma\le2/3$, and the family $(v_R)$ if $\sigma\ge2/3$, is bounded in $\mathcal{E}(\R^2)$ and converges to $0$ in $L^2_{\text{loc}}(\R^2)$, and hence weakly in $\mathcal{E}(\R^2)$, as $R\to\infty$, while its norms in $L^q_\sigma(\R^2)$ stay bounded away from zero. In particular, for $\sigma=0$ and $q=4$ the embedding $\mathcal{E}(\R^2)\emb L^4(\R^2)$ is continuous by Proposition \ref{prop-emb1} but not compact. For $\sigma<0$, the proof of Proposition \ref{n-emb} still shows that there is no continuous embedding when $q<\max\set{4-3\sigma,3-\tfrac32\sigma}$, but compactness for $q>\max\set{4-3\sigma,3-\tfrac32\sigma}$ is left open. These cases are not needed in this paper.
\end{remark}

\subsection{Trudinger--Moser inequality}

The following lemma is well known, see \cite{MR0216286,MR0301504}.

\begin{lemma}\label{lem1}
	Let $\Omega\subset\R^2$ be a smooth bounded domain.
	\begin{enumerate}
		\item If $\beta>0$ and $u\in H_0^1(\Omega)$, then
		\[
		\int_{\Omega}e^{\beta u^2}dx<\infty;
		\]
		\item if $u\in H_0^1(\Omega)$, $\|\nabla u\|_{L^2(\Omega)}^2\leq 1$, and $0<\beta\le4\pi$, then there exists a constant $C(\beta)>0$, which depends only on $\beta$, such that
		\[
		\int_{\Omega}e^{\beta u^2}dx\leq C(\beta)|\Omega|.
		\]
	\end{enumerate}
\end{lemma}
The following result and its proof are adapted from \cite[Lemma 2.4]{MR4502773}. For Trudinger--Moser inequalities in the whole plane for functions in $H^1(\R^2)$, we refer to \cite{MR1163431,Ruf2005}.

\begin{proposition}\label{TM}
	Let $0<\beta<4\pi$ and $\Lambda>0$. There exists a constant $M=M(\beta,\Lambda)>0$ such that
	\[
	\int_{\R^2}\left(e^{\beta u^2}-1-\beta u^2\right)dx\leq M
	\]
	for all $u\in\mathcal{E}(\R^2)$ with $\|\nabla u\|_{L^2}\leq1$ and $\|u\|_C<\Lambda$.
\end{proposition}
\begin{proof}
	It suffices to prove the inequality for radial $u\in C_c^{\infty}(\R^2)$. Indeed, given $u$ as in the statement, take $\varphi_n\in C_{c,\text{rad}}^\infty(\R^2)$ with $\varphi_n\to u$ in $\mathcal{E}(\R^2)$ (Theorem \ref{density-radial}) and set $\psi_n=\varphi_n/\max\{1,\|\nabla\varphi_n\|_{L^2}\}$. Then $\psi_n\to u$ in $\mathcal{E}(\R^2)$, $\|\nabla\psi_n\|_{L^2}\le1$ and, since $\|u\|_C<\Lambda$, also $\|\psi_n\|_C<\Lambda$ for $n$ large. Since $\psi_n\to u$ a.e.\ along a subsequence (Lemma \ref{l1-emb0}) and the integrand is nonnegative, Fatou's lemma transfers the bound to $u$. So let $u\in C_{c,\text{rad}}^\infty(\R^2)$, let $u_0:=u(1)$ be the (constant) value of $u$ on $\partial B_1$, and set $\overline{u}:=(u-u_0)|_{B_1}$. Then $\overline{u}\in H_0^1(B_1)$. By Lemma \ref{lem2} we have that
	\[
	|u_0|\leq\left(\frac{3}{2\pi}\right)^{1/3}\|u\|^{2/3}_{L^4(\R^2)}\|\nabla u\|^{1/3}_{L^2(\R^2)}.
	\]
	Now, let us choose $\varepsilon>0$ so that
	\[
	\beta(1+\varepsilon)<4\pi.
	\]
	Then one gets, by Young's inequality 
	\begin{eqnarray*}
		\int_{B_1}\left(e^{\beta u^2}-1-\beta u^2\right)dx&\leq&\int_{B_1}e^{\beta u^2}dx\nonumber\\
		&\leq&\int_{B_1}e^{\beta(1+\varepsilon^{-1})u_0^2}e^{\beta(1+\varepsilon)\overline{u}^2}dx\nonumber\\
		&=&e^{\beta(1+\varepsilon^{-1})u_0^2}\int_{B_1}e^{\beta(1+\varepsilon)\overline{u}^2}dx\nonumber\\
		&\leq& M_1(\beta,\Lambda)
	\end{eqnarray*}
	for all radial $u\in C_c^\infty(\R^2)$ with $\|\nabla u\|_{L^2}\leq1$ and $\|u\|_C<\Lambda$, since $u_0^2\le(3/(2\pi))^{2/3}(4\Lambda^3)^{1/3}$ by Proposition \ref{prop-emb1}, and by Lemma \ref{lem1} applied to $\overline{u}$ (note that $\|\nabla\overline{u}\|_{L^2(B_1)}\le1$ and $\beta(1+\varepsilon)<4\pi$).
	
	Now, by employing Lemma \ref{lem2} we have
	\begin{eqnarray*}
		\int_{B_1^c}\left(e^{\beta u^2}-1-\beta u^2\right)dx&\leq&\sum_{n=2}^{+\infty}\frac{\beta^n}{n!}\int_{B_1^c}|u|^{2n}dx\nonumber\\
		&\leq&\sum_{n=2}^{+\infty}\frac{\beta^n\left[\left(\frac{3}{2\pi}\right)^{1/3}\|u\|_{L^4}^{2/3}\|\nabla u\|_{L^2}^{1/3}\right]^{2(n-2)}}{n!}\int_{B_1^c}|u|^4dx\nonumber\\
		&\leq&M_2(\beta,\Lambda) \sum_{n=0}^{+\infty}\frac{\beta^n\left[\left(\frac{3}{2\pi}\right)^{1/3}\|u\|_{L^4}^{2/3}\|\nabla u\|_{L^2}^{1/3}\right]^{2n}}{n!}\nonumber\\
		&\leq&M_2(\beta,\Lambda)e^{\beta\left[\left(\frac{3}{2\pi}\right)^{2/3}\|u\|_{L^4}^{4/3}\|\nabla u\|_{L^2}^{2/3}\right]}\nonumber\\
		&\leq& M_3(\beta,\Lambda),
	\end{eqnarray*}
	where, after the change of index $n\mapsto n+2$, we used $(n+2)!\ge n!$ and absorbed the factor $\beta^2\int_{\R^2}|u|^4\,dx\le4\beta^2\Lambda^3$ (Proposition \ref{prop-emb1}) into $M_2(\beta,\Lambda)$.
\end{proof}

\begin{corollary}\label{crTM}
	Let $\beta>0$ and $u\in\mathcal{E}(\R^2)$. Then
	\[
	\int_{\R^2}\left(e^{\beta u^2}-1-\beta u^2\right)dx<\infty.
	\]
\end{corollary}
\begin{proof}
	Let $\varepsilon>0$ and choose $\delta>0$ small enough so that $\beta(1+\varepsilon)\delta^2<4\pi$. By Theorem \ref{density-radial} there exists $\varphi\in C_{c,\text{rad}}^\infty(\R^2)$ such that $\|u-\varphi\|<\delta$. Write
	\[
	w:=u-\varphi,\quad u=\varphi+w,
	\]
	so that $\beta(1+\varepsilon)\|w\|^2<4\pi$. If $w=0$ the claim is trivial since $u=\varphi$ has compact support, so assume $w\neq0$.
	Let $K=\text{supp }\varphi$, then
	\begin{eqnarray}\label{crTM0}
		\int_{\R^2}\left(e^{\beta u^2}-1-\beta u^2\right)dx=\int_{K}\left(e^{\beta u^2}-1-\beta u^2\right)dx+\int_{\R^2\setminus K}\left(e^{\beta u^2}-1-\beta u^2\right)dx.
	\end{eqnarray}
	On $\R^2\setminus K$, we have $\varphi=0$, so $u=w$. Consequently,
	\begin{eqnarray}\label{crTM1}
		\int_{\R^2\setminus K}\left(e^{\beta u^2}-1-\beta u^2\right)dx\leq \int_{\R^2}\left(e^{\beta w^2}-1-\beta w^2\right)dx.
	\end{eqnarray}
	Now, set $z= w/\|w\|$, then
	\begin{eqnarray*}
		e^{\beta w^2}-1-\beta w^2=e^{\beta \|w\|^2 z^2}-1-\beta\|w\|^2z^2,
	\end{eqnarray*}
	and since 
	\[
	\beta\|w\|^2<4\pi,
	\]
	the Trudinger--Moser inequality (Proposition \ref{TM}, applied to $z$ with $\Lambda=2$, since $\|\nabla z\|_{L^2}\le\|z\|=1$ and $\|z\|_C\le1$) gives
	\[
	\int_{\R^2}\left(e^{\beta w^2}-1-\beta w^2\right)dx<\infty.
	\]
	This together with \eqref{crTM1} gives
	\begin{eqnarray}\label{crTM2}
		\int_{\R^2\backslash K}\left(e^{\beta u^2}-1-\beta u^2\right)dx<\infty.
	\end{eqnarray}
	Now, it is easy to see that for each $\varepsilon>0$ there exists a constant $C_\varepsilon>0$ such that
	\[
	(a+b)^2\leq (1+\varepsilon)a^2+C_\varepsilon b^2
	\]
	for all $a,b\in\R$. Applying this to $u=w+\varphi$ one gets
	\begin{eqnarray*}
		e^{\beta u^2}\leq e^{\beta(1+\varepsilon)w^2}e^{\beta C_\varepsilon\varphi^2}.
	\end{eqnarray*}
	Since $\varphi$ is bounded in $K$, there exists a constant $C_\varphi>0$ such that
	\begin{eqnarray}\label{crTM-1}
		e^{\beta u^2}\leq C_\varphi e^{\beta(1+\varepsilon)w^2}.
	\end{eqnarray}
	Note that
	\[
	e^{\beta(1+\varepsilon)w^2}= \left(e^{\beta(1+\varepsilon)w^2}-1-\beta(1+\varepsilon)w^2\right)+1+\beta(1+\varepsilon)w^2
	\]
	so that
	\begin{eqnarray}\label{crTM3}
		\int_{K}e^{\beta(1+\varepsilon)w^2}dx&=&\int_{K} \left(e^{\beta(1+\varepsilon)w^2}-1-\beta(1+\varepsilon)w^2\right)dx\nonumber\\
		&+&|K|+\beta(1+\varepsilon)\int_{K}w^2dx<\infty
	\end{eqnarray}
	by Proposition \ref{TM} since $\beta(1+\varepsilon)\|w\|^2<4\pi$, together with the fact that $w\in L^s_{\text{loc}}(\R^2)$ for all $s\geq1$. Then \eqref{crTM-1} and \eqref{crTM3} give us
	\begin{eqnarray}\label{crTM4}
		\int_{K}\left(e^{\beta u^2}-1-\beta u^2\right)dx\leq C_\varphi\int_Ke^{\beta(1+\varepsilon)w^2}dx-|K|-\beta\int_K u^2dx
	\end{eqnarray}
	The proof is finished after combining \eqref{crTM0}, \eqref{crTM2}, \eqref{crTM3} and \eqref{crTM4} together with the fact that $u\in L^2_{\text{loc}}(\R^2)$.
\end{proof}

We conclude this section by collecting the results proved above.

\begin{proof}[Proof of Theorem \ref{thm-space}]
	Part (i) follows from Proposition \ref{uni-convex} and Theorem \ref{density-radial}. Part (ii) follows from Proposition \ref{compact-emb1}, Proposition \ref{prop-emb1}, and Corollary \ref{Lp embed}. Part (iii) follows from Propositions \ref{w-emb} and \ref{n-emb}, and part (iv) follows from Proposition \ref{TM} and Corollary \ref{crTM}.
\end{proof}

\section{Scaled critical point theory}\label{sec:abstract}

In this section we recall the part of the scaled critical point theory developed in \cite{MR5043800} that will be used in Sections \ref{sec:css-eigenvalue}--\ref{sec:pure-power}. We only state the definitions and results that are needed later, and refer the reader to \cite{MR5043800} for the general theory, which also includes results for subscaled, asymptotically scaled, and superscaled equations, a scaled linking theorem, and a notion of scaled local linking.

\subsection{Scaling and scaled operators}

\begin{definition}
	Let $W$ be a reflexive Banach space. A scaling on $W$ is a continuous mapping $W\times[0,\infty)\to W$, $(u,t)\mapsto u_t$ satisfying
	\begin{enumerate}[label=$(H_{\arabic*})$]
		\item $(u_{t_1})_{t_2}=u_{t_1t_2}$ for all $u\in W$ and $t_1,t_2\geq0$;
		\item $(\tau u)_t=\tau u_t$ for all $u\in W$, $\tau\in\R$ and $t\geq0$;
		\item $u_0=0$ and $u_1=u$ for all $u\in W$;
		\item the map $(u,t)\mapsto u_t$ is bounded on bounded subsets of $W\times[0,\infty)$;
		\item there exists $s>0$ such that $\|u_t\|=O(t^{s})$ as $t\to\infty$, uniformly for $u$ in bounded sets. The exponent $s$ is fixed from now on.
	\end{enumerate}
\end{definition}
Denote by $W^*$ the dual of $W$. Recall that $T\in C(W,W^*)$ is a potential operator if there is a functional $Q\in C^1(W,\R)$, called a potential for $T$, such that $Q^\prime=T$. By replacing $Q$ with $Q-Q(0)$ if necessary, we may assume that $Q(0)=0$.

\begin{definition}
	A scaled operator is an odd potential operator $T\in C(W,W^*)$ that maps bounded sets into bounded sets and satisfies
	\[T(u_t)v_t=t^sT(u)v,\quad\forall u,v\in W, t\geq0,
	\]
	with $s$ as in $(H_5)$.
\end{definition}
Given a scaled operator $A_s$, we denote by $I_s$ its potential with $I_s(0)=0$. Of course $I_s$ is even, bounded on bounded sets, and satisfies the scaling property
\[I_s(u_t)=t^sI_s(u),\quad\forall u\in W, t\geq0\]
(see \cite[Proposition 2.2]{MR5043800}).

We will consider the question of existence and multiplicity of solutions to equations of the form
\[
A_s(u)=f(u)\quad\text{in } W^*,
\]
where $f\in C(W,W^*)$ is a potential operator, and $A_s$ is a scaled operator satisfying
\begin{enumerate}[label=$(H_{\arabic*})$, start=6]
	\item $A_s(u)u>0$ for all $u\in W\backslash\set{0}$,
	\item every sequence $(u_j)$ in $W$ such that $u_j\weak u$ and $A_s(u_j)(u_j-u)\to0$ has a subsequence that converges strongly to $u$.
\end{enumerate}
Solutions of the above equation coincide with critical points of the $C^1$-functional
\[
\Phi(u)=I_s(u)-F(u),\quad u\in W,
\]
where $F$ is the potential of $f$ with $F(0)=0$.

\subsection{Scaled eigenvalue problems}
Now let us consider the eigenvalue problem
\begin{equation}\label{3-1}
	A_s(u)=\lambda B_s(u)\quad\text{in } W^*,
\end{equation}
where $A_s$ is a scaled operator satisfying $(H_6)$ and $(H_7)$, and $B_s$ is a scaled operator satisfying
\begin{enumerate}[label=$(H_{\arabic*})$, start=8]
	\item $B_s(u)u>0$ for all $u\in W\backslash\set{0}$,
	\item if $u_j\weak u$ in $W$, then $B_s(u_j)\to B_s(u)$ in $W^*$,
\end{enumerate}
and $\lambda\in\R$. We say that $\lambda$ is an eigenvalue if there is a $u\in W\backslash\set{0}$, called an eigenfunction associated with $\lambda$, satisfying equation $\eqref{3-1}$. If that is the case, then $u_t$ is also an eigenfunction associated with $\lambda$ for any $t>0$ since
\[
A_s(u_t)v=A_s(u_t)(v_{1/t})_t=t^sA_s(u)v_{1/t}=t^s\lambda B_s(u)v_{1/t}=\lambda B_s(u_t)(v_{1/t})_t=\lambda B_s(u_t)v
\]
for all $v\in W$. We denote by $\operatorname{spec}(A_s,B_s)$ the spectrum, i.e., the set of all eigenvalues, of the pair of scaled operators $(A_s,B_s)$. We have $\operatorname{spec}(A_s,B_s)\subset (0,\infty)$ by $(H_6)$ and $(H_8)$.

Let us denote by $J_s$ the potential of $B_s$ with $J_s(0)=0$. We also assume that $I_s$ and $J_s$ satisfy
\begin{enumerate}
	\item[$(H_{10})$] $I_s$ is coercive, i.e., $I_s(u)\to\infty$ as $\|u\|\to\infty$,
	\item[$(H_{12})$] every solution of $\eqref{3-1}$ satisfies
	\[
	I_s(u)=\lambda J_s(u).
	\]
\end{enumerate}
We have kept the numbering of \cite{MR5043800}. The hypothesis $(H_{11})$ of \cite{MR5043800} is used there only in the proof of the scaled linking theorem, which is not needed in the present paper, so we omit it.

The eigenvalue problem $\eqref{3-1}$ has the following variational formulation. Let
\[
\Psi(u)=\frac{1}{J_s(u)},\quad u\in W\backslash\set{0},
\]
let
\[
\M_s=\set{u\in W:I_s(u)=1},
\]
and let $\w{\Psi}=\Psi|_{\M_s}$. Since $I_s^\prime(u)\,u=A_s(u)\,u>0$ for $u\ne0$ by $(H_6)$, $1$ is a regular value of $I_s$ and hence $\M_s$ is a $C^1$-Finsler manifold. It is complete and symmetric since $I_s$ is continuous and even, and it is bounded by $(H_{10})$. Eigenvalues of problem \eqref{3-1} coincide with critical values of $\w{\Psi}$ (see \cite[Proposition 2.5]{MR5043800}). Note that
\[
I_s(u)=\int_0^1A_s(\tau u)\,u\,d\tau=\int_0^1\tau^{-1}A_s(\tau u)(\tau u)\,d\tau>0\quad\forall u\in W\setminus\set{0}
\]
by $(H_6)$. So $u_t\in\M_s$ for $u\ne0$ and $t=I_s(u)^{-1/s}$, and the mapping $u\mapsto u_{I_s(u)^{-1/s}}$ is an odd continuous map from the unit sphere of $W$ to $\M_s$. Consequently,
\begin{equation}\label{index-Ms}
	i(\M_s)=\dim W
\end{equation}
by the properties $(i_2)$, $(i_3)$, and $(i_8)$ of the cohomological index recalled below.

\subsection{Minimax eigenvalues}

We recall the definition and some properties of the $\Z_2$-cohomological index.

\begin{definition}[Fadell and Rabinowitz \cite{MR0478189}] \label{Definition 301}
	Let $\A$ denote the class of symmetric subsets of $W \setminus \set{0}$. For $A \in \A$, let $\overline{A} = A/\Z_2$ be the quotient space of $A$ with each $u$ and $-u$ identified, let $f : \overline{A} \to \RP^\infty$ be the classifying map of $\overline{A}$, and let $f^\ast : H^\ast(\RP^\infty) \to H^\ast(\overline{A})$ be the induced homomorphism of the Alexander--Spanier cohomology rings. The cohomological index of $A$ is defined by
	\[
	i(A) = \begin{cases}
		0 & \text{if } A = \emptyset\\[5pt]
		\sup \set{m \ge 1 : f^\ast(\omega^{m-1}) \ne 0} & \text{if } A \ne \emptyset,
	\end{cases}
	\]
	where $\omega \in H^1(\RP^\infty)$ is the generator of the polynomial ring $H^\ast(\RP^\infty) = \Z_2[\omega]$.
\end{definition}

\begin{example}
	The classifying map of the unit sphere $S^N$ in $\R^{N+1},\, N \ge 0$ is the inclusion $\RP^N \incl \RP^\infty$, which induces isomorphisms on the cohomology groups $H^l$ for $l \le N$, so $i(S^N) = N + 1$.
\end{example}

The following proposition summarizes the basic properties of the cohomological index.

\begin{proposition}[Fadell and Rabinowitz \cite{MR0478189}] \label{Proposition 300}
	The index $i : \A \to \N \cup \set{0,\infty}$ has the following properties:
	\begin{enumerate}
		\item[$(i_1)$]Definiteness: $i(A) = 0$ if and only if $A = \emptyset$.
		\item[$(i_2)$] Monotonicity: If there is an odd continuous map from $A$ to $B$ (in particular, if $A \subset B$), then $i(A) \le i(B)$. Thus, equality holds when the map is an odd homeomorphism.
		\item[$(i_3)$] Dimension: $i(A) \le \dim W$.
		\item[$(i_4)$] Continuity: If $A$ is closed, then there is a closed neighborhood $N \in \A$ of $A$ such that $i(N) = i(A)$. When $A$ is compact, $N$ may be chosen to be a $\delta$-neighborhood $N_\delta(A) = \set{u \in W : \dist{u}{A} \le \delta}$.
		\item[$(i_5)$] Subadditivity: If $A$ and $B$ are closed, then $i(A \cup B) \le i(A) + i(B)$.
		\item[$(i_6)$] Stability: If $\Sigma A$ is the suspension of $A \ne \emptyset$, obtained as the quotient space of $A \times [-1,1]$ with $A \times \set{1}$ and $A \times \set{-1}$ collapsed to different points, then $i(\Sigma A) = i(A) + 1$.
		\item[$(i_7)$] Piercing property: If $C$, $C_0$, and $C_1$ are closed and $\varphi : C \times [0,1] \to C_0 \cup C_1$ is a continuous map such that $\varphi(-u,t) = - \varphi(u,t)$ for all $(u,t) \in C \times [0,1]$, $\varphi(C \times [0,1])$ is closed, $\varphi(C \times \set{0}) \subset C_0$, and $\varphi(C \times \set{1}) \subset C_1$, then $i(\varphi(C \times [0,1]) \cap C_0 \cap C_1) \ge i(C)$.
		\item[$(i_8)$] Neighborhood of zero: If $U$ is a bounded closed symmetric neighborhood of $0$, then $i(\bdry{U}) = \dim W$.
	\end{enumerate}
\end{proposition}

Let $\F$ denote the class of symmetric subsets of $\M_s$. For $k\geq1$, let
\[
\F_k=\set{M\in\F:i(M)\geq k}
\]
and set
\[
\lambda_k:=\inf_{M\in\F_k}\sup_{u\in M}\w{\Psi}(u).
\]
We have the following theorem.
\begin{theorem}[{\cite[Theorem 2.10]{MR5043800}}]\label{Theorem 301}
	Assume $(H_1)$--$(H_{10})$ and $(H_{12})$. Then $\lambda_k\nearrow \infty$ is a sequence of eigenvalues of $\eqref{3-1}$.
	\begin{enumroman}
		\item\label{301-1} The first eigenvalue is given by
		\[
		\lambda_1=\min_{u\in\M_s}\w{\Psi}(u)>0.
		\]
		\item\label{301-2} If $\lambda_k=\dotsb=\lambda_{k+m-1}=\lambda$, and $E_\lambda$ is the set of eigenfunctions associated with $\lambda$ that lie on $\M_s$, then
		\[i(E_\lambda)\geq m.\]
		\item\label{301-3} If $\lambda_k<\lambda<\lambda_{k+1}$, then
		\[i(\w{\Psi}^{\lambda_k})=i(\M_s\backslash\w{\Psi}_\lambda)=i(\w{\Psi}^\lambda)=i(\M_s\backslash\w{\Psi}_{\lambda_{k+1}})=k,\]
		where $\w{\Psi}^a=\set{u\in\M_s:\w{\Psi}(u)\leq a}$ and $\w{\Psi}_a=\set{u\in\M_s:\w{\Psi}(u)\geq a}$ for $a\in\R$.
	\end{enumroman}
\end{theorem}

\subsection{Multiplicity based on scaling}

Let $\M_s$ be as above. We say that $\Phi\in C^1(W,\R)$ satisfies the $(PS)_c$ condition if every sequence $(u_j)\subset W$ with $\Phi(u_j)\to c$ and $\Phi^\prime(u_j)\to0$ in $W^*$ has a strongly convergent subsequence, and that $\Phi$ satisfies the $(PS)$ condition if it satisfies the $(PS)_c$ condition for every $c\in\R$. The same terminology is used for $C^1$-functionals on a $C^1$-Finsler manifold, with $\Phi^\prime(u_j)$ replaced by the derivative in the cotangent space at $u_j$ and $\|\cdot\|_{W^*}$ replaced by the corresponding norm $\|\cdot\|^*_{u_j}$. We will use the following multiplicity result of Mercuri and Perera, whose proof relies on the piercing property $(i_7)$ of the cohomological index and on a pseudo-index argument in the spirit of Benci \cite{MR675067}.

\begin{theorem}[{\cite[Theorem 2.33]{MR5043800}}]\label{m1}
	Let $\Phi\in C^1(W,\R)$ be an even functional and assume that there exists $c^*>0$ such that $\Phi$ satisfies the $(PS)_c$ condition for all $c\in(0,c^*)$. Let $A_0$ and $B_0$ be symmetric subsets of $\M_s$ such that $A_0$ is compact, $B_0$ is closed, and
	\begin{eqnarray}\label{m2}
		i(A_0)\geq k+m-1,\quad i(\M_s\backslash B_0)\leq k-1
	\end{eqnarray}
	for some $k,m\geq1$. Assume that there exist $R>\rho>0$ such that
	\begin{eqnarray}\label{m1-2}
		\sup_{u\in A}\Phi(u)\leq0<\inf_{u\in B}\Phi(u),\quad \sup_{u\in X}\Phi(u)<c^*,
	\end{eqnarray}
	where
	\begin{eqnarray*}
		X=\set{u_t:u\in A_0,\ 0\leq t\leq R},\quad
		A=\set{u_R:u\in A_0},\quad
		B=\set{u_{\rho}:u\in B_0}.
	\end{eqnarray*}
	Then $\Phi$ has $m$ distinct pairs of critical points at levels in $(0,c^*)$.
\end{theorem}
\section{Variational framework and the scaled eigenvalue problem}\label{sec:css-eigenvalue}

In this section we show that equation \eqref{00} fits into the abstract framework of Section \ref{sec:abstract} with $W=\mathcal{E}(\R^2)$ and the scaling
\[
u_t(x)=t\,u(tx),\quad x\in\R^2,\ t\ge0.
\]
We first study the operator associated with the left-hand side of \eqref{00}. Then we prove a Poho\v{z}aev type identity for solutions of \eqref{00}. Finally, we verify the hypotheses of Section \ref{sec:abstract} for the eigenvalue problem \eqref{intro-eigen} and prove Theorem \ref{thm-eigen}.

\subsection{The scaling and the operator $A_s$}

\begin{lemma}\label{lem-scaling}
	The mapping $\mathcal{E}(\R^2)\times[0,\infty)\to\mathcal{E}(\R^2)$, $(u,t)\mapsto u_t$ is a scaling on $\mathcal{E}(\R^2)$ that satisfies $(H_1)$--$(H_5)$ with $s=2$. Moreover,
	\begin{equation}\label{scaling-norms}
		\|\nabla u_t\|_{L^2(\R^2)}^2=t^2\,\|\nabla u\|_{L^2(\R^2)}^2,\qquad\|u_t\|_C^6=t^2\,\|u\|_C^6
	\end{equation}
	for all $u\in\mathcal{E}(\R^2)$ and $t\ge0$.
\end{lemma}
\begin{proof}
	The first identity in \eqref{scaling-norms} follows from the change of variables $y=tx$. The same change of variables gives $h_{u_t}(r)=h_u(tr)$, and hence
	\[
	\|u_t\|_C^6=\frac{8\pi}{3}\int_0^\infty\frac{h_u^3(tr)}{r^3}\,dr=t^2\,\|u\|_C^6.
	\]
	Properties $(H_1)$--$(H_3)$ are clear, and $(H_4)$ and $(H_5)$ hold with $s=2$ since \eqref{scaling-norms} gives
	\begin{equation}\label{scaling-bound}
		\|u_t\|^2=t^2\,\|\nabla u\|_{L^2(\R^2)}^2+t^{2/3}\,\|u\|_C^2\le\max\set{t^2,t^{2/3}}\|u\|^2.
	\end{equation}
	It remains to show that the mapping $(u,t)\mapsto u_t$ is continuous. Continuity at points $(u,0)$ follows from \eqref{scaling-bound}. Let $(u_j,t_j)\to(u,t)$ with $t>0$. Then $\|(u_j)_{t_j}-u_{t_j}\|\le\max\{t_j,t_j^{1/3}\}\,\|u_j-u\|\to0$ by \eqref{scaling-bound}. Given $\varepsilon>0$, let $\varphi\in C_{c,\text{rad}}^\infty(\R^2)$ be such that $\|u-\varphi\|<\varepsilon$ (see Theorem \ref{density-radial}). Then $\varphi_{t_j}\to\varphi_t$ in $H^1(B_R)$ for a ball $B_R$ containing the supports of all $\varphi_{t_j}$, and hence in $\mathcal{E}(\R^2)$ by Lemma \ref{density2}, so
	\[
	\limsup_{j\to\infty}\,\|u_{t_j}-u_t\|\le\limsup_{j\to\infty}\left(\|(u-\varphi)_{t_j}\|+\|(u-\varphi)_t\|\right)\le2\max\set{t,t^{1/3}}\varepsilon
	\]
	by \eqref{scaling-bound} again. Since $\varepsilon>0$ is arbitrary, $u_{t_j}\to u_t$, and hence $(u_j)_{t_j}\to u_t$.
\end{proof}

For $u\in\mathcal{E}(\R^2)$, let
\[
I_s(u)=\frac{1}{2}\int_{\R^2}|\nabla u|^2\,dx+\mathcal{G}(u),\qquad\text{where}\quad\mathcal{G}(u)=\frac{1}{2}\int_{\R^2}\frac{h_u^2(|x|)}{|x|^2}\,u^2\,dx=\frac{1}{2}\,\|u\|_C^6
\]
by Lemma \ref{l0}. We have $I_s(u_t)=t^2\,I_s(u)$ for all $u\in\mathcal{E}(\R^2)$ and $t\ge0$ by \eqref{scaling-norms}. The next lemma shows that $\mathcal{G}$ is smooth and gives a bound for its derivative.

\begin{lemma}\label{lem01}
	The functional $\mathcal{G}$ is a continuous homogeneous polynomial of degree $6$ on $\mathcal{E}(\R^2)$. In particular, $\mathcal{G}\in C^\infty(\mathcal{E}(\R^2),\R)$. Moreover,
	\[
	\left|\mathcal{G}^\prime(u)\,v\right|\le3\,\|u\|_C^5\,\|v\|_C\le3\,\|u\|^5\,\|v\|\quad\forall u,v\in\mathcal{E}(\R^2).
	\]
\end{lemma}
\begin{proof}
	Note that 
	\[
	\mathcal{G}(u)=\frac{\pi}{6}\int_0^\infty\left(\int_0^r su^2(s)ds\right)^3\frac{1}{r^3}dr
	\]
	by Lemma \ref{l0}. Thus $\mathcal{G}$ is the restriction to the diagonal of the symmetrization of the $6$-linear form $L(u_1,\dots,u_6)=\frac{\pi}{6}\int_0^\infty\prod_{i=1}^3\left(\int_0^rsu_{2i-1}u_{2i}\,ds\right)\frac{dr}{r^3}$, which is bounded on $\mathcal{E}(\R^2)$ by the same two applications of H\"older's inequality as below (with six factors in the second one). Hence $\mathcal{G}$ is a continuous homogeneous polynomial of degree $6$, in particular $\mathcal{G}\in C^\infty(\mathcal{E}(\R^2),\R)$, and
	\begin{eqnarray*}
		\mathcal{G}^\prime(u)v=\pi\int_0^\infty\left(\int_0^rsu^2(s)ds\right)^2\left(\int_0^rsu(s)v(s)ds\right)\frac{1}{r^3}dr.
	\end{eqnarray*}
	Applying H\"older's inequality for the measure $sds$ one gets
	\[
	\int_0^r su(s)v(s)ds\le\left(\int_0^rsu^2(s)ds\right)^{1/2}\left(\int_0^rsv^2(s)ds\right)^{1/2},
	\]
	consequently,
	\begin{eqnarray*}
		\left|\mathcal{G}^\prime(u)v\right|&\le&\pi\int_0^\infty\left(\int_0^rsu^2(s)ds\right)^{5/2}\left(\int_0^rsv^2(s)ds\right)^{1/2}\frac{1}{r^3}dr
	\end{eqnarray*}
	Now, applying H\"older's inequality for the measure $dr/r^3$ with powers $5/6+1/6=1$ one gets
	\begin{eqnarray*}
		\left|\mathcal{G}^\prime(u)v\right|&\le&\pi\left(\int_0^\infty\left(\int_0^rsu^2(s)ds\right)^{3}\frac{1}{r^3}dr\right)^{5/6}\left(\int_0^\infty\left(\int_0^rsv^2(s)ds\right)^3\frac{1}{r^3}dr\right)^{1/6}\nonumber\\
		&=&3\|u\|^5_{C}\|v\|_{C}\le3\|u\|^5\|v\|.
	\end{eqnarray*}
\end{proof}

For $u,v\in\mathcal{E}(\R^2)$, let
\begin{equation}\label{As-def}
	A_s(u)\,v=\int_{\R^2}\nabla u\cdot\nabla v\,dx+\int_{\R^2}\left(\frac{h_u^2(|x|)}{|x|^2}+\int_{|x|}^\infty\frac{h_u(s)}{s}\,u^2(s)\,ds\right)uv\,dx.
\end{equation}
Thus, $u\in\mathcal{E}(\R^2)$ is a solution of equation \eqref{00} if and only if $A_s(u)\,v=\int_{\R^2}f(|x|,u)\,v\,dx$ for all $v\in\mathcal{E}(\R^2)$.

\begin{lemma}\label{lem-As}
	The functional $I_s$ is of class $C^\infty$ on $\mathcal{E}(\R^2)$ and $I_s^\prime=A_s$. In particular,
	\begin{equation}\label{Gprime}
		\mathcal{G}^\prime(u)\,v=\int_{\R^2}\left(\frac{h_u^2(|x|)}{|x|^2}+\int_{|x|}^\infty\frac{h_u(s)}{s}\,u^2(s)\,ds\right)uv\,dx\quad\forall u,v\in\mathcal{E}(\R^2).
	\end{equation}
	Moreover, $A_s$ is a scaled operator with $s=2$, i.e., it is an odd potential operator in $C(\mathcal{E}(\R^2),\mathcal{E}(\R^2)^*)$ that maps bounded sets into bounded sets and satisfies
	\[
	A_s(u_t)\,v_t=t^2\,A_s(u)\,v\quad\forall u,v\in\mathcal{E}(\R^2),\ t\ge0,
	\]
	and
	\begin{equation}\label{pn0}
		A_s(u)\,u=\|\nabla u\|_{L^2(\R^2)}^2+3\,\|u\|_C^6\quad\forall u\in\mathcal{E}(\R^2).
	\end{equation}
\end{lemma}
\begin{proof}
	By the proof of Lemma \ref{lem01}, $\mathcal{G}$ is a continuous homogeneous polynomial of degree $6$ on $\mathcal{E}(\R^2)$, so $I_s\in C^\infty(\mathcal{E}(\R^2),\R)$ and
	\[
	I_s^\prime(u)\,v=\int_{\R^2}\nabla u\cdot\nabla v\,dx+\mathcal{G}^\prime(u)\,v.
	\]
	Since $\left(\int_0^rsu^2ds\right)^2=4h_u^2(r)$, the formula for $\mathcal{G}^\prime$ in the proof of Lemma \ref{lem01} and Fubini's theorem, which is justified by the H\"older estimates in that proof applied to $|u|$ and $|v|$, give
	\[
	\mathcal{G}^\prime(u)\,v=4\pi\int_0^\infty s\,u(s)\,v(s)\left(\int_s^\infty\frac{h_u^2(r)}{r^3}\,dr\right)ds.
	\]
	An integration by parts, using $h_u^\prime(r)=\frac12\,ru^2(r)$ and $h_u^2(r)/r^2=(h_u^3(r)/r^2)^{2/3}\,r^{-2/3}\to0$ as $r\to\infty$ (see Lemma \ref{l0}), gives
	\[
	\int_s^\infty\frac{h_u^2(r)}{r^3}\,dr=\frac{h_u^2(s)}{2s^2}+\frac12\int_s^\infty\frac{h_u(r)}{r}\,u^2(r)\,dr,
	\]
	and \eqref{Gprime} follows. So $I_s^\prime=A_s$. The operator $A_s$ is odd since $h_{-u}=h_u$, and it maps bounded sets into bounded sets by Lemma \ref{lem01}. Since $(u+\tau v)_t=u_t+\tau v_t$ for $\tau\in\R$, differentiating the identity $I_s((u+\tau v)_t)=t^2\,I_s(u+\tau v)$ with respect to $\tau$ at $\tau=0$ gives $A_s(u_t)\,v_t=t^2\,A_s(u)\,v$. Finally, $\mathcal{G}^\prime(u)\,u=6\,\mathcal{G}(u)=3\,\|u\|_C^6$ since $\mathcal{G}$ is homogeneous of degree $6$, which gives \eqref{pn0}.
\end{proof}

We will also need the following continuity property of $\mathcal{G}^\prime$ with respect to weak convergence.

\begin{lemma}\label{lem02}
	Let $\set{u_j}_{j\in\N}\subset\mathcal{E}(\R^2)$ be a sequence such that $u_j\rightharpoonup u$ weakly for some $u\in\mathcal{E}(\R^2)$. Then
	\[
	\mathcal{G}^\prime(u_j)v\to\mathcal{G}^\prime(u)v
	\]
	for all $v\in\mathcal{E}(\R^2).$
\end{lemma}
\begin{proof}
	By \eqref{Gprime},
	\[
	\mathcal{G}^\prime(u)v=\int_{\R^2}\frac{h_u^2(|x|)}{|x|^2}uv\,dx+\int_{\R^2}\left(\int_{|x|}^\infty\frac{h_u(s)}{s}u^2(s)ds\right)uv\,dx=:A+B.
	\]
	Let
	\[
	A_j:=\int_{\R^2}\frac{h_{u_j}^2(|x|)}{|x|^2}u_jv,\quad B_j:=\int_{\R^2}\left(\int_{|x|}^\infty\frac{h_{u_j}(s)}{s}u^2_j(s)ds\right)u_j v.
	\]
	Then we need to prove that $A_j\to A$ and $B_j\to B$. Let us prove first that $A_j\to A$.
	First assume that $v\in C_{c,\text{rad}}^\infty(\R^2)$ with $\text{supp}\, v\subset B_R$. Since $u_j\to u$ strongly in $L^2(B_R)$ (by Lemma \ref{l1-emb-1} and the Rellich--Kondrachov theorem), for every $0\leq r\leq R$,
	\begin{eqnarray}\label{W0}
		\left|h_{u_j}(r)-h_u(r)\right|&\leq& C\int_0^rs\left|u_j^2(s)-u^2(s)\right|ds\nonumber\\
		&\leq&C\int_0^Rs|u_j(s)-u(s)||u_j(s)+u(s)|ds\nonumber\\
		&\leq& C\|u_j-u\|_{L^2(B_R)}\left(\|u_j\|_{L^2(B_R)}+\|u\|_{L^2(B_R)}\right)
	\end{eqnarray}
	then $h_{u_j}(r)\to h_u(r)$ uniformly on $[0,R]$. Also, after employing H\"older's inequality one gets, for any $p>4,$
	\begin{eqnarray}\label{W00}
		|h_{u_j}(r)|\leq C\|u_j\|_{L^p(B_R)}^2r^{2-4/p}
	\end{eqnarray}
	for some constant $C>0$. The right-hand side of the last inequality is uniformly bounded for all $r\in[0,R]$, since $\|u_j\|$ is a bounded sequence. By Lebesgue's theorem, one has that
	\[
	\frac{h^2_{u_j}(|x|)}{|x|^2}\to\frac{h_u^2(|x|)}{|x|^2}
	\]
	strongly in $L^l(B_R)$ for all $l\geq1$. Since we also have $u_j\to u$ strongly in $L^l(B_R)$ for $l\geq1$, we have $A_j\to A$, i.e.,
	\[
	\int_{\R^2}\frac{h_{u_j}^2(|x|)}{|x|^2}u_jv\,dx\to\int_{\R^2}\frac{h^2_u(|x|)}{|x|^2}uv\,dx.
	\]
	Now let
	\[
	B_j=\int_{\R^2}K_j(|x|)u_jv\,dx,
	\]
	where 
	\[
	K_j(r):=\int_r^\infty\frac{h_{u_j}(s)}{s}u^2_j(s)ds.
	\]
	Let $S>R$, then
	\begin{eqnarray*}
		K_j(r)=\int_r^S\frac{h_{u_j}(s)}{s}u_j^2(s)ds+\int_{S}^\infty\frac{h_{u_j}(s)}{s}u_j^2(s)ds.
	\end{eqnarray*}
	Since $h_{u_j}^\prime(s)=\frac{1}{2}su^2_j(s)$, we have
	\[
	\frac{h_{u_j}(s)}{s}u_j^2(s)=2\frac{h_{u_j}(s)h_{u_j}^\prime(s)}{s^2},
	\]
	which leads to
	\begin{eqnarray}\label{W1}
		\int_{S}^\infty\frac{h_{u_j}(s)}{s}u^2_j(s)ds&=&\left[\frac{h_{u_j}^2(s)}{s^2}\right]_S^\infty+2\int_{S}^\infty \frac{h_{u_j}^2(s)}{s^3}ds\nonumber\\
		&=&-\frac{h_{u_j}^2(S)}{S^2}+2\int_{S}^\infty\frac{h_{u_j}^2(s)}{s^3}ds\nonumber\\
		&\leq&2\int_{S}^\infty\frac{h_{u_j}^2(s)}{s^3}ds,
	\end{eqnarray}
	where the boundary term at infinity vanishes since $h_{u_j}^3(s)/s^2\to0$ as $s\to\infty$ (see Lemma \ref{l0}), so that $h_{u_j}^2(s)/s^2=(h_{u_j}^3(s)/s^2)^{2/3}s^{-2/3}\to0$. We also have that
	\begin{eqnarray}\label{W2}
		\int_{S}^\infty\frac{h_{u_j}^2(s)}{s^3}ds&=&\int_S^\infty\left(\frac{h_{u_j}^3(s)}{s^3}\right)^{2/3}\frac{1}{s}ds\nonumber\\
		&\leq&\left(\int_S^\infty\frac{h_{u_j}^3(s)}{s^3}ds\right)^{2/3}\left(\int_S^\infty\frac{1}{s^3}ds\right)^{1/3}.
	\end{eqnarray}
	Now, \eqref{W1} and \eqref{W2} combined give
	\begin{eqnarray}\label{W3}
		\int_S^\infty\frac{h_{u_j}(s)}{s}u_j^2(s)ds&\leq& C\|u_j\|^4S^{-2/3}\nonumber\\
		&\leq&KS^{-2/3}
	\end{eqnarray}
	for some constant $K>0$, since $\|u_j\|$ is a bounded sequence. This shows that
	\[
	\lim_{S\to\infty}\int_{S}^\infty\frac{h_{u_j}(s)}{s}u_j^2(s)ds=0
	\]
	uniformly on $j\in\N$. Let $\varepsilon>0$ and let us fix $S=S(\varepsilon)>0$ large enough such that
	\begin{eqnarray}\label{W4}
		\int_{S}^\infty\frac{h_{u_j}(s)}{s}u^2_j(s)ds<\frac{\varepsilon}{3}
	\end{eqnarray}
	for all $j\geq1$. Note that \eqref{W4} is also valid if we replace $u_j$ by $u$. Now, since 
	\[
	\left|\frac{h_{u_j}(s)}{s}\right|\leq Ks^{1-4/p}
	\]
	for $s\in(0,S]$, where $p>4$ is fixed and $K$ depends on $S$ (by \eqref{W00} with $R$ replaced by $S$, since $(u_j)$ is bounded in $L^p(B_S)$), and
	\begin{eqnarray}\label{W01}
		\left|\int_r^S\frac{h_{u_j}(s)u_j^2(s)-h_u(s)u^2(s)}{s} ds\right|&\le&\int_r^S\frac{h_{u_j}(s)\left|u_j^2(s)-u^2(s)\right|}{s}ds\nonumber\\
		&+&\int_r^S\frac{u^2(s)\left|h_{u_j}(s)-h_{u}(s)\right|}{s}ds,
	\end{eqnarray}
	we have
	\begin{eqnarray}\label{W02}
		\int_r^S\frac{h_{u_j}(s)\left|u_j^2(s)-u^2(s)\right|}{s}ds&\le& C\int_r^S s^{1-4/p}\left|u_j^2(s)-u^2(s)\right|ds\nonumber\\
		&=& \frac{C}{2\pi}\int_{B_S\setminus B_r}|x|^{-4/p}\left|u_j^2(x)-u^2(x)\right|dx\nonumber\\
		&\le&C\||x|^{-4/p}\|_{L^2(B_S)}\|u_j^2-u^2\|_{L^2(B_S)}\nonumber\\
		&\le&C\||x|^{-4/p}\|_{L^2(B_S)}\|u_j-u\|_{L^4(B_S)}\|u_j+u\|_{L^4(B_S)}\nonumber\\
		&\le&K_S\|u_j-u\|_{L^4(B_S)}
	\end{eqnarray}
	for some constant $K_S>0$, by multiple applications of H\"older's inequality (note that $|x|^{-4/p}\in L^2(B_S)$ since $p>4$, and that $(u_j)$ is bounded in $L^4(\R^2)$). We also have that
	\[
	\frac{u^2(s)\left|h_{u_j}(s)-h_u(s)\right|}{s}\le Ks^{1-4/p}u^2(s)\in L^1(0,S)
	\]
	for some constant $K>0$ by \eqref{W00}. Consequently, Lebesgue's theorem gives us that
	\begin{eqnarray}\label{W03}
		\lim_{j\to\infty}\int_r^S\frac{u^2(s)\left|h_{u_j}(s)-h_u(s)\right|}{s}ds=0.
	\end{eqnarray}
	Combining \eqref{W02}, \eqref{W03} and \eqref{W01} with the fact that $u_j\to u$ in $L_{\text{loc}}^4(\R^2)$, we have
	\begin{eqnarray}\label{W04}
		\lim_{j\to\infty}\int_r^S\frac{h_{u_j}(s)}{s}u^2_j(s)ds=\int_r^S\frac{h_u(s)}{s}u^2(s)ds
	\end{eqnarray}
	uniformly on $r$. Now, let us choose $M\in\N$ such that
	\[
	\left|\int_r^S\frac{h_{u_j}(s)}{s}u^2_j(s)ds-\int_r^S\frac{h_u(s)}{s}u^2(s)ds\right|\le \frac{\varepsilon}{3}
	\]
	for all $j\ge M$ and $r\in[0,R]$. This together with \eqref{W4} shows that
	\[
	\left|\int_r^\infty\frac{h_{u_j}(s)}{s}u_j^2(s)ds-\int_r^\infty\frac{h_u(s)}{s}u^2(s)ds\right|\le \varepsilon
	\]
	for all $j\ge M$ and $r\in[0,R]$. This proves that
	\begin{eqnarray}\label{W05}
		\lim_{j\to\infty}\int_r^\infty\frac{h_{u_j}(s)}{s}u_j^2(s)ds=\int_r^\infty\frac{h_u(s)}{s}u^2(s)ds
	\end{eqnarray}
	uniformly on $r\in[0,R]$.
	Now, the fact that $u_j\to u$ in $L^a(B_R)$ for all $a\ge 1$ together with \eqref{W05} gives
	\[
	B_j\to B,
	\]
	and this concludes the proof for the case where $v\in C_{c,\text{rad}}^\infty(\R^2)$. The general case now follows from a density argument using Lemma \ref{lem01}. 
\end{proof}

The following lemma shows that $A_s$ satisfies $(H_7)$.

\begin{lemma}\label{H7lem}
	If $\set{u_j}_{j\in\N}\subset\mathcal{E}(\R^2)$ is such that $u_j\weak u$ weakly in $\mathcal{E}(\R^2)$ for some $u\in\mathcal{E}(\R^2)$, and $A_s(u_j)(u_j-u)\to0$, then $u_j\to u$ strongly in $\mathcal{E}(\R^2)$.
\end{lemma}
\begin{proof}
	Since $\mathcal{G}^\prime(u_j)(\cdot)$ is linear,
	\begin{eqnarray}\label{H7-0}
		A_s(u_j)(u_j-u)=\|\nabla u_j\|_{L^2}^2-\int_{\R^2}\nabla u_j\cdot\nabla u\,dx+\mathcal{G}^\prime(u_j)u_j-\mathcal{G}^\prime(u_j)u.
	\end{eqnarray}
	Setting $v=u$ in the formula for $\mathcal{G}^\prime(u)v$ obtained in the proof of Lemma \ref{lem01} gives, for every $u\in\mathcal{E}(\R^2)$,
	\begin{eqnarray}\label{H7-euler}
		\mathcal{G}^\prime(u)u=\pi\int_0^\infty\left(\int_0^rsu^2(s)ds\right)^3\frac{1}{r^3}dr=6\mathcal{G}(u).
	\end{eqnarray}
	Hence $\mathcal{G}^\prime(u_j)u_j=6\mathcal{G}(u_j)$ for every $j$. By Lemma \ref{lem02}, applied with the fixed direction $v=u$, $\mathcal{G}^\prime(u_j)u\to\mathcal{G}^\prime(u)u=6\mathcal{G}(u)$. Also, since $u_j\weak u$ in $\mathcal{E}(\R^2)$, the isometry $T(w)=(w,\nabla w)$ of Proposition \ref{uni-convex} gives $\nabla u_j\weak\nabla u$ weakly in $L^2(\R^2;\R^2)$, so $\int_{\R^2}\nabla u_j\cdot\nabla u\,dx\to\|\nabla u\|_{L^2}^2$. Substituting these two limits into \eqref{H7-0} and using the hypothesis $A_s(u_j)(u_j-u)\to0$ gives
	\begin{eqnarray}\label{H7-1}
		\|\nabla u_j\|_{L^2}^2+6\mathcal{G}(u_j)\longrightarrow\|\nabla u\|_{L^2}^2+6\mathcal{G}(u).
	\end{eqnarray}
	The functionals $\|\nabla\cdot\|_{L^2}^2$ and $\mathcal{G}=\frac{1}{2}\|\cdot\|_C^6$ are continuous and convex on $\mathcal{E}(\R^2)$ and hence weakly lower semicontinuous, so
	\[
	\liminf_{j\to\infty}\,\|\nabla u_j\|_{L^2}^2\ge\|\nabla u\|_{L^2}^2,\qquad\liminf_{j\to\infty}\,\mathcal{G}(u_j)\ge\mathcal{G}(u).
	\]
	Since both sequences are nonnegative, this together with \eqref{H7-1} gives
	\begin{eqnarray}\label{H7-2}
		\|\nabla u_j\|_{L^2}\to\|\nabla u\|_{L^2}\quad\text{and}\quad \mathcal{G}(u_j)\to\mathcal{G}(u),\ \text{i.e. }\|u_j\|_{C}\to\|u\|_{C}
	\end{eqnarray}
	(if $a_j,b_j\ge0$ satisfy $a_j+b_j\to a+b$ with $\liminf a_j\ge a$ and $\liminf b_j\ge b$, then necessarily $a_j\to a$ and $b_j\to b$). Consequently $\|u_j\|^2=\|\nabla u_j\|_{L^2}^2+\|u_j\|_C^2\to\|u\|^2$. Since $u_j\weak u$ and $\mathcal{E}(\R^2)$ is uniformly convex (Proposition \ref{uni-convex}), the Radon--Riesz property, i.e., the fact that weak convergence together with convergence of the norms implies norm convergence in uniformly convex spaces, gives $u_j\to u$ in $\mathcal{E}(\R^2)$, and this concludes the proof.
\end{proof}

\subsection{Regularity and the Poho\v{z}aev identity}

In this subsection we prove a Poho\v{z}aev type identity for solutions of equation \eqref{00} with nonlinearities of the form $f(|x|,t)=|x|^{-\sigma}f(t)$. We begin with the following lemma on the nonlocal potential in \eqref{00}.

\begin{lemma}\label{poh2}
	Let $u\in\mathcal{E}(\R^2)$ and
	\[
	V^-(x)=\frac{h_u^2(|x|)}{|x|^2}+\int_{|x|}^\infty\frac{h_u(s)}{s}u^2(s)ds. \] Then $V^-\in L^\infty_{\text{loc}}(\R^2)$.
\end{lemma}
\begin{proof}
	We will first prove that the term
	\[
	\frac{h_u^2(|x|)}{|x|^2}
	\]
	is locally bounded. Since $u\in L^p_{\text{loc}}(\R^2)$ for all $p<\infty$, choose $p>4$. Let us fix a ball centered at the origin $B_R(0)$ for some $R>0$. By H\"older's inequality we have that, for each $|x|\in[0,R]$,
	\begin{eqnarray*}
		h_u(|x|)=\frac{1}{2}\int_0^{|x|}su^2(s)ds\leq\frac{1}{2}\left(\int_0^{|x|}s|u(s)|^pds\right)^{2/p}\left(\int_0^{|x|}sds\right)^{1-2/p}.
	\end{eqnarray*}
	Hence
	\begin{eqnarray*}
		h_u(|x|)\leq C\|u\|_{L^p(B_R)}^2|x|^{2-4/p},
	\end{eqnarray*}
	which implies that
	\begin{eqnarray*}
		\frac{h_u(|x|)}{|x|}\leq C\|u\|_{L^p(B_R)}^2|x|^{1-4/p}.
	\end{eqnarray*}
	Since $p>4$, we have $1-4/p>0$. This shows that
	\[
	\frac{h_u(|x|)}{|x|}
	\]
	is bounded near the origin. This shows that
	\[
	\frac{h_u^2(|x|)}{|x|^2}\in L^\infty_{\text{loc}}(\R^2)\subset L^\theta_{\text{loc}}(\R^2)\quad \forall\,\,1\leq\theta\le\infty.
	\]
	Now we consider the term
	\[
	K(r):=\int_{r}^\infty\frac{h_u(s)}{s}u^2(s)ds,\quad r=|x|.
	\]
	We will show that $K$ is locally bounded. Fix $R>0$. For $0<r<R$,
	\begin{eqnarray*}
		K(r)=\int_r^{2R}\frac{h_u(s)}{s}u^2(s)ds+\int_{2R}^\infty\frac{h_u(s)}{s}u^2(s)ds.
	\end{eqnarray*}
	From the previous part of the proof, we know that $h_u(s)/s\leq Cs^{1-4/p}$ for all $s\in(0,2R)$, where $C$ is a constant depending on $R$ and $u$. By H\"older's inequality we get
	\begin{eqnarray*}
		\int_r^{2R}\frac{h_u(s)}{s}u^2(s)ds&\leq& C_R\int_0^{2R}u^2(s)s^{1-4/p}ds=C_R\int_0^{2R}u^2(s)s^{2/p}s^{(p-6)/p}ds\nonumber\\
		&\leq&C_R\left(\int_0^{2R}|u(s)|^psds\right)^{2/p}\left(\int_0^{2R}s^{(p-6)/(p-2)}ds\right)^{(p-2)/p}<\infty
	\end{eqnarray*}
	by Corollary \ref{Lp embed}. Now let us estimate the term
	\[
	\int_{2R}^\infty\frac{h_u(s)}{s}u^2(s)ds.
	\]
	Since $h_u^\prime(s)=\frac{1}{2}su^2(s)$ we have
	\[
	\frac{h_u(s)}{s}u^2(s)=2\frac{h_u(s)h_u^\prime(s)}{s^2}.
	\]
	Then, for $T>2R$, integration by parts gives us
	\begin{eqnarray}\label{wwe1}
		\int_{2R}^T\frac{h_u(s)}{s}u^2(s)ds&=&2\int_{2R}^T\frac{h_u(s)h_u^\prime(s)}{s^2}ds\nonumber\\
		&=&\left[\frac{h_u^2(s)}{s^2}\right]_{2R}^T+2\int_{2R}^T\frac{h_u^2(s)}{s^3}ds.
	\end{eqnarray}
	We will show first that 
	\[
	\lim_{T\to\infty}\frac{h_u^2(T)}{T^2}=0.
	\]
	Indeed, notice that for any $s\in[T,2T]$ we have 
	\[
	h_u(s)\geq h_u(T).
	\]
	Thus
	\begin{eqnarray*}
		\int_T^{2T}\frac{h_u^3(s)}{s^3}ds&\geq& h_u^3(T)\int_{T}^{2T}\frac{1}{s^3}ds\nonumber\\
		&=&\frac{3}{8}\frac{h_u^3(T)}{T^2}.
	\end{eqnarray*}
	Since
	\[
	\int_{T}^{2T}\frac{h_u^3(s)}{s^3}ds\to0\quad\text{as }\,\, T\to\infty
	\]
	(since $\int_0^\infty h_u^3(s)s^{-3}ds<\infty$ for $u\in\mathcal{E}(\R^2)$), this implies that
	\[
	\frac{h_u^3(T)}{T^2}\to0\quad\text{as }\,\, T\to\infty.
	\]
	Consequently,
	\begin{eqnarray}\label{wwe2}
		\frac{h_u^2(T)}{T^2}=\left(\frac{h_u^3(T)}{T^2}\right)^{2/3}\frac{1}{T^{2/3}}\to0\quad\text{as }\,\,T\to\infty.
	\end{eqnarray}
	Now, notice that since
	\[
	\frac{h_u^2(s)}{s^3}=\left(\frac{h_u^3(s)}{s^3}\right)^{2/3}\frac{1}{s},
	\]
	we have
	\begin{eqnarray}\label{wwe3}
		\int_{2R}^\infty\frac{h_u^2(s)}{s^3}ds\leq\left(\int_{2R}^\infty\frac{h_u^3(s)}{s^3}ds\right)^{2/3}\left(\int_{2R}^{\infty}\frac{1}{s^3}ds\right)^{1/3}<\infty.
	\end{eqnarray}
	Combining \eqref{wwe1}, \eqref{wwe2} and \eqref{wwe3} we conclude that indeed 
	\[
	K(|x|)\in L^\infty_{\text{loc}}(\R^2)\subset L^\theta_{\text{loc}}(\R^2),\quad\forall\,\,1\leq\theta\le\infty,
	\]
	and this concludes the proof.
	
\end{proof}

\begin{theorem}\label{poh-identity}
	Let $\sigma\in[0,2)$, let $f:\R\to\R$ be a continuous function with $F(t):=\int_0^tf(\tau)\,d\tau$, and let $u\in\mathcal{E}(\R^2)$ be a solution of
	\[
	-\Delta u+\left(\frac{h_u^2(|x|)}{|x|^2}+\int_{|x|}^{\infty}\frac{h_u(s)}{s}u^2(s)ds\right)u=\frac{f(u)}{|x|^\sigma},\quad\text{in }\,\R^2.
	\]
	If $u\in W^{2,2}_{\text{loc}}(\R^2)$ and $F(u)/|x|^\sigma\in L^1(\R^2)$, then $u$ satisfies the Poho\v{z}aev type identity
	\[
	2\int_{\R^2}\frac{h_u^2(|x|)}{|x|^2}u^2(x)dx=(2-\sigma)\int_{\R^2}\frac{F(u(x))}{|x|^\sigma}dx.
	\]
\end{theorem}
\begin{proof}
	Let $\varphi\in C_c^\infty(\R)$ with $\varphi(r)=1$ if $r\in(-1,1)$ and $\varphi(r)=0$ if $r\notin(-2,2)$, and define, for each $\delta>0$, $v_\delta\in\mathcal{E}(\R^2)$ given by
	\[
	v_\delta(x):=\varphi(\delta |x|)\nabla u(x)\cdot x.
	\]
	Since $u\in W^{2,2}_{\text{loc}}(\R^2)$, $v_\delta$ is a radial function in $H^1(\R^2)$ with compact support. So $\|v_\delta\|_C<\infty$ by the proof of Lemma \ref{density2}, which only uses that the function is radial, supported in $B_R$, and belongs to $L^s(B_R)$ for some $s>3$. Hence $v_\delta\in\mathcal{E}(\R^2)$ is an admissible test function. Moreover, $f(u)$ is bounded on the support of $v_\delta$ since $W^{2,2}_{\text{loc}}(\R^2)\subset C(\R^2)$, so all the integrals below are finite. In polar coordinates,
	\[
	v_\delta(r)=\varphi(\delta r)u^\prime(r)r.
	\]
	All boundary terms at $r=\infty$ in the integrations by parts below vanish since $\varphi(\delta\,\cdot)$ has compact support. The boundary terms at $r=0$ also vanish. Indeed, $u$ and $F(u)$ are bounded near $0$ since $u$ is continuous, $h_u(r)\to0$ as $r\to0$, $K(r)=\int_r^\infty\frac{h_u(s)}{s}u^2(s)ds$ is bounded near $0$ by Lemma \ref{poh2}, and $r^{2-\sigma}\to0$ since $\sigma<2$. Moreover, since $(ru^\prime)^\prime=r\Delta u$ and $r\Delta u\in L^1(0,1)$ for radial $u\in W^{2,2}_{\text{loc}}(\R^2)$, the limit $\ell:=\lim_{r\to0}ru^\prime(r)$ exists. If $\ell\neq0$, then $|u^\prime(r)|\ge|\ell|/(2r)$ near $0$, contradicting $\int_0^1r(u^\prime)^2dr<\infty$. So $\ell=0$ and
	\[
	|ru^\prime(r)|=\left|\int_0^rs\Delta u(s)\,ds\right|\le\frac{r}{\sqrt2}\left(\int_0^rs|\Delta u(s)|^2ds\right)^{1/2}=o(r)\quad\text{as }r\to0,
	\]
	so that $r^2(u^\prime(r))^2\to0$.
	Testing the equation against $v_\delta$ gives us
	\begin{eqnarray}\label{p0}
		\int_{\R^2}\nabla u\cdot\nabla v_\delta+\int_{\R^2}\left(\frac{h_u^2(|x|)}{|x|^2}+\int_{|x|}^{\infty}\frac{h_u(s)}{s}u^2(s)ds\right)uv_\delta=\int_{\R^2}\frac{f(u)v_\delta}{|x|^\sigma}.
	\end{eqnarray}
	Now, notice that
	\begin{eqnarray}\label{p1}
		\frac{1}{2\pi}\int_{\R^2}\left(\frac{h_u^2(|x|)}{|x|^2}+\int_{|x|}^{\infty}\frac{h_u(s)}{s}u^2(s)ds\right)uv_\delta\nonumber
		\\=\int_0^\infty\left(\frac{h_u^2(r)}{r^2}+\int_r^\infty\frac{h_u(s)}{s}u^2(s)ds\right)u(r)\varphi(\delta r)u^\prime(r)r^2dr.
	\end{eqnarray}
	Setting \[ K(r)=\int_r^\infty\frac{h_u(s)}{s}u^2(s)ds
	\]
	and noting that 
	\[
	u(r)u^\prime(r)=\frac{1}{2}(u^2(r))^\prime,
	\]
	we see that \eqref{p1} gives
	\begin{eqnarray}\label{p2}
		\frac{1}{\pi}\int_{\R^2}\left(\frac{h_u^2(|x|)}{|x|^2}+\int_{|x|}^{\infty}\frac{h_u(s)}{s}u^2(s)ds\right)uv_\delta
		&=&\int_0^\infty\left(h_u^2(r)+r^2K(r)\right)\varphi(\delta r)(u^2(r))^\prime dr\nonumber\\
		&=:&A+B.
	\end{eqnarray}
	Then after integrating by parts we get
	\begin{eqnarray*}
		A=-\int_0^\infty\left(2h_u(r)\varphi (\delta r)h_u^\prime(r)+\delta h_u^2(r)\varphi^\prime(\delta r)\right)u^2(r)dr,
	\end{eqnarray*}
	and since $h_u^\prime(r)=\frac{1}{2}ru^2(r)$, one gets
	\begin{eqnarray}\label{p3}
		A=-\int_0^\infty h_u(r)\varphi(\delta r)u^4(r)rdr-\delta\int_0^\infty h_u^2(r)\varphi^\prime(\delta r)u^2(r)dr.
	\end{eqnarray}
	We also have, after integrating by parts
	\begin{eqnarray*}
		B=-\int_0^\infty\left(2rK(r)\varphi(\delta r)+r^2K^\prime(r)\varphi(\delta r)+\delta r^2K(r)\varphi^\prime(\delta r)\right)u^2(r)dr,
	\end{eqnarray*}
	and since 
	\[
	K^\prime(r)=-\frac{h_u(r)}{r}u^2(r)
	\]
	we have
	\begin{eqnarray}\label{p4}
		B=-2\int_0^\infty rK(r)\varphi(\delta r)u^2(r)dr+\int_0^\infty rh_u(r)\varphi(\delta r)u^4(r)dr\nonumber\\
		-\delta\int_0^\infty r^2K(r)\varphi^\prime(\delta r)u^2(r)dr.
	\end{eqnarray}
	Combining \eqref{p2}, \eqref{p3} and \eqref{p4} we have
	\begin{eqnarray}\label{p5}
		\frac{1}{\pi}\int_{\R^2}\left(\frac{h_u^2(|x|)}{|x|^2}+\int_{|x|}^{\infty}\frac{h_u(s)}{s}u^2(s)ds\right)uv_\delta=-\delta\int_0^\infty h_u^2(r)\varphi^\prime(\delta r)u^2(r)dr\nonumber\\
		-2\int_0^\infty rK(r)\varphi(\delta r)u^2(r)dr-\delta\int_0^\infty r^2 K(r)\varphi^\prime(\delta r)u^2(r)dr.
	\end{eqnarray}
	By Fubini's theorem, it is easy to see that
	\begin{eqnarray}\label{p5-fubini}
		\int_0^\infty rK(r)u^2(r)dr=2\int_0^\infty\frac{h_u^2(s)}{s}u^2(s)ds<\infty,
	\end{eqnarray}
	the finiteness holding since $u\in\mathcal{E}(\R^2)$ (see Lemma \ref{l0}). We now justify the passage to the limit as $\delta\to0$ in \eqref{p5} by Lebesgue's dominated convergence theorem, for $\delta\in(0,1]$. Since $\varphi\equiv1$ on $(-1,1)$ and $\varphi\equiv0$ off $(-2,2)$, $\varphi^\prime(\delta r)=0$ unless $\delta r\in[1,2]$, i.e., unless $\delta\le2/r$. Hence, for every $r>0$ and $\delta\in(0,1]$,
	\[
	\delta\, h_u^2(r)\left|\varphi^\prime(\delta r)\right|u^2(r)\le2\|\varphi^\prime\|_\infty\,\frac{h_u^2(r)u^2(r)}{r}
	\]
	and
	\[
	\delta\, r^2K(r)\left|\varphi^\prime(\delta r)\right|u^2(r)\le2\|\varphi^\prime\|_\infty\, rK(r)u^2(r),
	\]
	and both majorants are, respectively, integrable on $(0,\infty)$ by Lemma \ref{l0} and by \eqref{p5-fubini}. Likewise $\left|\varphi(\delta r)\right|\le\|\varphi\|_\infty$ for all $r,\delta$, so $2rK(r)\varphi(\delta r)u^2(r)$ is dominated by the integrable function $2\|\varphi\|_\infty rK(r)u^2(r)$. Since, for each fixed $r>0$, $\varphi(\delta r)\to\varphi(0)=1$ and $\delta\varphi^\prime(\delta r)\to0$ as $\delta\to0^+$, dominated convergence applied term by term in \eqref{p5} gives
	\begin{eqnarray}\label{p6}
		\frac{1}{\pi}\lim_{\delta\to0^+}\int_{\R^2}\left(\frac{h_u^2(|x|)}{|x|^2}+\int_{|x|}^{\infty}\frac{h_u(s)}{s}u^2(s)ds\right)uv_\delta=-2\int_0^\infty rK(r)u^2(r)dr.
	\end{eqnarray}
	This together with \eqref{p5-fubini} yields
	\begin{eqnarray}\label{p7}
		\lim_{\delta\to0^+}\int_{\R^2}\left(\frac{h_u^2(|x|)}{|x|^2}+\int_{|x|}^{\infty}\frac{h_u(s)}{s}u^2(s)ds\right)uv_\delta=-4\pi\int_{0}^\infty\frac{h_u^2(s)}{s}u^2(s)ds.
	\end{eqnarray}
	
	It remains to compute the limit of the right-hand side of \eqref{p0}. Since $f(u(r))u^\prime(r)=\left(F(u(r))\right)^\prime$,
	\begin{eqnarray}\label{p8}
		\int_{\R^2}\frac{f(u)v_\delta}{|x|^\sigma}dx&=&2\pi\int_0^\infty\left(F(u(r))\right)^\prime\varphi(\delta r)r^{2-\sigma}dr\nonumber\\
		&=&-2\pi\int_0^\infty F(u(r))\left(\delta\varphi^\prime(\delta r)r^{2-\sigma}+(2-\sigma)\varphi(\delta r)r^{1-\sigma}\right)dr,
	\end{eqnarray}
	after integrating by parts, the boundary terms vanishing since $r^{2-\sigma}\to0$ as $r\to0$ (as $\sigma<2$) and $\varphi$ has compact support. Since $F(u)/|x|^\sigma\in L^1(\R^2)$ by hypothesis, i.e.\ $2\pi\int_0^\infty\frac{F(u(r))}{r^\sigma}\,r\,dr<\infty$, we may again pass to the limit as $\delta\to0^+$ in \eqref{p8} by dominated convergence. As before, $\delta\le2/r$ on the support of $\varphi^\prime(\delta\,\cdot)$, so, for $\delta\in(0,1]$,
	\[
	\begin{aligned}
		\delta |F(u(r))|\left|\varphi^\prime(\delta r)\right|r^{2-\sigma}&\le2\|\varphi^\prime\|_\infty\,\frac{|F(u(r))|}{r^\sigma}\,r,\\
		(2-\sigma)|F(u(r))|\left|\varphi(\delta r)\right|r^{1-\sigma}&\le(2-\sigma)\|\varphi\|_\infty\,\frac{|F(u(r))|}{r^\sigma}\,r,
	\end{aligned}
	\]
	both dominated (up to a constant) by the integrable function $\frac{|F(u(r))|}{r^\sigma}r$. Since $\delta\varphi^\prime(\delta r)\to0$ and $\varphi(\delta r)\to1$ pointwise as $\delta\to0^+$, dominated convergence gives
	\begin{eqnarray}\label{p9}
		\lim_{\delta\to0^+}\int_{\R^2}\frac{f(u)v_\delta}{|x|^\sigma}dx=-(2-\sigma)\int_{\R^2}\frac{F(u)}{|x|^\sigma}dx.
	\end{eqnarray}
	
	Similarly, one can show that
	\[
	\int_{\R^2}\nabla u\cdot\nabla v_\delta dx=\pi\delta\int_0^\infty\varphi^\prime(\delta r)r^2(u^\prime(r))^2dr,
	\]
	and, exactly as above, this vanishes as $\delta\to0^+$ by dominated convergence. Indeed, on the support of $\varphi^\prime(\delta\,\cdot)$ we have $\delta\le2/r$, so
	\[
	\delta\, r^2\left|\varphi^\prime(\delta r)\right|(u^\prime(r))^2\le2\|\varphi^\prime\|_\infty\, r(u^\prime(r))^2,
	\]
	and the majorant is integrable on $(0,\infty)$ since $\int_0^\infty r(u^\prime(r))^2\,dr=\frac{1}{2\pi}\|\nabla u\|_{L^2(\R^2)}^2<\infty$. Since $\delta\varphi^\prime(\delta r)\to0$ pointwise as $\delta\to0^+$ for each fixed $r>0$ (as $\varphi^\prime$ is bounded), dominated convergence gives
	\begin{eqnarray}\label{p10}
		\lim_{\delta\to0^+}\int_{\R^2}\nabla u\cdot\nabla v_\delta dx=0.
	\end{eqnarray}
	Combining \eqref{p7}, \eqref{p9} and \eqref{p10} with \eqref{p0} we get
	\[
	2\int_{\R^2}\frac{h_u^2(|x|)}{|x|^2}u^2(x)dx=(2-\sigma)\int_{\R^2}\frac{F(u(x))}{|x|^\sigma}dx,
	\]
	and this concludes the proof.
	
\end{proof}

\subsection{The scaled eigenvalue problem}

We now turn to the scaled eigenvalue problem
\begin{equation}\label{eigenvalue problem}
	-\Delta u+\left(\frac{h_u^2(|x|)}{|x|^2}+\int_{|x|}^{\infty}\frac{h_u(s)}{s}\,u^2(s)\,ds\right)u=\lambda\,\frac{|u|^{q-2}u}{|x|^\sigma}\quad\text{in }\R^2,
\end{equation}
where $0<\sigma<1$ and $q=4-\sigma$. These assumptions are in force throughout this subsection. For $u,v\in\mathcal{E}(\R^2)$, let
\[
B_s(u)\,v=\int_{\R^2}\frac{|u|^{q-2}uv}{|x|^\sigma}\,dx,\qquad J_s(u)=\frac{1}{q}\int_{\R^2}\frac{|u|^q}{|x|^\sigma}\,dx.
\]
Since $q=4-\sigma>\max\set{4-3\sigma,\,3-\frac32\,\sigma}$, these are well-defined by Proposition \ref{w-emb} and H\"older's inequality. Then $u\in\mathcal{E}(\R^2)$ is a solution of \eqref{eigenvalue problem} if and only if $A_s(u)=\lambda\,B_s(u)$ in $\mathcal{E}(\R^2)^*$. We first show that solutions are regular enough to satisfy the Poho\v{z}aev identity of Theorem \ref{poh-identity}.

\begin{lemma}\label{poh1}
	Let $u\in\mathcal{E}(\R^2)$, $\lambda\in\R$, and
	\[
	V^+(x):=\lambda\frac{|u(x)|^{q-2}}{|x|^\sigma}.
	\]
	Then $V^+\in L^\theta_{\text{loc}}(\R^2)$ for all $1\leq\theta<2/\sigma$, with the convention that $2/\sigma=+\infty$ if $\sigma=0$.
\end{lemma}
\begin{proof}
	If $\lambda=0$ there is nothing to prove, so let $\lambda\neq0$, and suppose $\sigma>0$. Notice that
	\[
	\frac{1}{|\lambda|^\theta}\|V^+\|^\theta_{L^\theta(B_R)}=\int_{B_R}\frac{|u|^{(q-2)\theta}}{|x|^{\sigma\theta}}dx.
	\]
	By Corollary \ref{Lp embed} we can handle the power of $u$. The only issue is the singular weight $|x|^{-\sigma\theta}$. We can employ H\"older's inequality with $a,a^\prime>1$ such that $1/a+1/a^\prime=1$. Then
	\begin{eqnarray*}
		\int_{B_R}\frac{|u|^{(q-2)\theta}}{|x|^{\sigma\theta}}dx\leq\left(\int_{B_R}|x|^{-\sigma\theta a}\right)^{1/a}\left(\int_{B_R}|u|^{(q-2)\theta a^\prime}dx\right)^{1/a^\prime}.
	\end{eqnarray*}
	The second integral is finite by Corollary \ref{Lp embed}. The first one is finite in dimension $2$ exactly when
	\[
	\sigma\theta a<2.
	\]
	This implies that we can choose $a>1$ close to $1$ if and only if 
	\[
	\sigma\theta<2.
	\]
	The case $\sigma=0$ is a consequence of Corollary \ref{Lp embed}. This concludes the proof.
\end{proof}
\begin{lemma}\label{poh3}
	If $u\in\mathcal{E}(\R^2)$ is a solution of \eqref{eigenvalue problem}, then $u\in W^{2,\theta}_{\text{loc}}(\R^2)$ for any $1\leq\theta<2/\sigma$.
\end{lemma}
\begin{proof}
	Suppose $u\in\mathcal{E}(\R^2)$ is a solution of \eqref{eigenvalue problem}. Since $u$ and the coefficients below are radial, the weak formulation, which a priori involves only radial test functions, extends to all $\varphi\in C_c^\infty(\R^2)$ by replacing $\varphi$ with its rotational average $\varphi^\#\in C_{c,\text{rad}}^\infty(\R^2)$ (both $\int\nabla u\cdot\nabla\varphi\,dx$ and $\int Vu\varphi\,dx$ are unchanged under this replacement). Hence $u$ is a solution of the equation
	\[
	-\Delta u=V(x)u,\quad\text{in }\, \mathcal{D}^\prime(\R^2)
	\]
	with $V(x)=V^+(x)-V^-(x)$ where
	\[
	V^+(x)=\lambda\frac{|u|^{q-2}}{|x|^\sigma},\quad V^-(x)=\frac{h_u^2(|x|)}{|x|^2}+\int_{|x|}^\infty\frac{h_u(s)}{s}u^2(s)ds,
	\]
	where $h_u(s)=\int_0^s\frac{l}{2}u^2(l)dl$. By Lemmas \ref{poh1} and \ref{poh2}, together with $u\in L^r_{\text{loc}}(\R^2)$ for all $r<\infty$ (Corollary \ref{Lp embed} and Lemma \ref{l1-emb-1}) and H\"older's inequality, we have that $Vu\in L^\theta_{\text{loc}}(\R^2)$ for all $1\leq\theta<2/\sigma$. Given a ball $B$, let $w$ be the Newtonian potential of $-\chi_{2B}Vu$, so that $\Delta w=-Vu=\Delta u$ in $2B$. By the classical Calder\'on--Zygmund inequality, \cite[Theorem 9.9]{MR1814364}, $w\in W^{2,\theta}(2B)$ for $1<\theta<2/\sigma$, and $u-w$ is harmonic in $2B$ by Weyl's lemma, hence smooth on $\overline{B}$. Hence $u\in W^{2,\theta}_{\text{loc}}(\R^2)$ for all $1<\theta<2/\sigma$, and therefore also for $\theta=1$. This concludes the proof.
\end{proof}

\begin{corollary}\label{poh-identity-eigen}
	Let $u\in\mathcal{E}(\R^2)$ be a solution of \eqref{eigenvalue problem}. Then $u$ satisfies the following Poho\v{z}aev type identity
	\[
	2\int_{\R^2}\frac{h_u^2(|x|)}{|x|^2}u^2(x)dx=\lambda\frac{2-\sigma}{q}\int_{\R^2}\frac{|u(x)|^q}{|x|^\sigma}dx.
	\]
\end{corollary}
\begin{proof}
	Apply Theorem \ref{poh-identity} with $f(t)=\lambda|t|^{q-2}t$, so that $F(t)=\lambda|t|^q/q$. Since $\sigma<1$, $u\in W^{2,2}_{\text{loc}}(\R^2)$ by Lemma \ref{poh3}. It remains to check that $F(u)/|x|^\sigma\in L^1(\R^2)$, i.e. that $\int_{\R^2}|u|^q/|x|^\sigma\,dx<\infty$. Since $\sigma>0$, $q=4-\sigma$ satisfies $q>\max\left\{4-3\sigma,3-\frac{3}{2}\sigma\right\}$ (since $4-\sigma>4-3\sigma\iff\sigma>0$, and $4-\sigma>3-3\sigma/2$ always), so this follows from Proposition \ref{w-emb}. The conclusion is now immediate from Theorem \ref{poh-identity}.
\end{proof}

The next lemma shows that $(H_{12})$ holds.

\begin{lemma}\label{lem-H12}
	If $u\in\mathcal{E}(\R^2)$ is a solution of \eqref{eigenvalue problem}, then
	\[
	I_s(u)=\lambda\,J_s(u).
	\]
\end{lemma}
\begin{proof}
	Testing \eqref{eigenvalue problem} with $u$ and using \eqref{pn0} gives
	\begin{equation}\label{pn1}
		\int_{\R^2}|\nabla u|^2\,dx+3\int_{\R^2}\frac{h_u^2(|x|)}{|x|^2}\,u^2\,dx=\lambda\int_{\R^2}\frac{|u|^q}{|x|^\sigma}\,dx.
	\end{equation}
	Multiplying \eqref{pn1} by $1/2$, subtracting the identity in Corollary \ref{poh-identity-eigen} multiplied by $1/2$, and noting that $1/2-(2-\sigma)/2q=1/q$ since $q+\sigma=4$, we get
	\[
	\frac{1}{2}\int_{\R^2}|\nabla u|^2\,dx+\frac{1}{2}\int_{\R^2}\frac{h_u^2(|x|)}{|x|^2}\,u^2\,dx=\frac{\lambda}{q}\int_{\R^2}\frac{|u|^q}{|x|^\sigma}\,dx. \qedhere
	\]
\end{proof}

\begin{proposition}\label{prop-hyp}
	The operators $A_s$ and $B_s$ are scaled operators on $\mathcal{E}(\R^2)$ with $s=2$ and potentials $I_s$ and $J_s$, respectively, and they satisfy $(H_6)$--$(H_{10})$ and $(H_{12})$.
\end{proposition}
\begin{proof}
	By Lemma \ref{lem-As}, $A_s$ is a scaled operator with potential $I_s$, and $(H_6)$ follows from \eqref{pn0}. Hypothesis $(H_7)$ holds by Lemma \ref{H7lem}.
	
	The Nemytskii operator $w\mapsto|w|^{q-2}w$ is continuous from $L^q_\sigma(\R^2)$ to $L^{q/(q-1)}_\sigma(\R^2)$ and maps bounded sets into bounded sets, and
	\[
	\left|B_s(u)\,v-B_s(w)\,v\right|\le\left\||u|^{q-2}u-|w|^{q-2}w\right\|_{L^{q/(q-1)}_\sigma(\R^2)}\|v\|_{L^q_\sigma(\R^2)}\quad\forall u,v,w\in\mathcal{E}(\R^2)
	\]
	by H\"older's inequality. Since the embedding $\mathcal{E}(\R^2)\emb L^q_\sigma(\R^2)$ is compact by Proposition \ref{w-emb}, it follows that $B_s\in C(\mathcal{E}(\R^2),\mathcal{E}(\R^2)^*)$, that $B_s$ maps bounded sets into bounded sets, and that $(H_9)$ holds. Clearly, $B_s$ is odd, $J_s\in C^1(\mathcal{E}(\R^2),\R)$ with $J_s^\prime=B_s$, and $(H_8)$ holds. The change of variables $y=tx$ gives $B_s(u_t)\,v_t=t^{q+\sigma-2}\,B_s(u)\,v=t^2\,B_s(u)\,v$. So $B_s$ is a scaled operator with potential $J_s$.
	
	Since $I_s(u)=\frac12\,\|\nabla u\|_{L^2(\R^2)}^2+\frac12\,\|u\|_C^6$ and $\|u\|^2=\|\nabla u\|_{L^2(\R^2)}^2+\|u\|_C^2$, $(H_{10})$ holds. Finally, $(H_{12})$ holds by Lemma \ref{lem-H12}.
\end{proof}

\begin{proof}[Proof of Theorem \ref{thm-eigen}]
	By Lemma \ref{lem-scaling} and Proposition \ref{prop-hyp}, the hypotheses $(H_1)$--$(H_{10})$ and $(H_{12})$ hold. Since
	\[
	\w{\Psi}(u)=\frac{1}{J_s(u)}=\frac{q}{\displaystyle\int_{\R^2}\frac{|u|^q}{|x|^\sigma}\,dx},\quad u\in\M_s,
	\]
	Theorem \ref{Theorem 301} shows that $\lambda_k\nearrow\infty$ is a sequence of eigenvalues of problem \eqref{eigenvalue problem} and that $\lambda_1=\min_{\M_s}\w{\Psi}>0$. If $u$ is a nontrivial solution of \eqref{eigenvalue problem} for some $\lambda\in\R$, then so is $\w{u}=u_t$ with $t=I_s(u)^{-1/2}$, and $\w{u}\in\M_s$. Then $\lambda\,J_s(\w{u})=I_s(\w{u})=1$ by Lemma \ref{lem-H12}, so $\lambda=\w{\Psi}(\w{u})\ge\lambda_1$.
\end{proof}

\section{The Brezis--Nirenberg type problem}\label{sec:brezis-nirenberg}

In this section we prove Theorem \ref{th1}. We consider the problem
\begin{equation}\label{BN}
	-\Delta u+\left(\frac{h^2_u(|x|)}{|x|^2}+\int_{|x|}^\infty\frac{h_u(s)}{s}\,u^2(s)\,ds\right)u=\lambda\,\frac{|u|^{q-2}u}{|x|^\sigma}\,e^{\alpha u^2}\quad\text{in }\R^2,
\end{equation}
where $0<\sigma<1$, $q=4-\sigma$, $\alpha>0$, and $\lambda>0$. These assumptions are in force throughout this section. The restriction $\sigma<1$ is used to obtain the $W^{2,2}_{\text{loc}}$ regularity needed for the Poho\v{z}aev identity (see Lemmas \ref{poh3} and \ref{BNreg}), and it also ensures that the weight $|x|^{-2\sigma}$ that appears in the proof of Theorem \ref{th1} is covered by Proposition \ref{w-emb}.

\subsection{The energy functional}

The energy functional associated with problem \eqref{BN} is
\begin{equation}\label{BN-energy}
	\Phi(u)=\frac{1}{2}\int_{\R^2}|\nabla u|^2\,dx+\frac{1}{2}\int_{\R^2}\frac{h_u^2(|x|)}{|x|^2}\,u^2\,dx-\lambda\int_{\R^2}\frac{F(u)}{|x|^\sigma}\,dx,
\end{equation}
where
\[
F(t)=\int_0^t|s|^{q-2}s\,e^{\alpha s^2}ds=\int_0^{|t|}s^{q-1}\,e^{\alpha s^2}ds.
\]
This is the functional $\mathcal{J}$ in \eqref{energy} for the nonlinearity in Theorem \ref{th1}. The following lemma shows that $\Phi$ is well-defined on $\mathcal{E}(\R^2)$.

\begin{lemma}\label{BN1}
	We have that $\Phi(u)\in\R$ for every $u\in\mathcal{E}(\R^2)$.
\end{lemma}
\begin{proof}
	We just need to verify that 
	\[
	\int_{\R^2}\frac{F(u)}{|x|^\sigma}dx<\infty,\quad\,\,\forall u\in\mathcal{E}(\R^2).
	\]
	Note that 
	\[
	F(t)=\frac{|t|^q}{q}+\Theta(t)
	\]
	where 
	\[
	\Theta(t)=\int_{0}^{|t|}s^{q-1}\left(e^{\alpha s^2}-1\right)ds,
	\]
	Let
	\[
	K_\beta(t)=e^{\beta t^2}-1-\beta t^2.
	\]
	We will first prove that for any $\varepsilon>0$ there exists a constant $C_\varepsilon>0$ such that 
	\[
	0\leq \Theta(t)\leq C_\varepsilon K_{\alpha+\varepsilon}(t)
	\]
	for all $t\in\R$. Indeed, let us first suppose that $|t|\leq1$. Then for every $0\leq s\leq1$ the mean value theorem gives
	\[
	e^{\alpha s^2}-1\leq \alpha e^\alpha s^2,
	\]
	consequently, for every $|t|\leq1$ one gets
	\begin{eqnarray}\label{BN1-1}
		\Theta(t)\leq\alpha e^\alpha\int_0^{|t|}s^{q+1}ds=\frac{\alpha e^\alpha}{q+2}|t|^{q+2}.
	\end{eqnarray}
	Since $q+2>4$, one has $|t|^{q+2}\leq |t|^4$. On the other hand, we have
	\[
	K_\beta(t)=\sum_{k=2}^\infty\frac{\beta^{k}t^{2k}}{k!}\geq \frac{\beta^2|t|^4}{2}.
	\]
	This combined with \eqref{BN1-1} gives
	\begin{eqnarray}\label{BN1-2}
		\Theta(t)\leq \frac{2\alpha e^\alpha}{(q+2)\beta^2}K_\beta(t)
	\end{eqnarray}
	for all $|t|\leq1$. Now, suppose that $|t|\geq1$. Then
	\[
	\Theta(t)\leq \int_0^{|t|}s^{q-1}e^{\alpha s^2}ds\leq |t|^qe^{\alpha t^2}
	\]
	and since given any $\varepsilon>0$ and $q\geq1$ there exists a constant $C_{\varepsilon,q}>0$ such that
	\[
	|t|^q\leq C_{\varepsilon,q}e^{\varepsilon t^2/2}
	\]
	for all $t\in\R$, we then have
	\[
	\Theta(t)\leq C_{\varepsilon,q}e^{(\alpha+\varepsilon/2)t^2}.
	\]
	Now, choosing $\beta=\alpha+\varepsilon$, it is easy to see that there exists a constant $\overline{C}>0$ such that
	\[
	e^{(\alpha+\varepsilon/2)t^2}\leq \overline{C}\left(e^{\beta t^2}-1-\beta t^2\right)
	\]
	for all $|t|\geq1$. This implies, after renaming the constants, that there exists a constant $C_{\varepsilon,q}>0$ such that
	\[
	\Theta(t)\leq C_{\varepsilon,q}\left(e^{\beta t^2}-1-\beta t^2\right)=C_{\varepsilon,q} K_\beta(t)
	\]
	for all $|t|\geq1$. This combined with \eqref{BN1-2} (with $\beta=\alpha+\varepsilon$) proves that
	\begin{eqnarray}\label{BN1-3}
		0\leq \Theta(t)\leq C_{\varepsilon,q,\alpha} K_{\alpha +\varepsilon}(t)
	\end{eqnarray}
	for all $t\in\R$. Since $\int_{\R^2}|u|^q|x|^{-\sigma}dx<\infty$ by Proposition \ref{w-emb} (note that $q=4-\sigma>\max\{4-3\sigma,3-\frac{3}{2}\sigma\}$ since $\sigma>0$), to prove that $\int_{\R^2}F(u)|x|^{-\sigma}dx<\infty$ it suffices to show that
	\[
	\int_{\R^2}\frac{K_{\beta}(u)}{|x|^\sigma}dx<\infty
	\]
	for all $\beta>0$.
	
	Note that
	\begin{eqnarray*}
		\int_{\R^2}\frac{K_\beta(u)}{|x|^\sigma}dx=\int_{B_1}\frac{K_\beta(u)}{|x|^\sigma}dx+\int_{\R^2\setminus B_1}\frac{K_\beta(u)}{|x|^\sigma}dx,
	\end{eqnarray*}
	and that
	\[
	\int_{\R^2\setminus B_1}\frac{K_\beta(u)}{|x|^\sigma}dx\leq\int_{\R^2}K_\beta(u)dx<\infty
	\]
	by Corollary \ref{crTM}, so it suffices to show that
	\[
	\int_{B_1}\frac{K_\beta(u)}{|x|^\sigma}dx<\infty.
	\]
	By employing H\"older's inequality one has 
	\begin{eqnarray}\label{BN1-4}
		\int_{B_1}\frac{K_\beta(u)}{|x|^\sigma}dx\leq\left(\int_{B_1}|x|^{-\sigma r }\right)^{1/r}\left(\int_{B_1}K_\beta(u)^{r^\prime}\right)^{1/r^\prime}
	\end{eqnarray}
	where $r>1$ and $1/r+1/r^\prime=1$. Since $\sigma<2$, one can choose $r>1$ so that $r\sigma<2$ leading to $\int_{B_1}|x|^{-\sigma r}<\infty$. Now, it is easy to see that there exists $\gamma>\beta r^\prime$ and a constant $C>0$ such that
	\[
	K_\beta(t)^{r^\prime}\leq C K_\gamma(t),\quad\forall t\in\R.
	\]
	This combined with Corollary \ref{crTM} and \eqref{BN1-4} finishes the proof.
\end{proof}

Throughout the rest of this section we write
\[
f(t):=|t|^{q-2}te^{\alpha t^2},\qquad t\in\R
\]
(this $f$ differs from the function $f(|x|,t)$ in Theorem \ref{th1} by the factor $\lambda\,|x|^{-\sigma}$),
so that $F^\prime=f$ and $\Phi(u)=\frac12\|\nabla u\|_{L^2}^2+\mathcal{G}(u)-\lambda N(u)$, where $N(u):=\int_{\R^2}F(u)|x|^{-\sigma}dx$ and $\mathcal{G}(u)=\frac12\|u\|_C^6$ (see Lemma \ref{l0}).

\begin{lemma}\label{BN-C1}
	The functional $\Phi$ is even and of class $C^1$ on $\mathcal{E}(\R^2)$, with
	\[
	\Phi^\prime(u)v=A_s(u)v-\lambda\int_{\R^2}\frac{f(u)v}{|x|^\sigma}\,dx,\qquad u,v\in\mathcal{E}(\R^2),
	\]
	where $A_s$ is the operator of Section \ref{sec:css-eigenvalue}. In particular, critical points of $\Phi$ are the solutions of \eqref{BN}. By the rotational averaging argument in the proof of Lemma \ref{poh3}, they solve \eqref{BN} in $\mathcal{D}^\prime(\R^2)$.
\end{lemma}
\begin{proof}
	The functional $\Phi$ is even since $F$ and $\mathcal{G}$ are even. The functional $u\mapsto\frac12\|\nabla u\|_{L^2}^2+\mathcal{G}(u)$ is the potential $I_s$ of $A_s\in C(\mathcal{E}(\R^2),\mathcal{E}(\R^2)^*)$ (Section \ref{sec:css-eigenvalue}), so it suffices to show that $N\in C^1(\mathcal{E}(\R^2),\R)$ with $N^\prime(u)v=\int_{\R^2}f(u)v|x|^{-\sigma}dx$. We use three facts.
	
	(a) For every $w\in\mathcal{E}(\R^2)$, $\beta>0$ and $R>0$, $\int_{B_R}e^{\beta w^2}dx<\infty$ (Corollary \ref{crTM} and Lemma \ref{l1-emb0}), and $w\in L^s(B_R)$ for every $s<\infty$ with $\|w\|_{L^s(B_R)}\le C_{R,s}\|w\|$ (Lemma \ref{l1-emb-1} and the Sobolev embedding).
	
	(b) By \eqref{lem2E-1}, $\sup_{|x|\ge1}|w(x)|\le C_0\|w\|$ for every $w\in\mathcal{E}(\R^2)$.
	
	(c) Since $q=4-\sigma>\max\{4-3\sigma,3-\frac32\sigma\}$, Proposition \ref{w-emb} gives $\|w\|_{L^q_\sigma(\R^2)}\le C\|w\|$ for every $w\in\mathcal{E}(\R^2)$.
	
	Fix $a>1$ with $a\sigma<2$, so that $|x|^{-\sigma}\in L^a(B_1)$, and let $b,c>1$ with $\frac1a+\frac1b+\frac1c=1$.
	
	{\sl Step 1.} $N^\prime(u)$, defined by the above formula, belongs to $\mathcal{E}(\R^2)^*$. On $B_1$, H\"older's inequality gives $\int_{B_1}|f(u)||v||x|^{-\sigma}dx\le\||x|^{-\sigma}\|_{L^a(B_1)}\|f(u)\|_{L^b(B_1)}\|v\|_{L^c(B_1)}$, and $\|f(u)\|_{L^b(B_1)}<\infty$ since $|f(u)|^b\le C\left(|u|^{2(q-1)b}+e^{2\alpha bu^2}\right)$ and (a). On $\R^2\setminus B_1$ we have $|u|\le M:=C_0\|u\|$ by (b), hence $|f(u)|\le e^{\alpha M^2}|u|^{q-1}$ there, and by H\"older's inequality in $L^q_\sigma$ and (c),
	\[
	\int_{\R^2\setminus B_1}\frac{|f(u)||v|}{|x|^\sigma}dx\le e^{\alpha M^2}\|u\|_{L^q_\sigma(\R^2)}^{q-1}\|v\|_{L^q_\sigma(\R^2)}\le C\|v\|.
	\]
	Together with (a) for $v$, this shows $|N^\prime(u)v|\le C_u\|v\|$.
	
	{\sl Step 2.} $N$ is G\^ateaux differentiable with derivative $N^\prime(u)$. Let $u,v\in\mathcal{E}(\R^2)$ and $0<|\tau|\le1$. By the mean value theorem, $\tau^{-1}\left(F(u+\tau v)-F(u)\right)=f(u+\vartheta\tau v)v$ for some $\vartheta=\vartheta(x)\in(0,1)$, so that, with $w:=|u|+|v|$ (which belongs to $\mathcal{E}(\R^2)$, since $\mathcal{E}(\R^2)$ is a vector space and $|\nabla|u||=|\nabla u|$ a.e., $h_{|u|}=h_u$, so that $|u|,|v|\in\mathcal{E}(\R^2)$),
	\[
	\left|\frac{F(u+\tau v)-F(u)}{\tau}\right|\frac{1}{|x|^\sigma}\le\frac{w^qe^{\alpha w^2}}{|x|^\sigma}.
	\]
	The right-hand side is in $L^1(\R^2)$, on $B_1$ by H\"older's inequality with $|x|^{-\sigma}\in L^a(B_1)$ and (a), and on $\R^2\setminus B_1$ since $w\le C_0\|w\|$ there by (b), so that it is bounded by $e^{\alpha C_0^2\|w\|^2}w^q|x|^{-\sigma}\in L^1$ by (c). Since $f$ is continuous, the dominated convergence theorem gives $\tau^{-1}(N(u+\tau v)-N(u))\to N^\prime(u)v$ as $\tau\to0$.
	
	{\sl Step 3.} $N^\prime:\mathcal{E}(\R^2)\to\mathcal{E}(\R^2)^*$ is continuous. Let $u_n\to u$ in $\mathcal{E}(\R^2)$ and put $M:=C_0\sup_n\|u_n\|+C_0\|u\|$. On $\R^2\setminus B_1$ we have $|u_n|,|u|\le M$ by (b), and since $|f^\prime(t)|\le C_M|t|^{q-2}$ for $|t|\le M$, H\"older's inequality in $L^q_\sigma$ with exponents $\frac{q}{q-2},q,q$ and (c) give, for $\|v\|\le1$,
	\[
	\int_{\R^2\setminus B_1}\frac{|f(u_n)-f(u)||v|}{|x|^\sigma}dx\le C_M\left\||u_n|+|u|\right\|_{L^q_\sigma}^{q-2}\|u_n-u\|_{L^q_\sigma}\|v\|_{L^q_\sigma}\le C\|u_n-u\|\to0 .
	\]
	On $B_1$, for $\|v\|\le1$,
	\[
	\int_{B_1}\frac{|f(u_n)-f(u)||v|}{|x|^\sigma}dx\le\||x|^{-\sigma}\|_{L^a(B_1)}\|f(u_n)-f(u)\|_{L^b(B_1)}C_{1,c},
	\]
	so it suffices to show that $f(u_n)\to f(u)$ in $L^b(B_1)$. By the subsequence principle we may assume that $u_n\to u$ a.e. (Lemma \ref{l1-emb0}), and by Vitali's theorem it is enough to show that $\sup_n\int_{B_1}|f(u_n)|^{2b}dx<\infty$. Now $|f(u_n)|^{2b}\le C\left(|u_n|^{4(q-1)b}+e^{4\alpha bu_n^2}\right)$, the first term being bounded in $L^1(B_1)$ by (a). For the second, fix $\varepsilon>0$. Since $u_n^2\le(1+\varepsilon)(u_n-u)^2+(1+\varepsilon^{-1})u^2$, the Cauchy--Schwarz inequality gives
	\[
	\int_{B_1}e^{4\alpha bu_n^2}dx\le\left(\int_{B_1}e^{8\alpha b(1+\varepsilon)(u_n-u)^2}dx\right)^{1/2}\left(\int_{B_1}e^{8\alpha b(1+\varepsilon^{-1})u^2}dx\right)^{1/2},
	\]
	where the last factor is finite by (a). If $u_n=u$, then the first factor on the right-hand side equals $|B_1|^{1/2}$. If $u_n\ne u$, write $z_n:=(u_n-u)/\|u_n-u\|$, so that $\|\nabla z_n\|_{L^2}\le1$ and $\|z_n\|_C\le1$, and $8\alpha b(1+\varepsilon)(u_n-u)^2=\beta_nz_n^2$ with $\beta_n:=8\alpha b(1+\varepsilon)\|u_n-u\|^2\to0$. For $n$ large, $\beta_n\le2\pi$, and Proposition \ref{TM} (with $\Lambda=2$) and Lemma \ref{l1-emb0} give
	\[
	\int_{B_1}e^{\beta_nz_n^2}dx\le\int_{\R^2}\left(e^{2\pi z_n^2}-1-2\pi z_n^2\right)dx+|B_1|+2\pi\|z_n\|_{L^2(B_1)}^2\le M(2\pi,2)+\pi+2\pi K^2 ,
	\]
	where $K$ is the constant of Lemma \ref{l1-emb0}, so that $\|z_n\|_{L^2(B_1)}\le K\|z_n\|_C\le K$.
	Hence
	\[
	\sup_n\int_{B_1}|f(u_n)|^{2b}dx<\infty,
	\]
	and Vitali's theorem gives $f(u_n)\to f(u)$ in $L^b(B_1)$.
	
	Since $N$ is G\^ateaux differentiable with continuous G\^ateaux derivative $N^\prime:\mathcal{E}(\R^2)\to\mathcal{E}(\R^2)^*$, it is of class $C^1$, and the proof is complete.
\end{proof}

\subsection{Regularity and the Palais--Smale condition}

In this subsection we show that $\Phi$ satisfies the Palais--Smale condition below the level $\pi\,(2-\sigma)/\alpha$. We begin with a convergence lemma, which will be used to show that weak limits of Palais--Smale sequences are solutions of \eqref{BN}.

\begin{lemma}\label{lem03}
	Let $v\in C_c^\infty(\R^2)$. Suppose $u_j\to u$ a.e. on $\R^2$, and that there exists $R>0$ such that
	\[
	\sup_{j\in\N}\int_{B_R}\frac{|u_j|^{q}}{|x|^\sigma}e^{\alpha u_j^2}dx<\infty
	\]
	where $\text{supp }v\subset B_R$. Then 
	\[
	\int_{B_R}\frac{|u_j|^{q-2}u_jv}{|x|^\sigma}e^{\alpha u_j^2}dx\to\int_{B_R}\frac{|u|^{q-2}uv}{|x|^\sigma}e^{\alpha u^2}dx.
	\]
\end{lemma}
\begin{proof}
	Let 
	\[
	C:=\sup_{j\in\N}\int_{B_R}\frac{|u_j|^{q}}{|x|^\sigma}e^{\alpha u_j^2}dx,
	\]
	let $\varepsilon>0$, and choose $K>0$ such that $C/K<\varepsilon/2$. Then, given any measurable set $E\subset B_R$, we have
	\begin{eqnarray}\label{W06}
		\int_{E}\frac{|u_j|^{q-1}}{|x|^\sigma}e^{\alpha u_j^2}dx&=&\int_{E\cap\left\{|u_j|> K\right\}}\frac{|u_j|^{q-1}}{|x|^\sigma}e^{\alpha u_j^2}dx+\int_{E\cap\left\{|u_j|\le K\right\}}\frac{|u_j|^{q-1}}{|x|^\sigma}e^{\alpha u_j^2}dx\nonumber\\
		&=&\int_{E\cap\left\{|u_j|>K\right\}}\frac{|u_j|^q}{|u_j||x|^\sigma}e^{\alpha u_j^2}dx+\int_{E\cap\left\{|u_j|\le K\right\}}\frac{|u_j|^{q-1}}{|x|^\sigma}e^{\alpha u_j^2}dx\nonumber\\
		&\le&\frac{1}{K}\int_{E\cap\left\{|u_j|>K\right\}}\frac{|u_j|^q}{|x|^\sigma}e^{\alpha u_j^2}dx+\int_{E\cap\left\{|u_j|\le K\right\}}\frac{|u_j|^{q-1}}{|x|^\sigma}e^{\alpha u_j^2}dx\nonumber\\
		&\le&\frac{C}{K}+\int_{E}w_K(x)dx
	\end{eqnarray}
	where 
	\[
	w_K(x)=\frac{K^{q-1}}{|x|^\sigma}e^{\alpha K^2}.
	\]
	We have $w_K\in L^1(B_R)$ since $\sigma<2$. Consequently, there exists $\delta>0$ such that $\int_{E}w_K(x)dx<\varepsilon/2$ for any measurable set $E\subset B_R$ with $\left|E\right|<\delta$.  This together with \eqref{W06} implies that
	\[
	\int_{E}\frac{|u_j|^{q-1}}{|x|^\sigma}e^{\alpha u_j^2}dx< \varepsilon
	\]
	for any measurable set $E\subset B_R$ with $\left|E\right|<\delta$ and all $j\in\N$. Vitali's theorem now implies that
	\[
	\frac{|u_j|^{q-2}u_j}{|x|^\sigma}e^{\alpha u_j^2}\to\frac{|u|^{q-2}u}{|x|^\sigma}e^{\alpha u^2}
	\]
	in $L^1(B_R)$. Since $v\in L^\infty(B_R)$, the conclusion follows.
\end{proof}

\begin{lemma}\label{BNreg}
	If $u\in\mathcal{E}(\R^2)$ is a solution of \eqref{BN} and $\sigma<1$, then $u\in W^{2,2}_{\text{loc}}(\R^2)$.
\end{lemma}
\begin{proof}
	As in the proof of Lemma \ref{poh3}, $u$ solves $-\Delta u=V^+u-V^-u$ in $\mathcal{D}^\prime(\R^2)$, where
	\[
	V^+(x):=\lambda\frac{|u(x)|^{q-2}e^{\alpha u^2(x)}}{|x|^\sigma}
	\]
	and $V^-$ is as in Lemma \ref{poh2}. We first show that $V^+u\in L^\theta_{\text{loc}}(\R^2)$ for every $1\le\theta<2/\sigma$. Fix $R>0$ and $\theta<2/\sigma$, and choose $a>1$ close enough to $1$ that $\sigma\theta a<2$. By H\"older's inequality with $1/a+1/a^\prime=1$,
	\[
	\int_{B_R}\left|\frac{V^+u}{\lambda}\right|^\theta dx=\int_{B_R}\frac{|u|^{(q-1)\theta}e^{\alpha\theta u^2}}{|x|^{\sigma\theta}}dx\le\left(\int_{B_R}|x|^{-\sigma\theta a}dx\right)^{1/a}\left(\int_{B_R}|u|^{(q-1)\theta a^\prime}e^{\alpha\theta a^\prime u^2}dx\right)^{1/a^\prime}.
	\]
	The first factor is finite by the choice of $a$. For the second, note that, by Corollary \ref{crTM} together with $u\in L^2_{\text{loc}}(\R^2)$ (Lemma \ref{l1-emb0}), for every $\beta>0$
	\[
	\int_{B_R}e^{\beta u^2}dx=\int_{B_R}\left(e^{\beta u^2}-1-\beta u^2\right)dx+|B_R|+\beta\|u\|_{L^2(B_R)}^2<\infty,
	\]
	so that, since $u\in L^s_{\text{loc}}(\R^2)$ for every $s<\infty$ (Lemma \ref{l1-emb-1} together with the Sobolev embedding $H^1(B_R)\hookrightarrow L^s(B_R)$), Young's inequality gives a constant $C>0$ such that
	\[
	|u|^{(q-1)\theta a^\prime}e^{\alpha\theta a^\prime u^2}\le C\left(|u|^{2(q-1)\theta a^\prime}+e^{2\alpha\theta a^\prime u^2}\right)\quad\text{on }B_R,
	\]
	with both terms on the right integrable over $B_R$ by the two facts just recalled. Hence $V^+u\in L^\theta_{\text{loc}}(\R^2)$ for every $\theta<2/\sigma$.
	
	Since also $V^-\in L^\theta_{\text{loc}}(\R^2)$ for every $\theta\in[1,\infty)$ (Lemma \ref{poh2}) and $u\in L^s_{\text{loc}}(\R^2)$ for every $s<\infty$, a further application of H\"older's inequality gives $V^-u\in L^\theta_{\text{loc}}(\R^2)$ for every $\theta<2/\sigma$ as well. Consequently $-\Delta u=V^+u-V^-u\in L^\theta_{\text{loc}}(\R^2)$ for every $\theta<2/\sigma$. Choosing $\theta=2$, which is possible since $\sigma<1$, and arguing with the Newtonian potential exactly as in the proof of Lemma \ref{poh3}, the classical Calder\'on--Zygmund inequality, \cite[Theorem 9.9]{MR1814364}, gives $u\in W^{2,2}_{\text{loc}}(\R^2)$.
\end{proof}

\begin{corollary}\label{BNpoh}
	Let $u\in\mathcal{E}(\R^2)$ be a solution of \eqref{BN}. Then $u$ satisfies the Poho\v{z}aev type identity
	\[
	2\int_{\R^2}\frac{h_u^2(|x|)}{|x|^2}u^2(x)dx=(2-\sigma)\lambda\int_{\R^2}\frac{F(u)}{|x|^\sigma}dx.
	\]
\end{corollary}
\begin{proof}
	Apply Theorem \ref{poh-identity} with the nonlinearity $\lambda f(t)=\lambda|t|^{q-2}te^{\alpha t^2}$ in place of $f$, whose antiderivative is $\lambda F(t)$, with $F$ as in \eqref{BN-energy}. We have $u\in W^{2,2}_{\text{loc}}(\R^2)$ by Lemma \ref{BNreg} and $F(u)/|x|^\sigma\in L^1(\R^2)$ by Lemma \ref{BN1}. Theorem \ref{poh-identity} then gives exactly the stated identity.
\end{proof}

We are now ready to prove the following local Palais--Smale condition.
\begin{lemma}\label{BN-PS}
	$\Phi$ satisfies the $(PS)_c$ condition for all 
	\[
	0<c<\frac{\pi}{\alpha}(2-\sigma).
	\]
\end{lemma}
\begin{proof}
	Let $\set{u_j}_{j\in\N}$ be a $(PS)_c$ sequence of $\Phi$. Then $\Phi(u_j)=c+o(1)$ and $\Phi^\prime(u_j)v=o(1)\|v\|$, which gives
	\begin{eqnarray}\label{BN-PS1}
		\frac{1}{2}\int_{\R^2}|\nabla u_j|^2+\frac{1}{2}\int_{\R^2}\frac{h_{u_j}^2(|x|)}{|x|^2}u^2_j(x)dx-\lambda\int_{\R^2}\frac{F(u_j)}{|x|^\sigma}=c+o(1)
	\end{eqnarray}
	and, by choosing $v=u_j$ one also has
	\begin{eqnarray}\label{BN-PS2}
		\int_{\R^2}|\nabla u_j|^2+3\int_{\R^2}\frac{h_{u_j}^2(|x|)}{|x|^2}u_j^2(x)dx-\lambda\int_{\R^2}\frac{|u_j|^q e^{\alpha u_j^2}}{|x|^\sigma}=o(1)\|u_j\|.
	\end{eqnarray}
	We will first prove that $\set{u_j}_{j\in\N}$ is a bounded sequence. Suppose by contradiction that $\|u_j\|\to\infty$ along a subsequence, still denoted by $(u_j)$, and define
	\[
	t_j=\frac{1}{I_s(u_j)^{1/2}},\quad \w{u}_j=(u_j)_{t_j},\quad\w{t}_j=t_j^{-1}.
	\]
	Notice that $\w{u}_j\in\mathcal{M}_s$,
	\[
	u_j=\left(\w{u}_j\right)_{\w{t}_j}
	\]
	for all $j\in\N$, and that $\w{t}_j\to\infty$.
	Then \eqref{BN-PS2} gives
	\begin{eqnarray}\label{BN-PS3}
		\w{t}_j^2\left(\int_{\R^2}|\nabla \w{u}_j|^2dx+3\int_{\R^2}\frac{h^2_{\w{u}_j}(|x|)}{|x|^2}\w{u}_j^2(x)\,dx\right)=\lambda\int_{\R^2}\frac{|u_j|^qe^{\alpha u_j^2}}{|x|^\sigma}+o(\w{t}_j^2)\nonumber\\
		=\lambda\w{t}_j^2\int_{\R^2}\frac{|\w{u}_j|^q}{|x|^\sigma}+\lambda\w{t}_j^{4}\alpha\int_{\R^2}\frac{|\w{u}_j|^{q+2}}{|x|^\sigma}+\frac{\lambda\w{t}_j^6\alpha^2}{2}\int_{\R^2}\frac{|\w{u}_j|^{q+4}}{|x|^\sigma}\nonumber\\
		+\lambda\int_{\R^2}\frac{|u_j|^q\left(e^{\alpha u_j^2}-1-\alpha u_j^2-\frac{\alpha^2}{2}u_j^4\right)}{|x|^\sigma}+o(\w{t}_j^2).
	\end{eqnarray}
	After dividing both sides of \eqref{BN-PS3} by $\w{t}_j^2$, and noting that the left-hand side becomes bounded since $\w{u}_j\in\mathcal{M}_s$, one gets
	\begin{eqnarray}\label{BN-PS33}
		\int_{\R^2}\frac{|\w{u}_j|^{q+4}}{|x|^\sigma}=O(\w{t}_j^{-4}).
	\end{eqnarray}
	Since $q>\max\left\{4-3\sigma,3-3\sigma/2\right\}$, we can choose $q_0<q$ with $q_0>\max\left\{4-3\sigma,3-3\sigma/2\right\}$. Then there exists $\theta_1\in(0,1)$ such that $q=\theta_1q_0+(1-\theta_1)(q+4)$, and H\"older's inequality gives us
	\[
	\int_{\R^2}\frac{|\w{u}_j|^q}{|x|^\sigma}dx\le\left(\int_{\R^2}\frac{|\w{u}_j|^{q_0}}{|x|^\sigma}dx\right)^{\theta_1}\left(\int_{\R^2}\frac{|\w{u}_j|^{q+4}}{|x|^\sigma}dx\right)^{1-\theta_1}.
	\]
	Similarly, with $\theta_2\in(0,1)$ such that $q+2=\theta_2q_0+(1-\theta_2)(q+4)$, we also have
	\begin{eqnarray*}
		\int_{\R^2}\frac{|\w{u}_j|^{q+2}}{|x|^\sigma}dx\le\left(\int_{\R^2}\frac{|\w{u}_j|^{q_0}}{|x|^\sigma}dx\right)^{\theta_2}\left(\int_{\R^2}\frac{|\w{u}_j|^{q+4}}{|x|^\sigma}dx\right)^{1-\theta_2}=O(\w{t}_j^{-4(1-\theta_2)}), 
	\end{eqnarray*}
	so that
	\begin{eqnarray}\label{BN-PS3333}
		\w{t}_j^2\int_{\R^2}\frac{|\w{u}_j|^{q+2}}{|x|^\sigma}dx=O(\w{t}_j^{-2+4\theta_2}),
	\end{eqnarray}
	and here $\theta_2=2/(q+4-q_0)<1/2$ since $q_0<q$, which is the same as $-2+4\theta_2<0$.
	Since $\left\{\w{u}_j\right\}_{j\in\N}\subset \mathcal{M}_s$ is a bounded sequence, we have that $\int_{\R^2}|\w{u}_j|^{q_0}|x|^{-\sigma}dx$ is uniformly bounded by Proposition \ref{w-emb}. This together with the last inequality and \eqref{BN-PS33} gives
	\begin{eqnarray}\label{BN-PS333}
		\int_{\R^2}\frac{|\w{u}_j|^q}{|x|^\sigma}dx=o(1). \end{eqnarray}
	It is easy to see that
	\[
	F(t)\leq \frac{
		|t|^q
	}{q}+\frac{\alpha|t|^{q+2}}{q+2}+\frac{|t|^q}{q+4}\left(e^{\alpha t^2}-1-\alpha t^2\right).
	\]
	This together with \eqref{BN-PS1} gives
	\begin{eqnarray}\label{BN-PS4}
		\frac{1}{2}\int_{\R^2}|\nabla \w{u}_j|^2+\frac{1}{2}\int_{\R^2}\frac{h_{\w{u}_j}^2(|x|)}{|x|^2}\w{u}^2_j(x)dx\leq \frac{\lambda}{q}\int_{\R^2}\frac{|\w{u}_j|^q}{|x|^\sigma}+\frac{\lambda\alpha}{q+2} \w{t}_j^2\int_{\R^2}\frac{|\w{u}_j|^{q+2}}{|x|^\sigma}\nonumber\\
		+\frac{\lambda\w{t}_j^{-2}}{q+4}\int_{\R^2}\frac{|u_j|^q\left(e^{\alpha u_j^2}-1-\alpha u_j^2\right)}{|x|^\sigma}+\w{t}_j^{-2}\left(c+o(1)\right).
	\end{eqnarray}
	After dividing both sides of \eqref{BN-PS3} by $(q+4)\w{t}_j^2$, and subtracting it from \eqref{BN-PS4}, one gets
	\begin{eqnarray}
		\left(\frac{1}{2}-\frac{1}{q+4}\right)\int_{\R^2}|\nabla\w{u}_j|^2+\left(\frac{1}{2}-\frac{3}{q+4}\right)\int_{\R^2}\frac{h_{\w{u}_j}^2(|x|)}{|x|^2}\w{u}_j^2(x)dx\nonumber\\
		\leq\lambda\left(\frac{1}{q}-\frac{1}{q+4}\right)\int_{\R^2}\frac{|\w{u}_j|^q}{|x|^\sigma}\nonumber+\lambda\alpha\left(\frac{1}{q+2}-\frac{1}{q+4}\right)\w{t}_j^2\int_{\R^2}\frac{|\w{u}_j|^{q+2}}{|x|^\sigma}+o(1).
	\end{eqnarray}
	This combined with \eqref{BN-PS3333} and \eqref{BN-PS333} yields
	\begin{eqnarray*}
		\left(\frac{1}{2}-\frac{1}{q+4}\right)\int_{\R^2}|\nabla\w{u}_j|^2+\left(\frac{1}{2}-\frac{3}{q+4}\right)\int_{\R^2}\frac{h_{\w{u}_j}^2(|x|)}{|x|^2}\w{u}_j^2(x)dx\le o(1),
	\end{eqnarray*}
	which is a contradiction, since $\w{u}_j\in\mathcal{M}_s$ for all $j\in\N$. This shows that $\left\{u_j\right\}_{j\in\N}\subset\mathcal{E}(\R^2)$ is a bounded sequence. 
	
	Since $\mathcal{E}(\R^2)$ is uniformly convex hence reflexive,  we may assume that $u_j\rightharpoonup u$ weakly in $\mathcal{E}(\R^2)$, $u_j\to u$ strongly in $L_\eta^r(\R^2)$ for all $0\leq\eta<2$ with $r>\max\set{4-3\eta,3-3\eta/2}$ and, up to a subsequence, $u_j\to u$ almost everywhere in $\R^2$, for some $u\in\mathcal{E}(\R^2)$. We now claim that $u$ is a solution of \eqref{BN}. Indeed, let $v\in C_{c,\text{rad}}^\infty(\R^2)$ with $\text{supp}\,v\subset B_R$. Since $u_j\rightharpoonup u$, we have
	\[
	\int_{\R^2}\nabla u_j\cdot\nabla v\to\int_{\R^2}\nabla u\cdot\nabla v.
	\]
	Also, by Lemmas \ref{lem02} and \ref{lem03} together with \eqref{BN-PS2}, we have
	\[\mathcal{G}^\prime(u_j)v\to\mathcal{G}^\prime(u)v,
	\]
	and 
	\[
	\int_{\R^2}\frac{|u_j|^{q-2}u_jv}{|x|^\sigma}e^{\alpha u_j^2}\to\int_{\R^2}\frac{|u|^{q-2}uv}{|x|^\sigma}e^{\alpha u^2}dx.
	\]
	So it follows from the fact that $\Phi^\prime(u_j)v=o(1)$ that
	\[
	\int_{\R^2}\nabla u\cdot\nabla v\,dx+\mathcal{G}^\prime(u)v=\lambda\int_{\R^2}\frac{|u|^{q-2}uv}{|x|^\sigma}e^{\alpha u^2}\,dx
	\]
	for all $v\in C_{c,\text{rad}}^\infty(\R^2)$, hence for all $v\in\mathcal{E}(\R^2)$ by density (Theorem \ref{density-radial}) since both sides are continuous in $v$ (Lemma \ref{BN-C1}). So $\Phi^\prime(u)=0$, i.e., $u$ is a solution of \eqref{BN}. We will prove now that $u_j\to u$ strongly up to a subsequence.  First note that it suffices to prove that
	\begin{eqnarray}\label{BN-PS5}
		\int_{\R^2}\frac{|u_j|^q}{|x|^\sigma}e^{\alpha u_j^2}\,dx\to\int_{\R^2}\frac{|u|^q}{|x|^\sigma}e^{\alpha u^2}\,dx.
	\end{eqnarray}
	Indeed, suppose that \eqref{BN-PS5} holds. Since $\Phi^\prime(u_j)u_j=o(1)$ and $\Phi^\prime(u)u=0$, we have that
	\begin{eqnarray}\label{BN-PS6}
		\|\nabla u_j\|^2_{L^2}+3\|u_j\|_C^{6}\to\|\nabla u\|^2_{L^2}+3\|u\|_C^6,
	\end{eqnarray}
	and since $\|\nabla \cdot\|_{L^2}$ and $\|\cdot\|_C$ are continuous norms on $\mathcal{E}(\R^2)$, they are weakly lower semicontinuous, so $\|\nabla u\|_{L^2}\le \liminf_{j\to\infty}\|\nabla u_j\|_{L^2}$ and $\|u\|_{C}\le \liminf_{j\to\infty}\|u_j\|_C$. This combined with \eqref{BN-PS6} gives
	\[
	\lim_{j\to\infty}\|\nabla u_j\|_{L^2}=\|\nabla u\|_{L^2},\quad\lim_{j\to\infty}\|u_j\|_C=\|u\|_C
	\]
	(if $a_j,b_j\ge0$, $a_j+3b_j\to a+3b$, $\liminf a_j\ge a$ and $\liminf b_j\ge b$, then $a_j\to a$ and $b_j\to b$),
	so that $\|u_j\|^2=\|\nabla u_j\|_{L^2}^2+\|u_j\|_C^2\to\|u\|^2$. Since $u_j\weak u$ and $\mathcal{E}(\R^2)$ is uniformly convex (Proposition \ref{uni-convex}), the Radon--Riesz property gives $u_j\to u$ in $\mathcal{E}(\R^2)$.
	
	Let us now proceed to prove \eqref{BN-PS5}. We will separate the proof into four steps.
	
	{\sl Step 1.} $\int_{\R^2} F(u_j)/|x|^\sigma dx\to\int_{\R^2}F(u)/|x|^\sigma dx.$
	
	By \eqref{BN-PS2} we have
	\[
	C:=\sup_{j\in\N}\int_{\R^2}\frac{|u_j|^q}{|x|^\sigma}e^{\alpha u_j^2}dx<\infty.
	\]
	Since $\int_0^T|s|^{q-2}se^{\alpha s^2}ds\le C_1 T^{q-2}e^{\alpha T^2}$ for some constant $C_1>0,$ we have that
	\[
	F(t)\le C_2\frac{|t|^q}{t^2}e^{\alpha t^2}
	\]
	for all $t\neq0$. Let us fix $R>0$ and $K>0$. Then we have
	\[
	\int_{B_R\cap\left\{|u_j|>K\right\}}\frac{F(u_j)}{|x|^\sigma}\,dx\le\frac{CC_2}{K^2},
	\]
	for all $j\in\N$, and on $\left\{|u_j|\le K\right\}$ we have
	
	\[
	\frac{F(u_j)}{|x|^\sigma}\le \frac{C_K}{|x|^\sigma}\in L^1(B_R)
	\]
	since $\sigma<2$. Then, as in the proof of Lemma \ref{lem03}, we have that
	\[
	\int_{B_R}\frac{F(u_j)}{|x|^\sigma}\,dx\to \int_{B_R}\frac{F(u)}{|x|^\sigma}\,dx
	\]
	by Vitali's convergence theorem. For the tail $\R^2\setminus B_R$ we have
	\[
	|u_j(x)|^3|x|\le\frac{3}{2\pi}\|u_j\|_{L^4(\R^2)}^2\|\nabla u_j\|_{L^2(\R^2)}\le C
	\]
	uniformly on $j\in\N$ by Remark \ref{lem2E} (see \eqref{lem2E-1}) and Proposition \ref{prop-emb1}, since $(u_j)$ is bounded, so $\sup_{|x|>R}|u_j|\to0$ uniformly on $j$ as $R\to\infty$. Now let $\varepsilon>0$, let $q_0<q$ be such that $q_0>\max\{4-3\sigma,3-3\sigma/2\}$, and note that
	\[
	\int_{|x|>R}\frac{|u_j|^q}{|x|^\sigma}\,dx\le\left(\sup_{|x|>R}|u_j|\right)^{q-q_0}\int_{\R^2}\frac{|u_j|^{q_0}}{|x|^\sigma}\,dx\le \varepsilon
	\]
	if $R>0$ is large enough. The same computation holds if we replace $u_j$ by $u$. Then this clearly implies that
	\[
	\int_{|x|>R}\frac{F(u_j)}{|x|^\sigma}\,dx,\int_{|x|>R}\frac{F(u)}{|x|^\sigma}\,dx<C\varepsilon
	\]
	for $R$ large, since $F(t)\le C|t|^q$ for $|t|\le1$. This concludes the proof of {\sl Step 1}.
	
	{\sl Step 2.} $\Phi(u)\ge0$ for every weak solution $u$.
	
	Let $u\in\mathcal{E}(\R^2)$ be a solution of \eqref{BN}. By the Poho\v{z}aev type identity of Corollary \ref{BNpoh}, we have
	\begin{eqnarray}\label{BN-PS7}
		2\int_{\R^2}\frac{h_u^2(|x|)}{|x|^2}u^2\,dx=(2-\sigma)\lambda\int_{\R^2}\frac{F(u)}{|x|^\sigma}\,dx.
	\end{eqnarray}
	Also, the equality $\Phi^\prime(u)u=0$ translates into
	\[
	\int_{\R^2}|\nabla u|^2\,dx+3\int_{\R^2}\frac{h_u^2(|x|)}{|x|^2}u^2\,dx=\lambda\int_{\R^2}\frac{|u|^q}{|x|^\sigma}e^{\alpha u^2}\,dx.
	\]
	The last two identities together with the standard inequality
	\[
	F(t)\le\frac{|t|^q}{q}e^{\alpha t^2} \] yield
	\begin{eqnarray}\label{BN-PS8}
		\int_{\R^2}|\nabla u|^2\,dx&=&\lambda\int_{\R^2}\frac{|u|^q}{|x|^\sigma}e^{\alpha u^2}\,dx-3\int_{\R^2}\frac{h_u^2(|x|)}{|x|^2}u^2\,dx\nonumber\\
		&\ge&\frac{2q}{2-\sigma}\int_{\R^2}\frac{h_u^2(|x|)}{|x|^2}u^2\,dx-3\int_{\R^2}\frac{h_u^2(|x|)}{|x|^2}u^2\,dx\nonumber\\
		&=&\frac{2+\sigma}{2-\sigma}\int_{\R^2}\frac{h_u^2(|x|)}{|x|^2}u^2\,dx,
	\end{eqnarray}
	since $q=4-\sigma$. Also, \eqref{BN-PS7} gives us
	\begin{eqnarray}\label{BN-PS9}
		\Phi(u)=\frac{1}{2}\int_{\R^2}|\nabla u|^2\,dx-\frac{2+\sigma}{2(2-\sigma)}\int_{\R^2}\frac{h_u^2(|x|)}{|x|^2}u^2\,dx.
	\end{eqnarray}
	Combining \eqref{BN-PS8} with \eqref{BN-PS9}, we get
	\[
	\Phi(u)\ge0.
	\]
	
	{\sl Step 3.} $\limsup_{j\to\infty}\|\nabla(u_j-u)\|_{L^2}^2\le2c$.
	
	From the fact that $\Phi(u_j)=c+o(1)$ and from {\sl Step 1}, we have
	\begin{eqnarray*}
		\lim_{j\to\infty}\left(\frac{1}{2}\int_{\R^2}|\nabla u_j|^2\,dx+\frac{1}{2}\int_{\R^2}\frac{h^2_{u_j}(|x|)}{|x|^2}u_j^2\,dx\right)=c+\lambda\int_{\R^2}\frac{F(u)}{|x|^\sigma}\,dx\nonumber\\
		=c-\Phi(u)+\frac{1}{2}\int_{\R^2}|\nabla u|^2\,dx+\frac{1}{2}\int_{\R^2}\frac{h^2_u(|x|)}{|x|^2}u^2\,dx.
	\end{eqnarray*}
	Since $u_j\weak u$, we have $\|\nabla u_j\|_{L^2}^2=\|\nabla(u_j-u)\|_{L^2}^2+\|\nabla u\|_{L^2}^2+o(1)$. This together with the weak lower semicontinuity of the map $u\mapsto \int_{\R^2}\frac{h^2_u(|x|)}{|x|^2}u^2\,dx=\|u\|_C^6$, and with the fact that $\Phi(u)\ge0$ from {\sl Step 2} gives
	\begin{eqnarray}\label{BN-PS10}
		\limsup_{j\to\infty}\|\nabla (u_j-u)\|_{L^2}^2\le 2c.
	\end{eqnarray}
	
	{\sl Step 4.} Proof of \eqref{BN-PS5}.
	
	Let $v_j=u_j-u$. For any $\varepsilon>0$ we have $u_j^2\le(1+\varepsilon)v_j^2+(1+\varepsilon^{-1})u^2$, so, for any $r>0$ we have
	\[
	e^{r\alpha u_j^2}\le e^{r\alpha(1+\varepsilon)v_j^2}e^{r\alpha(1+\varepsilon^{-1})u^2}.
	\]
	Let $R>0$ be fixed and note that the second term on the right-hand side of the above inequality is in $L^s(B_R)$ for any $s\ge1$ by Corollary \ref{crTM}. Let $a,b,d,e>1$ such that $1/a+1/b+1/d+1/e=1$, then by H\"older's inequality we have
	\begin{eqnarray*}
		\int_{B_R}\frac{|u_j|^{rq}}{|x|^{r\sigma}}e^{r\alpha u_j^2}\,dx\le\left(\int_{B_R}|u_j|^{arq}\right)^{1/a}\left(\int_{B_R}|x|^{-br\sigma}\right)^{1/b}\left(\int_{B_R}e^{dr\alpha(1+\varepsilon)v_j^2}\right)^{1/d}\\
		\times \left(\int_{B_R}e^{er\alpha(1+\varepsilon^{-1})u^2}\right)^{1/e}.
	\end{eqnarray*}
	The first term on the right-hand side is always uniformly bounded for any $r>1$ by Corollary \ref{Lp embed}. The second term is bounded as long as $br\sigma<2$. The last term is bounded for the fixed $u$ due to Corollary \ref{crTM}. We just need to verify uniform boundedness of the third term. Note that $a$ and $e$ can be taken as large as we wish, so that $1/b+1/d$ can be taken as close to $1$ as we wish. Since the second term requires $br\sigma<2$, i.e., $1/b>r\sigma/2$, we must have $d>2/(2-r\sigma)$, and $d$ can be taken arbitrarily close to $2/(2-r\sigma)$. Since $c<\frac{\pi}{\alpha}(2-\sigma)$, we can therefore choose $\varepsilon>0$ small, $r>1$ close to $1$, $a,e$ large and then $b,d$, and finally $\delta>0$ small, so that
	\[
	\beta:=dr\alpha(1+\varepsilon)(2c+\delta)<4\pi.
	\]
	By \eqref{BN-PS10}, $\|\nabla v_j\|_{L^2}^2\le2c+\delta$ for all large $j$. Set $w_j:=v_j/\sqrt{2c+\delta}$. Then $\|\nabla w_j\|_{L^2}\le1$ and, since $(v_j)$ is bounded in $\mathcal{E}(\R^2)$, $\|w_j\|_C<\Lambda$ for some $\Lambda>0$ independent of $j$. Hence, by Proposition \ref{TM} and Lemma \ref{l1-emb0},
	\[
	\int_{B_R}e^{dr\alpha(1+\varepsilon)v_j^2}\,dx=\int_{B_R}e^{\beta w_j^2}\,dx\le\int_{\R^2}\left(e^{\beta w_j^2}-1-\beta w_j^2\right)dx+|B_R|+\beta\|w_j\|_{L^2(B_R)}^2\le C
	\]
	for all large $j$, with $C$ independent of $j$.
	This proves that we can choose $r>1$ such that
	\[
	\int_{B_R}\frac{|u_j|^{rq}}{|x|^{r\sigma}}e^{r\alpha u_j^2}\,dx
	\]
	is uniformly bounded on $j\in\N$. Consequently, by H\"older's inequality one has, for every measurable set $E\subset B_R$,
	\[
	\int_{E}\frac{|u_j|^{q}}{|x|^{\sigma}}e^{\alpha u_j^2}\,dx\le\left(\int_{E}\frac{|u_j|^{rq}}{|x|^{r\sigma}}e^{r\alpha u_j^2}\,dx\right)^{1/r}\left|E\right|^{1-1/r}\le C|E|^{1-1/r}
	\]
	for some constant $C>0$ that does not depend on $j\in\N$, therefore the functions $\frac{|u_j|^{q}}{|x|^{\sigma}}e^{\alpha u_j^2}$ are uniformly integrable on $B_R$, and Vitali's convergence theorem implies that
	\[
	\int_{B_R}\frac{|u_j|^{q}}{|x|^\sigma}e^{\alpha u_j^2}\,dx\to\int_{B_R}\frac{|u|^q}{|x|^\sigma}e^{\alpha u^2}\,dx
	\]
	as $j\to\infty.$ As in the proof of {\sl Step 1}, we have that the tail
	\[
	\int_{|x|>R}\frac{|u_j|^q}{|x|^\sigma}e^{\alpha u_j^2}\,dx,\int_{|x|>R}\frac{|u|^q}{|x|^\sigma}e^{\alpha u^2}\,dx\to0
	\]
	as $R\to\infty$, and this implies that
	\[
	\int_{\R^2}\frac{|u_j|^{q}}{|x|^\sigma}e^{\alpha u_j^2}\,dx\to\int_{\R^2}\frac{|u|^q}{|x|^\sigma}e^{\alpha u^2}\,dx,
	\]
	and the proof is complete.
\end{proof}

\subsection{Proof of Theorem \ref{th1}}

\begin{proof}[Proof of Theorem \ref{th1}]
	Recall that $(\lambda_k)$ is the sequence of eigenvalues given by Theorem \ref{Theorem 301} for the pair $(A_s,B_s)$ of Section \ref{sec:css-eigenvalue}, for which the hypotheses $(H_1)$--$(H_{10})$ and $(H_{12})$ hold by Lemma \ref{lem-scaling} and Proposition \ref{prop-hyp}. By Lemma \ref{BN-C1}, $\Phi$ is an even $C^1$-functional on $\mathcal{E}(\R^2)$, and by Lemma \ref{BN-PS}, it satisfies the $(PS)_c$ condition for all $c\in(0,c^*)$, where $c^*=\pi\,(2-\sigma)/\alpha$. We will apply Theorem \ref{m1}. Let $\varepsilon\in(0,\lambda_{k+m}-\lambda_{k+m-1})$. Then
	\[
	i(\mathcal{M}_s\backslash\w{\Psi}_{\lambda_{k+m-1}+\varepsilon})=k+m-1
	\]
	by Theorem \ref{Theorem 301} \ref{301-3}. Since $\mathcal{M}_s\backslash\w{\Psi}_{\lambda_{k+m-1}+\varepsilon}$ is an open subset of $\mathcal{M}_s$, it follows that there exists a compact symmetric set $A_0\subset\mathcal{M}_s\backslash\w{\Psi}_{\lambda_{k+m-1}+\varepsilon}$ with $i(A_0)=k+m-1$ (see the proof of Proposition 3.1 in \cite{MR2371112}). We will apply Theorem \ref{m1} with this $A_0$ and with $B_0=\w{\Psi}_{\lambda_k}$, which is closed and symmetric since $\w{\Psi}$ is continuous and even. If $\lambda_1=\cdots=\lambda_k$, then $B_0=\mathcal{M}_s$ by Theorem \ref{Theorem 301} \ref{301-1}, so
	\[
	i(\mathcal{M}_s\backslash B_0)=i(\emptyset)=0\le k-1
	\]
	by Proposition \ref{Proposition 300}. If $\lambda_{l-1}<\lambda_l=\cdots=\lambda_k$ for some $2\le l\le k$, then
	\[
	i(\mathcal{M}_s\backslash B_0)=i(\mathcal{M}_s\backslash\w{\Psi}_{\lambda_l})=l-1\le k-1
	\]
	by Theorem \ref{Theorem 301} \ref{301-3}. This implies inequalities \eqref{m2}.
	
	Now, let $R>\rho>0$ and 
	\begin{eqnarray*}
		X&=&\left\{u_t:u\in A_0,\,0\le t\le R\right\},\\
		A&=&\left\{u_R:u\in A_0\right\},\\
		B&=&\left\{u_\rho:u\in B_0\right\},
	\end{eqnarray*}
	as in Theorem \ref{m1}. Note that since
	\[
	\int_0^{|t|}|s|^{q-2}se^{\alpha s^2}ds\ge \frac{|t|^q}{q}+\alpha\frac{|t|^{q+2}}{q+2}
	\]
	for all $t\in\R$, we have, for all $u\in\mathcal{E}(\R^2)$ and $t\ge0$,
	\begin{eqnarray}\label{th1-1}
		\Phi(u_t)\le t^2\left(\frac{1}{2}\int_{\R^2}|\nabla u|^2\,dx+\frac{1}{2}\int_{\R^2}\frac{h_u^2(|x|)}{|x|^2}u^2(x)\,dx-\frac{\lambda}{q}\int_{\R^2}\frac{|u|^q}{|x|^\sigma}\,dx\right)\nonumber\\-\frac{\lambda\alpha t^4}{q+2}\int_{\R^2}\frac{|u|^{q+2}}{|x|^\sigma}\,dx
	\end{eqnarray}
	since $q+\sigma=4$. Notice that, since $\w{\Psi}(u)=q\left(\int_{\R^2}|u|^q|x|^{-\sigma}dx\right)^{-1}<\lambda_{k+m-1}+\varepsilon$ on $A_0$,
	\[
	\int_{\R^2}\frac{|u|^q}{|x|^\sigma}\,dx>\frac{q}{\lambda_{k+m-1}+\varepsilon}>\frac{q}{\lambda_{k+m}},
	\]
	for all $u\in A_0$. Now fix $q_1$ with $\max\set{4-3\sigma,\,3-\frac32\,\sigma}<q_1<q$ and let $\theta\in(0,1)$ be such that $q=\theta q_1+(1-\theta)(q+2)$. Then
	\begin{eqnarray*}
		\int_{\R^2}\frac{|u|^q}{|x|^\sigma}\,dx&=&\int_{\R^2}\frac{|u|^{q_1\theta}}{|x|^{\sigma \theta}}\frac{|u|^{(q+2)(1-\theta)}}{|x|^{\sigma(1-\theta)}}\,dx\\
		&\le&\left(\int_{\R^2}\frac{|u|^{q_1}}{|x|^\sigma}\,dx\right)^{\theta}\left(\int_{\R^2}\frac{|u|^{q+2}}{|x|^\sigma}\right)^{1-\theta}
	\end{eqnarray*}	
	for all $u\in\mathcal{E}(\R^2)$ by H\"older's inequality. Since $\M_s$ is bounded, the first integral on the right-hand side is bounded on $\M_s$ by Proposition \ref{w-emb}. This implies that for every $u\in A_0$ we have
	\[
	\frac{q}{\lambda_{k+m}}\le C\left(\int_{\R^2}\frac{|u|^{q+2}}{|x|^\sigma}\,dx\right)^{1-\theta}
	\]
	for some constant $C>0$, independent of $u\in A_0$, which implies that
	\[
	\int_{\R^2}\frac{|u|^{q+2}}{|x|^\sigma}\,dx>C_1
	\]
	for all $u\in A_0$, for some constant $C_1>0$ depending neither on $u$ nor on $\varepsilon$. Consequently, since $\w{\Psi}(u)<\lambda_{k+m-1}+\varepsilon=\lambda_k+\varepsilon$ on $A_0$, \eqref{th1-1} gives
	\begin{eqnarray}\label{th1-11}
		\Phi(u_t)&\le& t^2\left(1-\frac{\lambda}{\w{\Psi}(u)}\right)-C_2t^4\nonumber\\
		&\le&t^2\left(1-\frac{\lambda}{\lambda_{k}+\varepsilon}\right)-C_2t^4\le t^2-C_2t^4
	\end{eqnarray}
	for all $u\in A_0$ and $t\ge0$, where $C_2=\lambda\alpha C_1/(q+2)\ge\lambda_k\alpha C_1/(2(q+2))>0$ for $\lambda\in(\lambda_k/2,\lambda_k)$, which yields
	\[
	\sup_{u\in A}\Phi(u)\le R^2-C_2R^4\le0
	\]
	if $R>0$ is taken large enough. Also, since $e^{t}\le1+te^t$ for all $t\ge0$, we have $e^t\le1+t+t^2+t(e^t-1-t)$ for all $t\ge0$, 
	consequently
	\begin{eqnarray}\label{th1-2}
		\int_{\R^2}\frac{F(u_t)}{|x|^\sigma}\,dx\le\frac{1}{q}\int_{\R^2}\frac{|u_t|^q}{|x|^\sigma}\,dx+\frac{\alpha}{q+2}\int_{\R^2}\frac{|u_t|^{q+2}}{|x|^\sigma}\,dx+\frac{\alpha^2}{q+4}\int_{\R^2}\frac{|u_t|^{q+4}}{|x|^\sigma}\,dx\nonumber\\
		+\alpha\int_{\R^2}\frac{|u_t|^{q+2}}{|x|^\sigma}\left(e^{\alpha u_t^2}-1-\alpha u_t^2\right)\,dx. \end{eqnarray}
	H\"older's inequality also gives us 
	\begin{eqnarray*}
		\int_{\R^2}\frac{|u_t|^{q+2}}{|x|^\sigma}\left(e^{\alpha u_t^2}-1-\alpha u_t^2\right)\,dx=t^4\int_{\R^2}\frac{|u|^{q+2}}{|x|^\sigma}\left(e^{\alpha t^2u^2}-1-\alpha t^2u^2\right)\,dx\nonumber\\
		\le t^4\left(\int_{\R^2}\frac{|u|^{2(q+2)}}{|x|^{2\sigma}}\,dx\right)^{1/2}\left(\int_{\R^2}\left(e^{\alpha t^2u^2}-1-\alpha t^2u^2\right)^{2}\,dx\right)^{1/2}.
	\end{eqnarray*}
	Since $\left(e^t-1-t\right)^{2}\le e^{2 t}-1-2 t$ for all $t\ge0$, we have that
	\[
	\int_{\R^2}\left(e^{\alpha t^2u^2}-1-\alpha t^2u^2\right)^{2}\,dx\le\int_{\R^2}\left(e^{2\alpha t^2u^2}-1-2\alpha t^2u^2\right)\,dx
	\]
	Since $\|\nabla u\|_{L^2}^2\le 2$ and $\|u\|_C^6\le2$ for all $u\in\mathcal{M}_s$, we have that
	\[
	\int_{\R^2}\left(e^{2\alpha t^2u^2}-1-2\alpha t^2u^2\right)\,dx
	\]
	is uniformly bounded from above in $\mathcal{M}_s$ as long as $4\alpha t^2<4\pi$, by Proposition \ref{TM} applied to $u/\sqrt{2}$ (note that $\|\nabla(u/\sqrt2)\|_{L^2}\le1$ and $\|u/\sqrt2\|_C\le1$ for $u\in\mathcal{M}_s$). Note that
	\[
	\int_{\R^2}\frac{|u|^{2(q+2)}}{|x|^{2\sigma} }\,dx
	\]
	is uniformly bounded in $\mathcal{M}_s$, as well as all the other powers that appear in \eqref{th1-2}, by Proposition \ref{w-emb}. All of this together with \eqref{th1-2} gives
	\begin{eqnarray}\label{th1-3}
		\Phi(u_t)\ge t^2\left(\frac{1}{2}\int_{\R^2}|\nabla u|^2\,dx+\frac{1}{2}\int_{\R^2}\frac{h_u^2(|x|)}{|x|^2}u^2\,dx-\frac{\lambda}{q}\int_{\R^2}\frac{|u|^q}{|x|^\sigma}\,dx+o(1)\right)
	\end{eqnarray}
	as $t\to0$, for all $u\in\mathcal{M}_s$. Then we have
	\begin{eqnarray*}
		\Phi(u_t)\ge t^2\left(1-\frac{\lambda}{\w{\Psi}(u)}+o(1)\right)\ge t^2\left(1-\frac{\lambda}{\lambda_k}+o(1)\right)
	\end{eqnarray*}
	as $t\to0$ uniformly on $u\in B_0$ by \eqref{th1-3}. This shows that we can take $\rho>0$ small enough such that
	\[
	\inf_{u\in B}\Phi(u)>0,
	\]
	which gives the first inequality in \eqref{m1-2}. Also, \eqref{th1-11} gives us
	\begin{eqnarray*}
		\sup_{u\in X}\Phi(u)\le\sup_{t\ge0}\left\{t^2\left(1-\frac{\lambda}{\lambda_k+\varepsilon}\right)-C_2t^4\right\}=\frac{1}{4C_2}\left(1-\frac{\lambda}{\lambda_k+\varepsilon}\right)^2.
	\end{eqnarray*}
	Set $C_2^0:=\lambda_k\alpha C_1/(2(q+2))$, which depends neither on $\lambda\in(\lambda_k/2,\lambda_k)$ nor on $\varepsilon$. For such $\lambda$ we have $0<1-\frac{\lambda}{\lambda_k+\varepsilon}=\frac{\lambda_k+\varepsilon-\lambda}{\lambda_k+\varepsilon}<\frac{\varepsilon+(\lambda_k-\lambda)}{\lambda_k}$, hence
	\[
	\sup_{u\in X}\Phi(u)<\frac{\left(\varepsilon+\lambda_k-\lambda\right)^2}{4C_2^0\lambda_k^2}.
	\]
	We now fix the parameters in the following order. First we take $\varepsilon>0$ and $\delta_k\in(0,\lambda_k/2]$ so small that $\lambda_k+\varepsilon<\lambda_{k+m}$ and $(\varepsilon+\delta_k)^2\le4C_2^0\lambda_k^2c^*$. This determines $A_0$ and $B_0$ independently of $\lambda$. Then, for every $\lambda\in(\lambda_k-\delta_k,\lambda_k)$, we choose $\rho$ small and $R$ large as above, and obtain $\sup_X\Phi<c^*$, which is the second inequality in \eqref{m1-2}. So Theorem \ref{m1} gives $m$ distinct pairs of critical points of $\Phi$ at levels in $(0,c^*)$, which are solutions of \eqref{BN} by Lemma \ref{BN-C1}.
	
\end{proof}
\section{The pure power equation}\label{sec:pure-power}

In this section we prove Theorems \ref{thm-pure-subcritical} and \ref{opt8}. We consider the equation
\begin{equation}\label{pure eq}
	-\Delta u+\left(\frac{h_u^2(|x|)}{|x|^2}+\int_{|x|}^{\infty}\frac{h_u(s)}{s}\,u^2(s)\,ds\right)u=|u|^{p-2}u\quad\text{in }\R^2,
\end{equation}
where $p\ge4$. The associated energy functional is
\begin{equation}\label{pure-energy}
	\mathcal{J}(u)=\frac{1}{2}\int_{\R^2}|\nabla u|^2\,dx+\frac{1}{2}\int_{\R^2}\frac{h^2_u(|x|)}{|x|^2}\,u^2\,dx-\frac{1}{p}\int_{\R^2}|u|^p\,dx,\quad u\in\mathcal{E}(\R^2).
\end{equation}
Since $\mathcal{E}(\R^2)\emb L^p(\R^2)$ by Corollary \ref{Lp embed}, $\mathcal{J}$ is of class $C^1$ on $\mathcal{E}(\R^2)$ by Lemma \ref{lem-As}, and its critical points are the solutions of \eqref{pure eq}.

\subsection{The case $p>4$}

Let $p>4$. In this case the embedding $\mathcal{E}(\R^2)\emb L^p(\R^2)$ is compact by Proposition \ref{compact-emb1}. Since the nonlinearity does not have the same scaling as the left-hand side of \eqref{pure eq}, we consider the related constrained problem
\begin{eqnarray}
	\begin{cases}\label{rel-pure}
		-\Delta u+\left(\frac{h_u^2(|x|)}{|x|^2}+\int_{|x|}^\infty\frac{h_u(s)}{s}u^2(s)\,ds\right)u=\mu|u|^{p-2}u,\quad\text{in }\,\R^2,\\
		u\in\mathcal{M}_s
	\end{cases}
\end{eqnarray}
where $\mu\in\R$ and $p>4$. The relation between \eqref{pure eq} and \eqref{rel-pure} is given by the following lemma.

\begin{lemma}\label{purelemma1}
	If $u\in\mathcal{E}(\R^2)$ is a nontrivial solution of \eqref{pure eq}, then $\widetilde{u}:=u_{t_u}$ is a nontrivial solution of $\eqref{rel-pure}$ with $\mu=t_u^{-(p-4)}$, where $t_u=I_s(u)^{-1/2}$.  Conversely, if $u\in\mathcal{M}_s$ is a solution of \eqref{rel-pure} with $\mu\in\R$, then $\mu>0$, and $\overline{u}:=u_{\mu^{1/(p-4)}}$ is a nontrivial solution of equation \eqref{pure eq}, and 
	\begin{eqnarray}\label{l8-0}
		\mathcal{J}(\overline{u})=\left(1-\frac{\mu}{p}\int_{\R^2}|u|^p\,dx\right)\mu^{2/(p-4)}.
	\end{eqnarray}
	Moreover, solutions $\overline{u}$ that correspond to different basepoints $u\in\mathcal{M}_s$ are distinct.
\end{lemma}
\begin{proof}
	Let us denote by $A_s, B_s:\mathcal{E}(\R^2)\to\left(\mathcal{E}(\R^2)\right)^*$ the operators given by
	\begin{eqnarray*}
		A_s(u)v=\int_{\R^2}\nabla u\cdot\nabla v\,dx+\int_{\R^2}\left(\frac{h_u^2(|x|)}{|x|^2}+\int_{|x|}^\infty\frac{h_u(s)}{s}u^2(s)\,ds\right)uv\,dx
	\end{eqnarray*}
	and 
	\begin{eqnarray*}
		B_s(u)v=\int_{\R^2}|u|^{p-2}uv\,dx
	\end{eqnarray*}
	for all $v\in\mathcal{E}(\R^2)$. Here $A_s$ is the scaled operator of Section \ref{sec:css-eigenvalue}, whereas $B_s(u_t)\,v_t=t^{p-2}\,B_s(u)\,v$. So for $p>4$ the operator $B_s$ is not scaled with the exponent $s=2$, and the eigenvalue theory of Section \ref{sec:abstract} does not apply directly. Then equations \eqref{pure eq} and \eqref{rel-pure} translate into
	\[
	A_s(u)=B_s(u),\quad\text{in }\, \left(\mathcal{E}(\R^2)\right)^*
	\]
	and
	\[
	A_s(u)=\mu B_s(u),\quad\text{in }\, \left(\mathcal{E}(\R^2)\right)^*,\quad u\in\mathcal{M}_s,\quad\mu\in\R,
	\]
	respectively.
	
	Let $u\in\mathcal{E}(\R^2)$ be a nontrivial solution of $\eqref{pure eq}$. Then
	\begin{eqnarray}\label{l8-1}
		A_s(u)v=B_s(u)v,\quad\forall v\in\mathcal{E}(\R^2).
	\end{eqnarray}
	Then one has
	\begin{eqnarray*}
		A_s(\widetilde{u})v=A_s(u_{t_u})(v_{t_{u}^{-1}})_{t_u}=t_u^{2}A_s(u)v_{t_u^{-1}}=t_u^2 B_s(u)v_{t_u^{-1}}=t^{-(p-4)}_u B_s(\widetilde{u})v
	\end{eqnarray*}
	for all $v\in\mathcal{E}(\R^2)$ by \eqref{l8-1}. Note also that $\widetilde{u}\in\mathcal{M}_s$ since $I_s(u_{t_u})=t_u^2I_s(u)=1$. Conversely, let $u\in\mathcal{M}_s$ be a solution of \eqref{rel-pure} associated with $\mu\in\R$. Testing \eqref{rel-pure} against $u$ itself shows that $\mu>0$, since $A_s(u)u=\|\nabla u\|_{L^2}^2+3\|u\|_C^6>0$ and $B_s(u)u=\int_{\R^2}|u|^p\,dx>0$. Consequently, $\overline{u}$ is well-defined and $\overline{u}\ne0$. Moreover,
	\begin{eqnarray*}
		A_s(\overline{u})v&=&A_s(u_{\mu^{1/(p-4)}})(v_{\mu^{-1/(p-4)}})_{\mu^{1/(p-4)}}=\mu^{2/(p-4)}A_s(u)v_{\mu^{-1/(p-4)}}\\
		&=&\mu^{2/(p-4)}\mu B_s(u)v_{\mu^{-1/(p-4)}}=\mu^{-1} \mu B_s(\overline{u})v=B_s(\overline{u})v
	\end{eqnarray*}
	for all $v\in\mathcal{E}(\R^2)$. Equation \eqref{l8-0} now follows by a direct computation using $I_s(\overline{u})=\mu^{2/(p-4)}\,I_s(u)$ and $\int_{\R^2}|\overline{u}|^p\,dx=\mu^{(p-2)/(p-4)}\int_{\R^2}|u|^p\,dx$. Finally, if we have two distinct basepoints $u$ and $v$, then $\overline{u}\neq\overline{v}$ since $\left\{u_t:t>0\right\}\cap\left\{v_t:t>0\right\}=\emptyset$, and this concludes the proof.
\end{proof}

\begin{lemma}\label{purereg}
	If $u\in\mathcal{E}(\R^2)$ solves $A_s(u)=\mu B_s(u)$ weakly, for some $\mu\in\R$ and $p\ge4$, then $u\in W^{2,2}_{\text{loc}}(\R^2)$.
\end{lemma}
\begin{proof}
	As in the proof of Lemma \ref{poh3}, $u$ solves $-\Delta u=V^+u-V^-u$ in $\mathcal{D}^\prime(\R^2)$, where $V^+(x):=\mu|u(x)|^{p-2}$ and $V^-$ is as in Lemma \ref{poh2}. Since $u\in L^s_{\text{loc}}(\R^2)$ for every $s<\infty$ (Lemma \ref{l1-emb-1} together with the Sobolev embedding $H^1(B_R)\hookrightarrow L^s(B_R)$), $V^+u=\mu|u|^{p-2}u\in L^\theta_{\text{loc}}(\R^2)$ for every $\theta<\infty$. Since $V^-\in L^\infty_{\text{loc}}(\R^2)$ by Lemma \ref{poh2}, we also have $V^-u\in L^\theta_{\text{loc}}(\R^2)$ for every $\theta<\infty$. Hence $-\Delta u=V^+u-V^-u\in L^2_{\text{loc}}(\R^2)$, and, arguing with the Newtonian potential as in the proof of Lemma \ref{poh3}, the classical Calder\'on--Zygmund inequality, \cite[Theorem 9.9]{MR1814364}, gives $u\in W^{2,2}_{\text{loc}}(\R^2)$.
\end{proof}

\begin{corollary}\label{poh-identity-purepower}
	If $u\in\mathcal{E}(\R^2)$ solves $A_s(u)=\mu B_s(u)$ weakly, for some $\mu\in\R$ and $p\ge4$, then
	\[
	\int_{\R^2}\frac{h_u^2(|x|)}{|x|^2}u^2(x)\,dx=\frac{\mu}{p}\int_{\R^2}|u|^p\,dx.
	\]
\end{corollary}
\begin{proof}
	Apply Theorem \ref{poh-identity} with $\sigma=0$ and $f(t)=\mu|t|^{p-2}t$, so that $F(t)=\mu|t|^p/p$. We have $u\in W^{2,2}_{\text{loc}}(\R^2)$ by Lemma \ref{purereg}, and $F(u)=\mu|u|^p/p\in L^1(\R^2)$ by Corollary \ref{Lp embed} since $p\ge4$. Theorem \ref{poh-identity} then gives
	\[
	2\int_{\R^2}\frac{h_u^2(|x|)}{|x|^2}u^2(x)\,dx=2\int_{\R^2}F(u)\,dx=\frac{2\mu}{p}\int_{\R^2}|u|^p\,dx,
	\]
	and dividing by $2$ gives the claim.
\end{proof}

Now let $I_s$ be the potential of $A_s$, i.e., $I_s^\prime(u)=A_s(u)$, and denote $f\in C(\mathcal{E}(\R^2),\left(\mathcal{E}(\R^2)\right)^*)$ by
\[
f(u)v=\int_{\R^2}|u|^{p-2}uv\,dx,
\]
for all $u,v\in\mathcal{E}(\R^2)$. Then $F\in C^1(\mathcal{E}(\R^2),\R)$ given by
\[
F(u)=\frac{1}{p}\int_{\R^2}|u|^p\,dx
\]
is such that $F^\prime(u)=f(u)$ for all $u\in\mathcal{E}(\R^2)$. Note also that $F(u)>0$ for all $u\ne0$. Let us write
\[
\Xi(u)=\frac{1}{F(u)},\quad\forall u\in\mathcal{E}(\R^2)\backslash\left\{0\right\},
\]
then
\[
\widetilde{\Xi}:=\Xi|_{\mathcal{M}_s}
\]
is a $C^1$ map on $\mathcal{M}_s$. And since
\[
I_s^\prime(u)=A_s(u),\quad\text{and}\quad \Xi^\prime(u)=-\frac{F^\prime(u)}{F(u)^2}=-\Xi(u)^2f(u),
\]
the norm of $\widetilde{\Xi}^\prime(u)$ as an element of the cotangent space $T^*_u\mathcal{M}_s$ at $u$ is given by
\begin{eqnarray}\label{l9-00}
	\|\widetilde{\Xi}^\prime(u)\|_u^*=\min_{\nu\in\R}\|\nu I_s^\prime(u)+\Xi^\prime(u)\|^*=\min_{\nu\in\R}\|\nu A_s(u)-\widetilde{\Xi}(u)^2f(u)\|^*,
\end{eqnarray}
where $\|\cdot\|^*$ is the norm on $\left(\mathcal{E}(\R^2)\right)^*$. See \cite[Proposition 3.54]{MR2640827}.

We will need the following lemma.
\begin{lemma}\label{l9-0}
	If $u\in\mathcal{M}_s$ is a critical point of $\widetilde{\Xi}$, then $u$ is a solution of \eqref{rel-pure} associated with
	\[
	\mu=\frac{2}{p-2}\widetilde{\Xi}(u).
	\]
\end{lemma}
\begin{proof}
	By $\eqref{l9-00}$ we have
	\begin{eqnarray}\label{l9-1}
		\nu A_s(u)=\widetilde{\Xi}(u)^2f(u)
	\end{eqnarray}
	for some $\nu\in\R$. Testing \eqref{l9-1} against $u$ itself gives $\nu\left(\|\nabla u\|_{L^2}^2+3\|u\|_C^6\right)=p\,\widetilde{\Xi}(u)^2F(u)>0$, so $\nu\neq0$. Combining this with Corollary \ref{poh-identity-purepower} (applied with $\mu=\widetilde{\Xi}(u)^2/\nu$), which gives $\nu\|u\|_C^6=\widetilde{\Xi}(u)^2F(u)$, we have
	\[
	2\nu I_s(u)=\widetilde{\Xi}(u)^2(p-2)F(u).
	\]
	Since $u\in\mathcal{M}_s$, this gives
	\[
	\nu=\frac{p-2}{2}\widetilde{\Xi}(u).
	\]
	This combined with \eqref{l9-1} finishes the proof.
\end{proof}

\begin{lemma}\label{lem-Xi-PS}
	$\widetilde{\Xi}$ satisfies the $(PS)$ condition.
\end{lemma}
\begin{proof}
	Let $c\in\R$, and $\left\{u_j\right\}_{j\in\N}\subset\mathcal{M}_s$ be a $(PS)_c$ sequence for $\widetilde{\Xi}$. Then
	\[
	\widetilde{\Xi}(u_j)=c+o(1),\quad\|\widetilde{\Xi}^\prime(u_j)\|^*_{u_j}=o(1).
	\]
	Since $\mathcal{M}_s\subset\mathcal{E}(\R^2)$ is a bounded manifold and $\mathcal{E}(\R^2)$ is reflexive, we have that $u_j\weak u$ for some $u\in\mathcal{E}(\R^2)$ for a renamed subsequence. Since the embedding $\mathcal{E}(\R^2)\emb L^p(\R^2)$ is compact, we have that $F(u_j)\to F(u)$ for a further subsequence. Since $\mathcal{M}_s$ is bounded, $F(u_j)\le\sup_{\mathcal{M}_s}F<\infty$, so $c=\lim_{j\to\infty}1/F(u_j)\ge1/\sup_{\mathcal{M}_s}F>0$, and hence $F(u)=\lim_{j\to\infty}F(u_j)=1/c>0$. In particular $u\ne0$. Now, \eqref{l9-00} together with $\|\widetilde{\Xi}^\prime(u_j)\|^*_{u_j}=o(1)$ gives us a sequence $\left\{\nu_j\right\}_{j\in\N}\subset\R$ such that
	\begin{eqnarray}\label{l9-2}
		\nu_j A_s(u_j)-\widetilde{\Xi}(u_j)^2f(u_j)=o(1).
	\end{eqnarray}
	Testing \eqref{l9-2} against $u$, noting that $A_s(u_j)u$ is bounded together with the fact that
	\[
	\widetilde{\Xi}(u_j)^2f(u_j)u\to c^2f(u)u>0,
	\]
	we have that there exists a constant $C>0$ such that $|\nu_j|\ge C$ for all large $j$, i.e., we may assume that $\left\{\nu_j\right\}_{j\in\N}$ is a sequence that is bounded away from zero. Now applying \eqref{l9-2} to $u_j-u$, using that $f(u_j)(u_j-u)\to0$ by the compact embedding $\mathcal{E}(\R^2)\emb L^p(\R^2)$ and dividing by $\nu_j$, we get
	\[
	A_s(u_j)(u_j-u)=o(1)
	\]
	which implies that $u_j\to u$ by Lemma \ref{H7lem}.
\end{proof}

\begin{proof}[Proof of Theorem \ref{thm-pure-subcritical}]
	Since $\widetilde{\Xi}(u)=p\left(\int_{\R^2}|u|^p\,dx\right)^{-1}$, we have
	\[
	c_k=\inf_{M\in\F_k}\,\sup_{u\in M}\,\widetilde{\Xi}(u),\quad k\ge1,
	\]
	where $\F_k$ is the class of symmetric subsets of $\mathcal{M}_s$ of cohomological index at least $k$. The set $\mathcal{M}_s$ is a complete symmetric $C^1$-Finsler manifold, and $i(\mathcal{M}_s)=\infty$ by \eqref{index-Ms} since $\mathcal{E}(\R^2)$ is infinite dimensional, so $\F_k\ne\emptyset$ for all $k\ge1$. The functional $\widetilde{\Xi}$ is even and of class $C^1$, it is bounded from below by $1/\sup_{\mathcal{M}_s}F>0$ since $\mathcal{M}_s$ is bounded, and it satisfies the $(PS)$ condition by Lemma \ref{lem-Xi-PS}. Hence $c_k\nearrow\infty$ is a sequence of critical values of $\widetilde{\Xi}$ (see \cite[Proposition 3.52]{MR2640827}). Let $u^k\in\mathcal{M}_s$ be a critical point of $\widetilde{\Xi}$ with $\widetilde{\Xi}(u^k)=c_k$. By Lemma \ref{l9-0}, $u^k$ is a solution of problem \eqref{rel-pure} with
	\[
	\mu=\mu_k:=\frac{2\,c_k}{p-2}.
	\]
	Hence
	\[
	\overline{u}_k:=u^k_{\mu_k^{1/(p-4)}}
	\]
	is a solution of equation \eqref{pure eq} and
	\[
	\mathcal{J}(\overline{u}_k)=\left(1-\mu_k\,F(u^k)\right)\mu_k^{2/(p-4)}=\left(1-\frac{\mu_k}{c_k}\right)\mu_k^{2/(p-4)}=\frac{p-4}{p-2}\left(\frac{2\,c_k}{p-2}\right)^{2/(p-4)}
	\]
	by Lemma \ref{purelemma1}. Since $c_k\to\infty$, these energies are positive and unbounded, so there are infinitely many distinct pairs $\pm\overline{u}_k$. The remaining assertions of the theorem are proved in Proposition \ref{prop-ground} below.
\end{proof}

The following proposition completes the proof of Theorem \ref{thm-pure-subcritical}.

\begin{proposition}\label{prop-ground}
	Let $p>4$ and let $\overline{u}_1$ be as in the proof of Theorem \ref{thm-pure-subcritical}. Then $\mathcal{J}(\overline{u}_1)\le\mathcal{J}(u)$ for every nontrivial solution $u$ of \eqref{pure eq}. Moreover, $\overline{u}_1$ can be chosen to be positive.
\end{proposition}
\begin{proof}
	Let $u$ be a nontrivial solution of \eqref{pure eq} and let $\widetilde{u}=u_{t_u}$, where $t_u=I_s(u)^{-1/2}$. By Lemma \ref{purelemma1}, $\widetilde{u}\in\mathcal{M}_s$ is a solution of \eqref{rel-pure} with $\mu=t_u^{-(p-4)}>0$, and $u=\widetilde{u}_{\mu^{1/(p-4)}}$. Then
	\[
	\nu\,A_s(\widetilde{u})=\widetilde{\Xi}(\widetilde{u})^2f(\widetilde{u})
	\]
	with $\nu=\widetilde{\Xi}(\widetilde{u})^2/\mu$, so $\widetilde{u}$ is a critical point of $\widetilde{\Xi}$ by \eqref{l9-00}, and hence $\mu=\frac{2}{p-2}\,\widetilde{\Xi}(\widetilde{u})$ by Lemma \ref{l9-0}. So \eqref{l8-0} gives
	\[
	\mathcal{J}(u)=\frac{p-4}{p-2}\left(\frac{2\,\widetilde{\Xi}(\widetilde{u})}{p-2}\right)^{2/(p-4)}\ge\frac{p-4}{p-2}\left(\frac{2\,c_1}{p-2}\right)^{2/(p-4)}=\mathcal{J}(\overline{u}_1)
	\]
	since $\widetilde{\Xi}(\widetilde{u})\ge\inf_{\mathcal{M}_s}\widetilde{\Xi}=c_1$.
	
	Let $u^1\in\mathcal{M}_s$ be a critical point of $\widetilde{\Xi}$ with $\widetilde{\Xi}(u^1)=c_1$, i.e., a minimizer of $\widetilde{\Xi}$. Since $|\nabla|u^1||=|\nabla u^1|$ a.e.\ and $h_{|u^1|}=h_{u^1}$, we have $|u^1|\in\mathcal{M}_s$ and $\widetilde{\Xi}(|u^1|)=c_1$, so $|u^1|$ is also a minimizer, and hence a critical point, of $\widetilde{\Xi}$. Replacing $u^1$ with $|u^1|$, we may therefore assume that $\overline{u}_1\ge0$. By Lemmas \ref{poh2} and \ref{purereg}, $\overline{u}_1\in W^{2,2}_{\text{loc}}(\R^2)$, in particular, $\overline{u}_1$ is continuous, and it satisfies
	\[
	-\Delta\overline{u}_1+V\,\overline{u}_1=\overline{u}_1^{\,p-1}\ge0\quad\text{a.e.\ in }\R^2,
	\]
	where $V\ge0$ is the locally bounded nonlocal potential in \eqref{pure eq}. Since $\overline{u}_1\ne0$, the strong maximum principle (see, e.g., \cite[Theorem 8.19]{MR1814364}) gives $\overline{u}_1>0$ in $\R^2$.
\end{proof}

\begin{remark}\label{rem-AP}
	In \cite{MR4290378,MR4831748}, a weak solution of \eqref{pure eq} is a function $u$ in the set described in Remark \ref{rem-energy-space}, i.e., in $\mathcal{E}(\R^2)$, that satisfies the weak formulation of \eqref{pure eq} for all test functions in $H^1(\R^2)$, respectively $H^1_{\text{rad}}(\R^2)$. This is equivalent to our definition. Indeed, if $v\in H^1_{\text{rad}}(\R^2)$, then $h_v^2(r)/r^2\le\|v\|_{L^4(\R^2)}^4/16\pi$ for all $r>0$ by H\"older's inequality, so
	\[
	\int_{\R^2}\frac{h_v^2(|x|)}{|x|^2}\,v^2\,dx\le\frac{1}{16\pi}\,\|v\|_{L^4(\R^2)}^4\,\|v\|_{L^2(\R^2)}^2<\infty
	\]
	and hence $v\in\mathcal{E}(\R^2)$. Thus, $C^\infty_{c,\text{rad}}(\R^2)\subset H^1_{\text{rad}}(\R^2)\subset\mathcal{E}(\R^2)$. Since $C^\infty_{c,\text{rad}}(\R^2)$ is dense in $\mathcal{E}(\R^2)$ by Theorem \ref{density-radial} and both sides of the weak formulation are continuous linear functionals of the test function on $\mathcal{E}(\R^2)$ by Lemma \ref{lem-As} and Corollary \ref{Lp embed}, the two classes of radial test functions give the same solutions, and nonradial test functions can be replaced with their rotational averages as in the proof of Lemma \ref{poh3}. In particular, $\overline{u}_1$ is a ground state in the sense of \cite[Theorem 1.7]{MR4290378}.
\end{remark}

\subsection{The self-dual case $p=4$}

We now consider the equation
\begin{equation}\label{critical pure power}
	-\Delta u+\left(\frac{h_u^2(|x|)}{|x|^2}+\int_{|x|}^\infty\frac{h_u(s)}{s}\,u^2(s)\,ds\right)u=u^3\quad\text{in }\R^2,
\end{equation}
for which
\[
\mathcal{J}(u)=\frac{1}{2}\int_{\R^2}|\nabla u|^2\,dx+\frac{1}{2}\int_{\R^2}\frac{h_u^2(|x|)}{|x|^2}\,u^2\,dx-\frac{1}{4}\int_{\R^2}u^4\,dx,\quad u\in\mathcal{E}(\R^2).
\]
The key to the analysis of this equation is the following identity, which expresses the energy as the integral of a perfect square. It is the radial form of the Bogomol'nyi type identity of Jackiw and Pi \cite{JackiwPi1990PRL}.

\begin{lemma}\label{cp2}
	We have that
	\[
	\mathcal{J}(u)=\pi\int_0^\infty\left(u^\prime(r)+\frac{h_u(r)}{r}u(r)\right)^2r\,dr
	\]
	for any $u\in\mathcal{E}(\R^2)$.
\end{lemma}
\begin{proof}
	Using polar coordinates we have
	\begin{eqnarray*}
		\mathcal{J}(u)=\pi\int_0^\infty\left(|u^\prime(r)|^2r+\frac{h_u^2(r)}{r}u^2(r)-\frac{1}{2}u^4(r)r\right)\,dr,
	\end{eqnarray*}
	and since 
	\[
	|u^\prime(r)|^2r+\frac{h_u^2(r)}{r}u^2(r)=\left(u^\prime(r)+\frac{h_u(r)}{r}u(r)\right)^2r-2u^\prime(r)h_u(r)u(r),
	\]
	we have that
	\begin{eqnarray*}
		\mathcal{J}(u)=\pi\int_0^\infty\left(u^\prime(r)+\frac{h_u(r)}{r}u(r)\right)^2r\,dr-\frac{\pi}{2}\int_0^\infty u^4(r)r\,dr\\
		-2\pi\int_0^\infty u^\prime(r)h_u(r)u(r)\,dr.
	\end{eqnarray*}
	By \eqref{emb3}, i.e. $\int_0^\infty ru^4\,dr=-4\int_0^\infty uu^\prime h_u\,dr$, the last two terms cancel. It remains to check that \eqref{emb3}, proved above for $u\in C_{c,\text{rad}}^\infty(\R^2)$, holds for every $u\in\mathcal{E}(\R^2)$. Both integrals in \eqref{emb3} converge absolutely, since $u\in L^4(\R^2)$ and $|uu^\prime h_u|\le(u^2h_u^2/r)^{1/2}(r(u^\prime)^2)^{1/2}$ with $\int_0^\infty u^2h_u^2r^{-1}dr<\infty$ by Lemma \ref{l0}. Integrating by parts on $[\varepsilon,T]$ (using $ru^4=2u^2h_u^\prime$) gives $\int_\varepsilon^Tru^4dr=\left[2u^2h_u\right]_\varepsilon^T-4\int_\varepsilon^Tuu^\prime h_u\,dr$. As $T\to\infty$, $u^2(T)h_u(T)\le CT^{-2/3}h_u(T)\to0$ by Proposition \ref{prop4-1} and since $h_u^3(T)/T^2\to0$ (see Lemma \ref{l0}). As $\varepsilon\to0$, $|u(\varepsilon)-u(1)|\le\int_\varepsilon^1|u^\prime|\le(\int_0^1s(u^\prime)^2ds)^{1/2}(\ln(1/\varepsilon))^{1/2}$, while $h_u(\varepsilon)=o(\varepsilon^{2/3})$ by Lemma \ref{l0}, so $u^2(\varepsilon)h_u(\varepsilon)\to0$. This completes the proof.
\end{proof}

In particular, $\mathcal{J}\ge0$ on $\mathcal{E}(\R^2)$, and $\mathcal{J}(u)=0$ if and only if $u$ satisfies the first-order equation
\begin{equation}\label{cp4}
	r\,u^\prime(r)=-h_u(r)\,u(r)
\end{equation}
for a.e.\ $r>0$. The functions $u_\kappa$ in Theorem \ref{opt8} are solutions of this equation.

\begin{lemma}\label{lem-ukappa}
	Let $\kappa>0$ and let $u_\kappa(r)=\sqrt{8\kappa}/(1+\kappa r^2)$. Then $u_\kappa\in\mathcal{E}(\R^2)$,
	\[
	h_{u_\kappa}(r)=\frac{2\kappa r^2}{1+\kappa r^2},\qquad\|\nabla u_\kappa\|_{L^2(\R^2)}^2=\|u_\kappa\|_C^6=\frac{16\pi\kappa}{3},\qquad\int_{\R^2}u_\kappa^4\,dx=\frac{64\pi\kappa}{3},
	\]
	and $u_\kappa$ satisfies \eqref{cp4} for all $r>0$. Consequently, $\mathcal{J}(u_\kappa)=0$.
\end{lemma}
\begin{proof}
	We have
	\[
	h_{u_\kappa}(r)=\int_0^r\frac{4\kappa s}{(1+\kappa s^2)^2}\,ds=\frac{2\kappa r^2}{1+\kappa r^2},\qquad u_\kappa^\prime(r)=-\frac{2\kappa r}{1+\kappa r^2}\,u_\kappa(r),
	\]
	so \eqref{cp4} holds. Using polar coordinates and the substitution $\tau=\kappa r^2$, we get
	\[
	\|\nabla u_\kappa\|_{L^2(\R^2)}^2=2\pi\int_0^\infty\frac{32\kappa^3r^3}{(1+\kappa r^2)^4}\,dr=32\pi\kappa\int_0^\infty\frac{\tau}{(1+\tau)^4}\,d\tau=\frac{16\pi\kappa}{3},
	\]
	\[
	\|u_\kappa\|_C^6=2\pi\int_0^\infty\frac{h_{u_\kappa}^2(r)}{r}\,u_\kappa^2(r)\,dr=2\pi\int_0^\infty\frac{32\kappa^3r^3}{(1+\kappa r^2)^4}\,dr=\frac{16\pi\kappa}{3}
	\]
	(see Lemma \ref{l0}), and
	\[
	\int_{\R^2}u_\kappa^4\,dx=2\pi\int_0^\infty\frac{64\kappa^2r}{(1+\kappa r^2)^4}\,dr=64\pi\kappa\int_0^\infty\frac{d\tau}{(1+\tau)^4}=\frac{64\pi\kappa}{3}.
	\]
	In particular, $u_\kappa\in\mathcal{E}(\R^2)$, and $\mathcal{J}(u_\kappa)=0$ by Lemma \ref{cp2}.
\end{proof}

Next we show that every solution has zero energy.

\begin{lemma}\label{cp1}
	Every solution $u\in\mathcal{E}(\R^2)$ of \eqref{critical pure power} satisfies 
	\[
	\mathcal{J}(u)=0.
	\]
\end{lemma}
\begin{proof}
	Let $u\in\mathcal{E}(\R^2)$ be a solution of \eqref{critical pure power}. Then testing \eqref{critical pure power} against $u$ itself gives
	\[
	\int_{\R^2}|\nabla u|^2\,dx+3\int_{\R^2}\frac{h_u^2(|x|)}{|x|^2}u^2(x)\,dx-\int_{\R^2}u^4\,dx=0,
	\]
	and $u$ also satisfies the Poho\v{z}aev type identity (see Corollary \ref{poh-identity-purepower} with $p=4$, $\mu=1$)
	\[
	\int_{\R^2}\frac{h_u^2(|x|)}{|x|^2}u^2(x)\,dx=\frac{1}{4}\int_{\R^2}u^4\,dx.
	\]
	Combining those identities, a direct computation shows that this implies $\mathcal{J}(u)=0$.
\end{proof}

Finally, we determine all solutions of the first-order equation \eqref{cp4} in $\mathcal{E}(\R^2)$.

\begin{lemma}\label{cp5}
	Let $u\in\mathcal{E}(\R^2)$, $u\not\equiv0$, satisfy \eqref{cp4} for almost every $r>0$. Then there exists $\kappa>0$ such that
	\[
	u(r)=\frac{\sqrt{8\kappa}}{1+\kappa r^2}\quad\text{for all }r>0,\qquad\text{or}\qquad u(r)=-\frac{\sqrt{8\kappa}}{1+\kappa r^2}\quad\text{for all }r>0.
	\]
\end{lemma}
\begin{proof}
	{\sl Step 1.} Sign and regularity. By Remark \ref{lem2E}, $u$ is locally absolutely continuous on $(0,\infty)$, and $g(r):=h_u(r)/r$ is continuous on $(0,\infty)$. By \eqref{cp4}, $u^\prime=-gu$ a.e., so the locally absolutely continuous function $r\mapsto u(r)\exp\left(\int_1^rg(s)\,ds\right)$ has zero derivative a.e.\ and is therefore constant, i.e.,
	\begin{equation}\label{cp5-1}
		u(r)=u(1)\exp\left(-\int_1^r\frac{h_u(s)}{s}\,ds\right),\qquad r>0.
	\end{equation}
	Since $u\not\equiv0$, $u(1)\neq0$, so $u$ never vanishes and has the sign of $u(1)$. As $h_{-u}=h_u$ and $-u$ also satisfies \eqref{cp4}, we may assume $u>0$. By \eqref{cp5-1}, $u\in C^1(0,\infty)$, and then $h_u\in C^2(0,\infty)$ and \eqref{cp4} holds for every $r>0$. Moreover, fixing $s_0>4$, H\"older's inequality gives $h_u(s)/s\le C\|u\|_{L^{s_0}(B_1)}^2s^{1-4/s_0}$ for $s\in(0,1)$ (see the proof of Lemma \ref{poh2}), which is integrable near $0$. Hence, by \eqref{cp5-1}, the limit $u(0^+):=\lim_{r\to0^+}u(r)$ exists and $0<u(0^+)<\infty$.
	
	{\sl Step 2.} Reduction to a logistic equation. Set $t=\ln r$ and $H(t):=h_u(e^t)$, $t\in\R$. Then $H>0$, and
	\[
	H^\prime(t)=rh_u^\prime(r)=\frac{1}{2}r^2u^2(r)>0,\qquad \frac{d}{dt}\ln u(e^t)=\frac{ru^\prime(r)}{u(r)}=-H(t)
	\]
	by \eqref{cp4}. Hence $\ln H^\prime(t)=2t+2\ln u(e^t)-\ln2$ is differentiable with
	\[
	\frac{H^{\prime\prime}}{H^\prime}=2-2H,\quad\text{i.e.}\quad H^{\prime\prime}=\left(2H-H^2\right)^\prime,
	\]
	so $H^\prime=2H-H^2+C_0$ for some constant $C_0$. As $t\to-\infty$ we have $r\to0^+$, so $H(t)=h_u(r)\to0$ and $H^\prime(t)=\frac12r^2u^2(r)\to0$ since $u(0^+)<\infty$. Therefore $C_0=0$ and
	\begin{equation}\label{cp5-2}
		H^\prime=H(2-H)\quad\text{on }\R .
	\end{equation}
	
	{\sl Step 3.} Integration. The constant functions $0$ and $2$ solve \eqref{cp5-2}. Since $H>0$ and $H(t)\to0$ as $t\to-\infty$, uniqueness for \eqref{cp5-2} forces $0<H<2$ on $\R$. Separating variables, $\frac12\ln\frac{H}{2-H}=t-t_0$ for some $t_0\in\R$, that is,
	\[
	H(t)=\frac{2}{1+e^{-2(t-t_0)}},\qquad\text{i.e.}\qquad h_u(r)=\frac{2\kappa r^2}{1+\kappa r^2},\quad\kappa:=e^{-2t_0}>0.
	\]
	Finally, $u^2(r)=2h_u^\prime(r)/r=\frac{8\kappa}{(1+\kappa r^2)^2}$, and since $u>0$ we get $u(r)=\frac{\sqrt{8\kappa}}{1+\kappa r^2}$.
\end{proof}

We can now prove the first part of Theorem \ref{opt8}.

\begin{proof}[Proof of Theorem \ref{opt8} (i)]
	Let $u\in\mathcal{E}(\R^2)\setminus\set{0}$ be a solution of \eqref{critical pure power}. Then $\mathcal{J}(u)=0$ by Lemma \ref{cp1}, so $u$ satisfies \eqref{cp4} for a.e.\ $r>0$ by Lemma \ref{cp2}, and hence $u=\pm u_\kappa$ for some $\kappa>0$ by Lemma \ref{cp5}. Conversely, let $\kappa>0$. Then $u_\kappa\in\mathcal{E}(\R^2)$ and $\mathcal{J}(u_\kappa)=0$ by Lemma \ref{lem-ukappa}. Since $\mathcal{J}\ge0$ on $\mathcal{E}(\R^2)$ by Lemma \ref{cp2}, $u_\kappa$ is a global minimizer of the $C^1$-functional $\mathcal{J}$. So $u_\kappa$ is a critical point of $\mathcal{J}$, i.e., a solution of \eqref{critical pure power}, and so is $-u_\kappa$ since $\mathcal{J}$ is even.
\end{proof}

\begin{remark}
	That $u_\kappa$ solves \eqref{critical pure power} can also be verified directly. Indeed, a straightforward calculation gives
	\[
	\frac{h_{u_\kappa}^2(r)}{r^2}+\int_r^\infty\frac{h_{u_\kappa}(s)}{s}\,u_\kappa^2(s)\,ds=\frac{4\kappa}{1+\kappa r^2},\qquad-\Delta u_\kappa=\frac{4\kappa\sqrt{8\kappa}\,(1-\kappa r^2)}{(1+\kappa r^2)^3},
	\]
	and the sum of the second expression and $u_\kappa$ times the first is $8\kappa\sqrt{8\kappa}/(1+\kappa r^2)^3=u_\kappa^3$.
\end{remark}

We now turn to the inequality \eqref{intro-L4}. Let
\[
\mathcal{I}_4:=\inf\set{\|\nabla u\|_{L^2(\R^2)}\,\|u\|_C^3:u\in\mathcal{E}(\R^2),\ \int_{\R^2}u^4\,dx=1}.
\]

\begin{proposition}\label{opt12-const}
	We have $\mathcal{I}_4=1/4$, i.e., the constant $4$ in the inequality \eqref{intro-L4} is optimal. Moreover, equality holds in \eqref{intro-L4} for $u\in\mathcal{E}(\R^2)\setminus\set{0}$ if and only if $u=c\,u_\kappa$ for some $c\ne0$ and $\kappa>0$.
\end{proposition}
\begin{proof}
	We have $\mathcal{I}_4\ge1/4$ by Proposition \ref{prop-emb1}. By Lemma \ref{lem-ukappa},
	\[
	\|\nabla u_\kappa\|_{L^2(\R^2)}\,\|u_\kappa\|_C^3=\frac{16\pi\kappa}{3}=\frac{1}{4}\int_{\R^2}u_\kappa^4\,dx,
	\]
	so equality holds in \eqref{intro-L4} for $u_\kappa$, and hence also for $c\,u_\kappa$ since both sides of \eqref{intro-L4} are homogeneous of degree $4$. In particular, $\mathcal{I}_4=1/4$, and the infimum is attained at $u_\kappa/\|u_\kappa\|_{L^4(\R^2)}$.
	
	Conversely, suppose that equality holds in \eqref{intro-L4} for some $u\in\mathcal{E}(\R^2)\setminus\set{0}$, and let $a=\|\nabla u\|_{L^2(\R^2)}^2$ and $b=\|u\|_C^6$, so that $\int_{\R^2}u^4\,dx=4\sqrt{ab}$. Then $b>0$ since $\|\cdot\|_C$ is a norm, and $a>0$ since otherwise $\int_{\R^2}u^4\,dx=0$. Let $\tau=(a/b)^{1/4}$ and $w=\tau u$. Then
	\[
	\mathcal{J}(w)=\frac{\tau^2a}{2}+\frac{\tau^6b}{2}-\tau^4\sqrt{ab}=\tau^2\left(a-\tau^2\sqrt{ab}\right)=0,
	\]
	so $w$ satisfies \eqref{cp4} for a.e.\ $r>0$ by Lemma \ref{cp2}, and hence $w=\pm u_\kappa$ for some $\kappa>0$ by Lemma \ref{cp5}. Therefore $u=\pm\tau^{-1}u_\kappa$, i.e., $u=c\,u_\kappa$ with $c=\pm\tau^{-1}\ne0$.
\end{proof}

\begin{proof}[Proof of Theorem \ref{opt8} (ii)]
	This is part of Proposition \ref{opt12-const}.
\end{proof}

\begin{remark}\label{rem-lambda}
	The arguments of this subsection also give some information on the scale invariant problem
	\begin{equation}\label{lambda-cubic}
		-\Delta u+\left(\frac{h_u^2(|x|)}{|x|^2}+\int_{|x|}^\infty\frac{h_u(s)}{s}\,u^2(s)\,ds\right)u=\lambda\,u^3\quad\text{in }\R^2,
	\end{equation}
	which is the limiting case $\sigma=0$ of the eigenvalue problem \eqref{intro-eigen}, where the compactness needed in Theorem \ref{thm-eigen} is lost. If $u\in\mathcal{E}(\R^2)\setminus\set{0}$ is a solution of \eqref{lambda-cubic}, then testing with $u$ and using Corollary \ref{poh-identity-purepower} gives
	\[
	\|\nabla u\|_{L^2(\R^2)}^2=\|u\|_C^6=\frac{\lambda}{4}\int_{\R^2}u^4\,dx,
	\]
	and hence $\int_{\R^2}u^4\,dx\le\lambda\int_{\R^2}u^4\,dx$ by Proposition \ref{prop-emb1}. So \eqref{lambda-cubic} has no nontrivial solutions in $\mathcal{E}(\R^2)$ for $\lambda<1$, which is the counterpart in the energy space of \cite[Theorem 1.2 (i)]{MR2948224}, and for $\lambda=1$ its nontrivial solutions are the functions $\pm u_\kappa$ by Theorem \ref{opt8}. Equivalently, since
	\[
	\int_{\R^2}u^4\,dx\le4\,\|\nabla u\|_{L^2(\R^2)}\,\|u\|_C^3\le2\left(\|\nabla u\|_{L^2(\R^2)}^2+\|u\|_C^6\right)=4\quad\forall u\in\M_s,
	\]
	we have
	\[
	\min_{u\in\M_s}\,\frac{4}{\displaystyle\int_{\R^2}u^4\,dx}=1,
	\]
	and by Proposition \ref{opt12-const} the minimum is attained exactly at $\pm u_\kappa$ with $\kappa=3/(16\pi)$. Thus, the infimum that defines $\lambda_1$ in Theorem \ref{thm-eigen} is still attained when $\sigma=0$, and it equals $1$.
\end{remark}

\section*{Acknowledgements}

The authors thank Carlo Mercuri for some useful discussions about the paper.

\end{document}